\documentclass[11pt]{article}

\usepackage[letterpaper, margin=1in]{geometry}
\usepackage{amsmath,amssymb,mathrsfs}
\usepackage{booktabs}
\usepackage{rotating}
\usepackage{microtype}
\usepackage[amsmath,thmmarks]{ntheorem}
\usepackage{xcolor}
\usepackage[numbers,square,comma,sort&compress]{natbib}
\usepackage[colorlinks=true,linkcolor=red,citecolor=darkgreen,urlcolor=blue]{hyperref}

\definecolor{darkgreen}{rgb}{0,0.45,0}

\newcommand{\Le}{\leqslant}
\newcommand{\Ge}{\geqslant}
\newcommand{\N}{\mathbb{N}}
\newcommand{\Z}{\mathbb{Z}}
\newcommand{\Q}{\mathbb{Q}}
\newcommand{\F}{\mathbb{F}}
\newcommand{\R}{\mathbb{R}}
\newcommand{\PP}{\mathbb{P}}
\newcommand{\norm}[1]{\lVert #1 \rVert}
\newcommand{\rk}{\operatorname{rank}}
\newcommand{\spn}{\operatorname{span}}
\newcommand{\conv}{\operatorname{conv}}
\newcommand{\Fac}{\operatorname{Fac}}
\newcommand{\RS}{\operatorname{RS}}
\newcommand{\BS}{\operatorname{BS}}
\newcommand{\ind}[1]{\mathbf{1}_{\{#1\}}}

\numberwithin{equation}{section}

\allowdisplaybreaks
\theorempreskip{0.8\baselineskip}
\theorempostskip{0.6\baselineskip}
\theoremstyle{plain}
\newtheorem{theorem}{Theorem}

\newtheorem{lemma}{Lemma}
\newtheorem{proposition}{Proposition}

\theoremstyle{plain}
\theorembodyfont{\normalfont}
\newtheorem{definition}{Definition}

\theoremstyle{plain}
\theoremheaderfont{\itshape}
\theorembodyfont{\normalfont}
\newtheorem{remark}{Remark}

\makeatletter
\newtheoremstyle{proofhead}%
  {\item[\hskip\labelsep \theorem@headerfont ##1\theorem@separator]}%
  {\item[\hskip\labelsep \theorem@headerfont ##3\theorem@separator]}
\makeatother
\theoremstyle{proofhead}
\theoremheaderfont{\itshape}
\theorembodyfont{\normalfont}
\theoremseparator{.}
\theoremsymbol{\ensuremath{\square}}
\newtheorem{proof}{Proof}

\title{Reduction and Complexity of Meta-Automatic and Meta-Regular Sequences}
\author{Yubo Ding}
\date{}

\begin{document}

\maketitle

\begin{abstract}
Self-referential divide-and-conquer sequences read earlier terms at indices shifted by their own values. Over a finite alphabet, any such base-$q$ recurrence of finite nesting depth is $q$-automatic whenever every nested lookup reduces the index by a factor of at least~$q$; for unbounded integer recurrences driven by linear modulo-$m$ feedback ($m \Ge 2$), the same contraction condition gives $k$-regularity. When power scaling or strict index contraction fails, explicit counterexamples break $b$-automaticity and $b$-regularity for every base $b \Ge 2$, whereas within the contractive class we obtain closed-form factor complexities for the balanced families $\mathcal{M}_1$ and $\mathcal{M}_2^{(m)}$, the rank law $\rk_2(a_m) = 2\psi(m)$, and exact joint spectral radii for branching mod-$2$ Stern sequences.
\end{abstract}



\section{Introduction}

An ordinary base-$q$ divide-and-conquer recurrence computes $U(q^{t+1} n + j)$ from earlier values $U(q^i n + r)$ at fixed shifts $0 \Le i \Le t$ and always generates a $q$-automatic sequence \citep{Cobham1972,AlloucheShallit2003}. A nested recurrence, going back to Hofstadter's $Q$-sequence \citep{Hofstadter1979}, instead lets a sequence look up its own earlier entries to decide which index to read next. \citet{AlloucheShallit2012} bridged these two mechanisms by showing that the frequency sequence of the Hofstadter variant in \citet{BalamohanKuznetsovTanny2007} is $2$-automatic and proving a fixed-shift automaticity criterion, while \citet{Mantovanelli2026} recently ruled out automaticity for a perturbed Hofstadter recursion via return-word induction.

To bring both ideas into a common framework, \citet{CampbellCloitre2026} defined $q$-meta-automatic sequences over a finite alphabet $\mathcal{A} \subset \N_0$ by allowing nested terms
\begin{equation}\label{eq:campbell_nested}
U\Bigl(q^{i_0} n + j_0 + \sum_{r=1}^{v} c_r U(q^{i_r} n + j_r)\Bigr), \qquad i_r < i_0 \Le t,
\end{equation}
inside a base-$q$ divide-and-conquer rule. A helpful concrete example is their balanced binary sequence $\mathcal{M}_1$ (\texttt{A392736} in the OEIS \citep{SloaneOEIS}), defined from $a(0) = 0$, $a(1) = 1$, and $a(2n) + a(2n+1) = 1$ by
\begin{equation*}
a(4n) = a(n), \qquad a(4n + 2) = a\bigl(2n + 1 - a(n)\bigr),
\end{equation*}
which begins $0, 1, 1, 0, 1, 0, 1, 0, 1, 0, 1, 0, 0, 1, 0, 1$: for instance $a(6) = a(3 - a(1)) = a(2) = 1$, whereas $a(14) = a(7 - a(3)) = a(7) = 0$. Whenever the binary balance condition
\begin{equation}\label{eq:binary_balance}
a(2n) + a(2n + 1) = 1 \qquad (\forall n \Ge 0)
\end{equation}
holds, nested lookups reduce to fixed-shift expressions over $\F_2$. Using that reduction together with \texttt{Walnut} \citep{Shallit2022} and the determinization procedure of \citet{NicolFrohme2026}, \citet{CampbellCloitre2026} determined the factor complexity of $\mathcal{M}_2$ (\texttt{A391614}), tabulated minimal automaton sizes for $25$ base-$4$ balanced specializations, and asked what happens under the base-$3$ balance condition
\begin{equation}\label{eq:base3_balance}
a(3n) + a(3n + 1) + a(3n + 2) = 2 \qquad (\forall n \Ge 0).
\end{equation}
Their work left open whether dropping \eqref{eq:binary_balance} leads beyond $q$-automaticity, what accounts for the exact factor complexity of $\mathcal{M}_1$ and the $25$ base-$4$ specializations, and whether higher-modulus balance conditions preserve linearity and admit closed-form complexity laws.

In Part~I (finite alphabets), we prove that every well-defined generalized $q$-meta-automatic sequence extending \eqref{eq:campbell_nested} with finite nesting depth is already $q$-automatic, with no balance condition required (Theorem~\ref{thm:def4_collapse}). Because the alphabet $\mathcal{A}$ is finite, each nested offset takes only boundedly many values and splits into finitely many fixed shifts; since $i_0 \Le t$ shrinks inner indices by at least $q$ relative to $q^{t+1} n + j$, a finite window of values can be maintained as a most-significant-digit-first (MSB-first) automaton reads the base-$q$ digits of $n$, avoiding the subset-construction growth seen in least-significant-digit-first (LSB-first) kernel searches. Relaxing either $q$-power scaling to $2n$ in base~$3$ (Proposition~\ref{thm:nonpower_scaling}) or $i_0 \Le t$ to same-level feedback $i_0 = t + 1$ in base~$2$ (Theorem~\ref{thm:same_level_nonauto}) yields binary sequences that are not $b$-automatic in any base $b \Ge 2$.

Within the $25$ base-$4$ specializations of \citet{CampbellCloitre2026}, the pair $(a(n), a(2n))^T \in \F_2^2$ obeys a common base-$2$ $\F_2$-affine transition rule (Proposition~\ref{thm:base2_affine}), which resolves two misidentifications in their appendix table (Proposition~\ref{prop:table1_corrections}), yields closed bit-masking formulas for all four doubly nested sequences (Proposition~\ref{thm:doubly_nested_masks}), and gives an elementary proof of the period-$6$ piecewise-linear factor complexity of $\mathcal{M}_1$ without \texttt{Walnut} (Theorem~\ref{thm:m1_complexity}).

Under base-$3$ binary balance \eqref{eq:base3_balance}, nested shifts become quadratic (Proposition~\ref{prop:base3_quadratic}) and lose periodicity at depth~$1$ (Proposition~\ref{prop:depth1_base3_failure}), zero-carry base-$9$ systems close within six states (Proposition~\ref{thm:base9_six_state}), and modular sum-balance linearizes only for $b = m = 2$ (Proposition~\ref{thm:lemma6_rigidity}). By contrast, arithmetic-progression balance preserves linearity and yields the Fibonacci-digit family $\mathcal{M}_2^{(m)}$ with matrix order equal to the Pisano period $\pi(m)$ (Proposition~\ref{thm:ap_balance_pisano}), whose first difference is a Fibonacci $m$-adic ruler word giving a two-slope factor complexity formula for all $m \Ge 2$ and $n \Ge 1$ (Theorem~\ref{thm:universal_m2m_complexity}).

Passing from finite alphabets to unbounded integers leads to $k$-regular sequences \citep{AlloucheShallit1992,AlloucheShallit2003}, whose $k$-kernel spans a finite-dimensional $\Q$-vector space. Stern's diatomic sequence \citep{Stern1858,CalkinWilf2000},
\begin{equation}\label{eq:stern}
s(0) = 0, \quad s(1) = 1, \quad s(2n) = s(n), \quad s(2n + 1) = s(n) + s(n + 1) \quad (n \Ge 1),
\end{equation}
has $2$-kernel rank~$2$, average growth exponent $\log_2(3/2)$, and maximal growth exponent $\log_2 \varphi$ with $\varphi = (1 + \sqrt{5})/2$ \citep{CoonsTyler2014}. Whereas direct subtraction $a(2n) = a(n - a(n))$ readily becomes ill-defined once $a(n) > n$, letting the offset depend on $a(n) \bmod m$ keeps recurrences globally well-defined while allowing unbounded growth. A minimal example is
\begin{equation}\label{eq:proto_intro}
a(0) = 0, \quad a(1) = 1, \quad a(2n) = a(n), \quad a(2n + 1) = a(n) + a\bigl(n + (a(n) \bmod 2)\bigr) \quad (n \Ge 1),
\end{equation}
which matches \eqref{eq:stern} through $n = 6$ ($0, 1, 1, 2, 1, 3, 2$) and diverges at $a(7) = a(3) + a(3) = 4 \neq 3 = s(7)$. In Part~II, we study strictly contractive order-$t$ recurrences
\begin{equation}\label{eq:meta_reg_intro}
a(k^t n + j) = \sum_{\ell=1}^{s} c_{j,\ell}\bigl(a(n) \bmod m\bigr) a\bigl(k^{i_{j,\ell}} n + d_{j,\ell}(a(n) \bmod m)\bigr) + e_j\bigl(a(n) \bmod m\bigr),
\end{equation}
where $0 \Le i_{j,\ell} < t$ and $c_{j,\ell}, d_{j,\ell}, e_j$ take bounded integer values. Reducing modulo~$m$ defines a closed finite-alphabet recurrence for $b(n) := a(n) \bmod m$ driving the integer fiber.

Proposition~\ref{thm:skew_product} shows that a sequence satisfying \eqref{eq:meta_reg_intro} is $k$-regular if and only if $a(n) \bmod m$ is $k$-automatic, and combining this with Theorem~\ref{thm:def4_collapse} proves $k$-regularity for every modulus $m \Ge 2$ (Theorem~\ref{thm:grand_collapse}). Thus the rapid growth of LSB-first $2$-kernel searches at $m = 3, 4$ reflects MSB-to-LSB subset-construction growth rather than non-regularity, while relaxing $i_{j,\ell} < t$ to same-level feedback $i_0 = t = 2$ produces a linearly growing sequence $B(n)$ ($0 \Le B(n) \Le n/2$) that fails to be $b$-regular for every base $b \Ge 2$ (Theorem~\ref{thm:same_level_nonreg}).

Embedding \eqref{eq:proto_intro} into the mod-$m$ indicator Stern family $a_m$ ($m \Ge 2$) yields a prefix-freezing reduction to \eqref{eq:stern} and the minimal rank formula $\rk_2(a_m) = 2\psi(m)$ (Theorem~\ref{thm:dedekind_psi_rank}). For three branching mod-$2$ variants, namely the rank-$3$ sequence $w_3$ (Proposition~\ref{thm:w03_rank3}), the dual mod-$2$ Stern sequence $b_2$ of rank~$7$ (Theorem~\ref{thm:b2_exact_jsr}), and the Thue--Morse-coupled sequence $s_{\mathrm{TM}}$ of rank~$5$ (Proposition~\ref{thm:v1_exact_jsr}), rational block-triangular decompositions and extremal polytope norms \citep{GuglielmiProtasov2013,Dumas2013} in $\Q(\sqrt{17})$ and $\Q(\sqrt{577})$ certify exact joint spectral radii; for $b_2$, the maximal growth exponent rises from $\log_2 \varphi$ to $\frac{1}{3}\log_2((5 + \sqrt{17})/2) \approx 0.729842$, while the average exponent stays $\log_2(3/2)$.

The paper is organized as follows. Section~\ref{sec:prelim} records the shared definitions and matrix tools. Part~I spans Sections~\ref{sec:collapse}--\ref{sec:ruler}: Section~\ref{sec:collapse} proves that generalized $q$-meta-automatic sequences are $q$-automatic; Section~\ref{sec:boundaries} constructs the non-automatic counterexamples; Section~\ref{sec:base4} treats the $25$ base-$4$ specializations and the factor complexity of $\mathcal{M}_1$; Section~\ref{sec:modular} analyzes base-$3$, base-$9$, modular sum-balance rigidity, and $\mathcal{M}_2^{(m)}$; and Section~\ref{sec:ruler} derives the factor complexity of $\mathcal{M}_2^{(m)}$ via $m$-adic ruler words.
Part~II spans Sections~\ref{sec:skew}--\ref{sec:scans}: Section~\ref{sec:skew} establishes skew-product $k$-regularity; Section~\ref{sec:boundary} explains MSB-to-LSB rank growth and proves non-$b$-regularity at $i_0 = t = 2$; Section~\ref{sec:freezing} proves the Dedekind-$\psi$ rank law for $a_m$; Section~\ref{sec:jsr_examples} determines the exact joint spectral radii for $w_3$, $b_2$, and $s_{\mathrm{TM}}$; and Section~\ref{sec:scans} summarizes computational scans across base-$2$, base-$4$, and balanced lift families. Section~\ref{sec:conclusion} states six open problems, and Appendix~\ref{app:certs} records the similarity matrices and polytope certificates.

\section{Preliminaries and notation}\label{sec:prelim}

Write $\N_0 := \{0, 1, 2, \dots\}$ and $\Sigma_q := \{0, 1, \dots, q-1\}$ for an integer $q \Ge 2$, and write $\Sigma_k$ similarly when the base is denoted by $k$. Part~I works in base~$q$ with top level $q^{t+1}$ and inner levels $0 \Le i \Le t$, while Part~II uses base~$k$ with top level $k^t$ and inner levels $0 \Le i \Le t - 1$. For a word $w = w_1 \cdots w_L \in \Sigma_q^*$, let $[w]_q := \sum_{i=1}^{L} w_i q^{L-i}$ denote its base-$q$ integer value, with $[\varepsilon]_q := 0$ for the empty word $\varepsilon$. The binary sum of digits of $n \in \N_0$ is $s_2(n)$, the Thue--Morse sequence is $\mathbf{t}(n) := s_2(n) \bmod 2$, and $\oplus$ denotes addition in $\F_2$ (modulo~$2$). For $m \Ge 2$ and $t \Ge 1$, $v_m(t)$ denotes the $m$-adic valuation of $t$, namely the largest integer $e \Ge 0$ such that $m^e \mid t$.

We recall the standard definitions of $k$-automatic and $k$-regular sequences \citep{AlloucheShallit1992,AlloucheShallit2003}, Hankel rank \citep{BerstelReutenauer2011}, and factor complexity \citep{Pansiot1984,Brlek1989,deLucaVarricchio1989,Cassaigne1997}.

\begin{definition}\label{def:auto_reg}\label{def:automatic}
Let $k \Ge 2$ be an integer and let $a : \N_0 \to \mathcal{A}$ be a sequence. The $k$-kernel of $a$ is
\begin{equation}\label{eq:k_kernel}
\mathcal{K}_k(a) := \Bigl\{\bigl(a(k^e n + j)\bigr)_{n \Ge 0} : e \Ge 0, \; 0 \Le j < k^e\Bigr\}.
\end{equation}
\begin{enumerate}
\item When $\mathcal{A}$ is finite, $a$ is $k$-automatic if $\mathcal{K}_k(a)$ in \eqref{eq:k_kernel} is finite, or equivalently if there exists an MSB-first deterministic finite automaton with output ($k$-DFAO) $(Q, \Sigma_k, \delta, q_0, \mathcal{A}, \tau)$ with $\delta(q_0, 0) = q_0$ such that $a([w]_k) = \tau(\delta^*(q_0, w))$ for all $w \in \Sigma_k^*$.
\item When $\mathcal{A} = \Z$, $a$ is $k$-regular if $\spn_{\Q} \mathcal{K}_k(a)$ is finite-dimensional, with $k$-kernel rank $\rk_k(a) := \dim_{\Q} \spn_{\Q} \mathcal{K}_k(a)$. Equivalently, there exist $d \Ge 0$, vectors $v, u \in \Q^d$, and matrices $M_0, \dots, M_{k-1} \in \Q^{d \times d}$ satisfying $v^T M_0 = v^T$ such that for every $w = w_1 \cdots w_L \in \Sigma_k^*$,
\begin{equation}\label{eq:lin_rep}
a([w]_k) = v^T M_{w_1} M_{w_2} \cdots M_{w_L} u.
\end{equation}
The minimal dimension $d$ of a representation \eqref{eq:lin_rep} equals $\rk_k(a)$, which also equals the rank of the Hankel matrix $H_a(x, y) := a([xy]_k)$ indexed by $\Sigma_k^* \times \Sigma_k^*$, namely $\dim_{\Q} \spn_{\Q}\{f_x : x \in \Sigma_k^*\}$ where $f_x(y) := a([xy]_k)$.
\end{enumerate}
\end{definition}

We use standard closure properties of automatic and regular sequences from \citet{AlloucheShallit1992,AlloucheShallit2003}: if $a : \N_0 \to \Z$ is $k$-regular, then $(a(n) \bmod m)_{n \Ge 0}$ is $k$-automatic for every integer $m \Ge 2$; $k$-automaticity and $k$-regularity are invariant under replacing $k$ by $k^r$ ($r \Ge 1$); and $k$-automatic sequences are closed under shifts, arithmetic subsequences $n \mapsto a(c n + d)$ ($c \Ge 1$, $d \Ge 0$), finite Cartesian products, codings, and finite modifications.

\begin{definition}\label{def:complexity}
Let $a = a(0)a(1)a(2)\cdots$ be an infinite word over a finite alphabet $\mathcal{A}$. Let $\Fac_n(a)$ denote the set of length-$n$ contiguous factors of $a$, and set $\Fac(a) := \bigcup_{n \Ge 0} \Fac_n(a)$ and $p_a(n) := |\Fac_n(a)|$. For $w \in \Fac(a)$, define the left, right, and bilateral extension sets
\begin{align}
L_a(w) &:= \{x \in \mathcal{A} : x w \in \Fac(a)\}, \qquad
R_a(w) := \{y \in \mathcal{A} : w y \in \Fac(a)\}, \label{eq:ext_sets}\\
E_a(w) &:= \{(x, y) \in \mathcal{A}^2 : x w y \in \Fac(a)\}. \label{eq:bilat_ext}
\end{align}
A factor $w$ is right-special if $|R_a(w)| \Ge 2$, left-special if $|L_a(w)| \Ge 2$, and bispecial if both hold. Write $\RS_a(n)$ and $\BS_a(n)$ for the sets of right-special and bispecial factors of length $n$, and define the bispecial multiplicity
\begin{equation}\label{eq:bispecial_mult}
m_a(w) := |E_a(w)| - |L_a(w)| - |R_a(w)| + 1.
\end{equation}
\end{definition}

Setting $\Delta p_a(n) := p_a(n+1) - p_a(n)$, every length-$(n+1)$ factor is uniquely a right extension of a length-$n$ factor, so
\begin{equation}\label{eq:first_diff_complexity}
\Delta p_a(n) = \sum_{w \in \RS_a(n)} \bigl(|R_a(w)| - 1\bigr) \qquad (n \Ge 0).
\end{equation}
In particular, $\Delta p_a(n) = |\RS_a(n)|$ when $|\mathcal{A}| = 2$. Whenever every factor of $a$ has a left extension, summing $m_a(w)$ over $\Fac_n(a)$ yields Cassaigne's identity \citep{Cassaigne1997},
\begin{equation}\label{eq:cassaigne}
\Delta p_a(n+1) - \Delta p_a(n) = \sum_{w \in \BS_a(n)} m_a(w) \qquad (n \Ge 0).
\end{equation}

For growth bounds we rely on the joint spectral radius \citep{Jungers2009,Dumas2013,GuglielmiProtasov2013}.

\begin{definition}\label{def:jsr}
Let $\mathcal{M} = \{M_0, \dots, M_{k-1}\} \subset \R^{d \times d}$ be a finite matrix family, and write $M_w := M_{w_1} \cdots M_{w_L}$ for $w = w_1 \cdots w_L \in \Sigma_k^L$. The joint spectral radius (JSR) of $\mathcal{M}$ is
\begin{equation}\label{eq:jsr_def}
\rho^*(\mathcal{M}) := \limsup_{L \to \infty} \max_{w \in \Sigma_k^L} \norm{M_w}^{1/L},
\end{equation}
independent of the matrix norm $\norm{\cdot}$. It satisfies $\rho^*(\mathcal{M}) \Ge \rho(M_w)^{1/|w|}$ for every nonempty word $w \in \Sigma_k^+$, where $\rho(\cdot)$ denotes spectral radius. The family $\mathcal{M}$ is non-defective if there exists $C > 0$ such that $\norm{M_w} \Le C \rho^*(\mathcal{M})^{|w|}$ for all $w \in \Sigma_k^*$.
\end{definition}

Let $P = \conv(\pm v_1, \dots, \pm v_K) \subset \R^d$ be a centrally symmetric polytope with $\spn\{v_1, \dots, v_K\} = \R^d$, defining the polytope norm $\norm{x}_P := \inf\{\alpha \Ge 0 : x \in \alpha P\}$. If there exist $L \Ge 1$ and $\lambda > 0$ such that $\lambda^{-1} M_u v_j \in P$ for every $u \in \Sigma_k^L$ and every $1 \Le j \Le K$, equivalently
\begin{equation}\label{eq:polytope_cert}
M_u v_j = \lambda \sum_{i=1}^{K} \gamma_{u,j,i} v_i \qquad \text{with} \qquad \sum_{i=1}^{K} |\gamma_{u,j,i}| \Le 1,
\end{equation}
then the induced operator norm satisfies $\norm{M_u}_P \Le \lambda$ for every $u \in \Sigma_k^L$. Factoring any $w \in \Sigma_k^*$ into $\lfloor |w| / L \rfloor$ blocks of length~$L$ and a remainder of length at most $L - 1$ yields $\norm{M_w}_P \Le C \lambda^{|w|/L}$ uniformly over all $w \in \Sigma_k^*$, hence $\rho^*(\mathcal{M}) \Le \lambda^{1/L}$ with non-defectiveness whenever $\rho^*(\mathcal{M}) = \lambda^{1/L}$ \citep{GuglielmiProtasov2013}. The next lemma propagates non-defectiveness through rational block-triangular decompositions without logarithmic factors.

\begin{lemma}\label{lem:block_jsr}
Suppose $\mathcal{M} = \{M_0, \dots, M_{k-1}\} \subset \R^{d \times d}$ is simultaneously conjugate to block upper-triangular matrices
\begin{equation}\label{eq:block_upper}
\widetilde{M}_r = \begin{pmatrix} B_r & C_r \\ 0 & E_r \end{pmatrix} \qquad (r \in \Sigma_k),
\end{equation}
where the block family $\mathcal{B} = \{B_0, \dots, B_{k-1}\}$ is non-defective with $\rho^*(\mathcal{B}) = \rho_1 > 0$ and the complementary block family $\mathcal{E} = \{E_0, \dots, E_{k-1}\}$ satisfies $\rho^*(\mathcal{E}) < \rho_1$. Then $\mathcal{M}$ is non-defective with $\rho^*(\mathcal{M}) = \rho_1$, and $\norm{M_w} = O(\rho_1^{|w|})$ uniformly over all $w \in \Sigma_k^*$.
\end{lemma}

\begin{proof}
By hypothesis, there exist $C_B > 0$, $\rho_2 \in (0, \rho_1)$, and $C_E > 0$ such that $\norm{B_w} \Le C_B \rho_1^{|w|}$ and $\norm{E_w} \Le C_E \rho_2^{|w|}$ for all $w \in \Sigma_k^*$. Set $K_C := \max_{r \in \Sigma_k} \norm{C_r}$. For any word $w = w_1 \cdots w_L \in \Sigma_k^L$ ($L \Ge 1$), multiplying \eqref{eq:block_upper} gives the upper-right block $\sum_{j=1}^{L} B_{w_1 \cdots w_{j-1}} C_{w_j} E_{w_{j+1} \cdots w_L}$ of $\widetilde{M}_w$, whose norm is bounded by
\begin{align*}
\sum_{j=1}^{L} C_B \rho_1^{j - 1} K_C C_E \rho_2^{L - j} &= C_B C_E K_C \rho_1^{L - 1} \sum_{j=1}^{L} \Bigl(\frac{\rho_2}{\rho_1}\Bigr)^{L - j} \Le \frac{C_B C_E K_C}{\rho_1 - \rho_2} \rho_1^L.
\end{align*}
All three nonzero blocks of $\widetilde{M}_w$ therefore satisfy $O(\rho_1^{|w|})$ uniformly in $w$, giving $\norm{M_w} = O(\rho_1^{|w|})$ and $\rho^*(\mathcal{M}) \Le \rho_1$. The reverse inequality $\rho^*(\mathcal{M}) \Ge \rho^*(\mathcal{B}) = \rho_1$ is immediate from the upper-left diagonal block.
\end{proof}

By Definition~\ref{def:jsr}, \eqref{eq:jsr_def}, and \citet{Dumas2013}, if a $k$-regular sequence admits a representation \eqref{eq:lin_rep} with $\norm{M_w} = O(\rho_1^{|w|})$, then $|a(n)| = O(n^{\log_k \rho_1})$ for all $n \Ge 1$. Furthermore, because $v^T M_0 = v^T$ gives the exact identity
\begin{equation}\label{eq:sum_powers}
\sum_{n < k^e} a(n) = v^T (M_0 + \dots + M_{k-1})^e u,
\end{equation}
whenever $M_0 + \dots + M_{k-1}$ has a unique strictly dominant simple eigenvalue $\lambda_{\mathrm{sum}} > 0$ whose spectral projection on $(v, u)$ is nonzero, \eqref{eq:sum_powers} yields $\sum_{n < k^e} a(n) = \Theta(\lambda_{\mathrm{sum}}^e)$.

The following definition gives the general form of the $q$-meta-automatic recurrence of \citet{CampbellCloitre2026}, with arbitrary finite nesting depth and arbitrary integer offsets at all levels $0 \Le i \Le t$.

\begin{definition}\label{def:meta_auto}
Let $q \Ge 2$, $t \Ge 0$, and $L \Ge 0$ be integers, and let $\mathcal{A} \subset \Z$ be finite. For a sequence $U : \N_0 \to \mathcal{A}$, define a depth-$d$ bounded-offset $q$-nested expression of level at most $t$ recursively as follows. A depth-$0$ expression is $U(q^i n + s)$ with $0 \Le i \Le t$ and $s \in \Z$. A depth-$d$ expression ($d \Ge 1$) has the form
\begin{equation}\label{eq:nested_expr}
U\Bigl(q^{i_0} n + s_0 + \sum_{r=1}^{v} c_r E_r(n)\Bigr),
\end{equation}
where $0 \Le i_0 \Le t$, $s_0, c_r \in \Z$, and each $E_r(n)$ is a $q$-nested expression of level at most $t$ and depth strictly less than $d$. A well-defined sequence $U : \N_0 \to \mathcal{A}$ is generalized $q$-meta-automatic (of level $t$ and depth $L$) if there exist $n_0 \Ge 0$, expressions $E_1, \dots, E_m$ of level at most $t$ and depth at most $L$, and maps $F_j : \mathcal{A}^m \to \mathcal{A}$ ($0 \Le j < q^{t+1}$) such that for all $n \Ge n_0$ and all $0 \Le j < q^{t+1}$,
\begin{equation}\label{eq:meta_auto_rec}
U(q^{t+1} n + j) = F_j\bigl(E_1(n), \dots, E_m(n)\bigr).
\end{equation}
\end{definition}

The definition of a $q$-meta-automatic sequence in \citet{CampbellCloitre2026} is the special case $L = 1$ with $i_r < i_0 \Le t$. For example, when $q = 2$ and $t = 1$, $U(n)$ has depth~$0$, $E_1(n) = U(n + U(n))$ has depth~$1$ with $i_0 = 0$, and $U(2n + U(n + U(n)))$ has depth~$2$ with $i_0 = 1 \Le t$. Crucially, every level parameter satisfies $i_0 \Le t$ whereas the recurrence updates indices of size $q^{t+1} n + j$; this gap shrinks the effective index by a factor of at least $q$ at each call.

\part{Finite alphabets: meta-automatic sequences}

\section{Generalized meta-automatic sequences are automatic}\label{sec:collapse}

Over a finite alphabet, every well-defined generalized $q$-meta-automatic sequence is $q$-automatic, with no balance assumption required. Lemma~\ref{lem:multiplexing} trades nested index lookups for finitely many fixed shifts, and Lemma~\ref{lem:window_contraction} closes a finite window of shifts under base-$q$ digit transitions.

\begin{lemma}\label{lem:multiplexing}
Let $U : \N_0 \to \mathcal{A}$ satisfy \eqref{eq:meta_auto_rec} of Definition~\ref{def:meta_auto} for a finite set $\mathcal{A} \subset \Z$. Then there exist $M, N, n_1 \in \N_0$ and deterministic maps $G_j : \mathcal{A}^{(t+1)(M+N+1)} \to \mathcal{A}$ ($0 \Le j < q^{t+1}$) such that for all $n \Ge n_1$ and all $0 \Le j < q^{t+1}$,
\begin{equation}\label{eq:fixed_shift_rec}
U(q^{t+1} n + j) = G_j\Bigl(\bigl(U(q^i n + s)\bigr)_{0 \Le i \Le t, \; -M \Le s \Le N}\Bigr).
\end{equation}
\end{lemma}

\begin{proof}
Set $\underline{a} := \min \mathcal{A}$ and $\overline{a} := \max \mathcal{A}$. We prove by induction on depth $d \in \{0, \dots, L\}$ that every well-defined depth-$d$ expression $E(n)$ of level at most $t$ agrees, for all $n \Ge n_E$, with a fixed function $g_E$ of the finite tuple $(U(q^i n + s))_{0 \Le i \Le t, \, -M_E \Le s \Le N_E}$ for suitable $M_E, N_E, n_E \in \N_0$.

At $d = 0$, we have $E(n) = U(q^i n + s)$ with $0 \Le i \Le t$ and $s \in \Z$, so setting $M_E := \max(0, -s)$, $N_E := \max(0, s)$, $n_E := \max(n_0, M_E)$, and taking $g_E$ to be coordinate projection onto $(i, s)$ verifies the claim.

Assume now that $d \Ge 1$ and the claim holds for all expressions of smaller depth. By \eqref{eq:nested_expr} in Definition~\ref{def:meta_auto}, write $E(n) = U(q^{i_0} n + \Delta(n))$ with $0 \Le i_0 \Le t$ and $\Delta(n) = s_0 + \sum_{r=1}^{v} c_r E_r(n)$, where each $E_r$ has depth strictly less than $d$. Because every $E_r(n)$ lies in $\mathcal{A}$, the offset $\Delta(n)$ always lies in the finite integer interval $[\underline{\Delta}, \overline{\Delta}]$, where
\[
\underline{\Delta} := s_0 + \sum_{c_r > 0} c_r \underline{a} + \sum_{c_r < 0} c_r \overline{a}, \qquad
\overline{\Delta} := s_0 + \sum_{c_r > 0} c_r \overline{a} + \sum_{c_r < 0} c_r \underline{a}.
\]
Define $M_E := \max(\max_r M_{E_r}, -\underline{\Delta}, 0)$, $N_E := \max(\max_r N_{E_r}, \overline{\Delta}, 0)$, and $n_E := \max(\max_r n_{E_r}, M_E)$. For all $n \Ge n_E$ and every $\delta \in [\underline{\Delta}, \overline{\Delta}]$, we have $q^{i_0} n + \delta \Ge n - M_E \Ge 0$. By the induction hypothesis, the tuple $(U(q^i n + s))_{0 \Le i \Le t, \, -M_E \Le s \Le N_E}$ determines each $E_r(n)$, hence determines $\Delta(n) \in [\underline{\Delta}, \overline{\Delta}]$, and therefore determines $E(n)$ by finite lookup:
\[
E(n) = \sum_{\delta = \underline{\Delta}}^{\overline{\Delta}} \ind{\Delta(n) = \delta} U(q^{i_0} n + \delta).
\]
Setting $M := \max_{1 \Le \ell \Le m} M_{E_\ell}$, $N := \max_{1 \Le \ell \Le m} N_{E_\ell}$, and $n_1 := \max\{n_0, M, \max_{1 \Le \ell \Le m} n_{E_\ell}\}$, substituting this lookup into \eqref{eq:meta_auto_rec} and composing $F_j$ with $(g_{E_1}, \dots, g_{E_m})$ yields \eqref{eq:fixed_shift_rec}.
\end{proof}

Equation~\eqref{eq:fixed_shift_rec} extends the automaticity criterion of \citet{AlloucheShallit2012}, which permits shifts only at level $i = 0$ and restricts higher levels $1 \Le i \Le t$ to $0 \Le s < q^i$. The next lemma shows why arbitrary fixed shifts at all levels $0 \Le i \Le t$ still close a finite state window: appending a digit $r \in \Sigma_q$ moves $q^i n$ up one level when $i < t$, and wraps level $i = t$ back through \eqref{eq:fixed_shift_rec} with a division by $q^{t+1}$ that contracts offsets by $1/q$.

\begin{lemma}\label{lem:window_contraction}
Let $q \Ge 2$, $t \Ge 0$, and $M, N, n_1 \in \N_0$, and suppose $U : \N_0 \to \mathcal{A}$ (with $\mathcal{A}$ finite) satisfies \eqref{eq:fixed_shift_rec}. Choose integers $A, B \in \N_0$ satisfying
\begin{equation}\label{eq:AB_bounds}
A \Ge \frac{q(q^t + M)}{q - 1}, \qquad B \Ge \frac{q(N + 1)}{q - 1}.
\end{equation}
For each $0 \Le i \Le t$, set $I_i := \{s \in \Z : -A \Le s \Le B + q^i - 1\}$, let $D := \sum_{i=0}^{t} |I_i| = (t + 1)(A + B) + (q^{t+1} - 1)/(q - 1)$, and set $N_0 := \max\bigl(1, A, n_1 + \lceil A / q^{t+1} \rceil\bigr)$. Define the state vector
\begin{equation}\label{eq:window_state}
W(n) := \bigl(U(q^i n + s)\bigr)_{0 \Le i \Le t, \; s \in I_i} \in \mathcal{A}^D \qquad (n \Ge N_0).
\end{equation}
Then there exist deterministic maps $\Phi_r : \mathcal{A}^D \to \mathcal{A}^D$ ($r \in \Sigma_q$) such that
\begin{equation}\label{eq:window_trans}
W(q n + r) = \Phi_r\bigl(W(n)\bigr) \qquad (\forall n \Ge N_0, \; \forall r \in \Sigma_q).
\end{equation}
\end{lemma}

\begin{proof}
Fix $n \Ge N_0$ and $r \in \Sigma_q$. Because $n \Ge A$, every coordinate $U(q^i n + s)$ of $W(n)$ in \eqref{eq:window_state} satisfies $q^i n + s \Ge n - A \Ge 0$. Examine an arbitrary coordinate $(i, s)$ of $W(q n + r)$, namely $U(q^i(q n + r) + s) = U(q^{i+1} n + q^i r + s)$.

If $0 \Le i \Le t - 1$, set $i' := i + 1 \Le t$ and $s' := q^i r + s$. Because $0 \Le r \Le q - 1$ and $-A \Le s \Le B + q^i - 1$, we obtain
\[
-A \Le s \Le q^i r + s \Le q^i(q - 1) + B + q^i - 1 = B + q^{i'} - 1.
\]
Hence $s' \in I_{i'}$, and $U(q^{i+1} n + q^i r + s)$ is directly the $(i', s')$-coordinate of $W(n)$ in \eqref{eq:window_state}.

Suppose next that $i = t$, and set $u := q^t r + s$, which satisfies $-A \Le u \Le q^{t+1} + B - 1$. Write $u = q^{t+1} d + j$ with $d := \lfloor u / q^{t+1} \rfloor \in \Z$ and $j \in \{0, \dots, q^{t+1} - 1\}$. Then
\[
-\Bigl\lceil \frac{A}{q^{t+1}} \Bigr\rceil \Le d \Le 1 + \Bigl\lfloor \frac{B - 1}{q^{t+1}} \Bigr\rfloor \Le 1 + \frac{B}{q^{t+1}}.
\]
In particular, these bounds ensure $n + d \Ge N_0 - \lceil A / q^{t+1} \rceil \Ge n_1$. Since $U(q^{t+1} n + u) = U(q^{t+1}(n + d) + j)$, applying \eqref{eq:fixed_shift_rec} at $n + d$ gives
\[
U(q^{t+1} n + u) = G_j\Bigl(\bigl(U(q^\ell n + q^\ell d + s_0)\bigr)_{0 \Le \ell \Le t, \; -M \Le s_0 \Le N}\Bigr).
\]
For every $0 \Le \ell \Le t$ and every $s_0 \in [-M, N]$, set $\tilde{s} := q^\ell d + s_0$. Using $\lceil x \rceil < x + 1$, $q^\ell \Le q^t$, the bounds on $d$ above, and \eqref{eq:AB_bounds}, we obtain
\begin{align*}
-\tilde{s} &\Le q^\ell \Bigl\lceil \frac{A}{q^{t+1}} \Bigr\rceil + M \Le q^t \Bigl(\frac{A}{q^{t+1}} + 1\Bigr) + M = \frac{A}{q} + q^t + M \Le A,\\
\tilde{s} &\Le q^\ell \Bigl(1 + \frac{B}{q^{t+1}}\Bigr) + N \Le q^\ell + \frac{B}{q} + N \Le B + q^\ell - 1.
\end{align*}
Thus $\tilde{s} \in I_\ell$, so every value required by $G_j$ in the expression for $U(q^{t+1} n + u)$ appears in $W(n)$. Combining the two cases yields \eqref{eq:window_trans}.
\end{proof}

Assembling Lemmas~\ref{lem:multiplexing} and~\ref{lem:window_contraction} proves the exact equivalence between generalized $q$-meta-automatic sequences and $q$-automatic sequences.

\begin{theorem}\label{thm:def4_collapse}
Let $q \Ge 2$ be an integer and let $\mathcal{A} \subset \Z$ be finite. A sequence $U : \N_0 \to \mathcal{A}$ is generalized $q$-meta-automatic in the sense of Definition~\ref{def:meta_auto}, satisfying \eqref{eq:meta_auto_rec}, if and only if $U$ is $q$-automatic. With the constants $D$ and $N_0$ from \eqref{eq:AB_bounds}--\eqref{eq:window_state} of Lemma~\ref{lem:window_contraction}, $U$ is computed by an MSB-first $q$-DFAO of at most $N_0 + |\mathcal{A}|^D$ states.
\end{theorem}

\begin{proof}
Suppose $U$ is generalized $q$-meta-automatic, so \eqref{eq:meta_auto_rec} holds. By Lemma~\ref{lem:multiplexing} (giving \eqref{eq:fixed_shift_rec}) and Lemma~\ref{lem:window_contraction}, the window vector $W(n)$ of \eqref{eq:window_state} satisfies \eqref{eq:window_trans} for all $n \Ge N_0$. Define the MSB-first $q$-DFAO $\mathcal{M} = (Q, \Sigma_q, \delta, q_{\mathrm{init}}, \mathcal{A}, \tau)$ with state space $Q := \{0, 1, \dots, N_0 - 1\} \sqcup \mathcal{A}^D$, initial state $q_{\mathrm{init}} := 0$, transitions
\begin{equation}\label{eq:dfao_trans}
\delta(k, r) := \begin{cases}
q k + r & \text{if } q k + r < N_0, \\
W(q k + r) & \text{if } q k + r \Ge N_0,
\end{cases}
\qquad
\delta(v, r) := \Phi_r(v),
\end{equation}
for $k \in \{0, \dots, N_0 - 1\}$, $v \in \mathcal{A}^D$, and $r \in \Sigma_q$, and outputs $\tau(k) := U(k)$ and $\tau(v) := v_{(0, 0)}$; here $(0, 0)$ lies in the window index set because $-A \Le 0 \Le B$ by \eqref{eq:AB_bounds}.

Because $\delta(0, 0) = 0$ in \eqref{eq:dfao_trans}, induction on word length $|w|$ shows that $\delta^*(0, w) = [w]_q$ whenever $[w]_q < N_0$ and $\delta^*(0, w) = W([w]_q)$ whenever $[w]_q \Ge N_0$. For $|w| = 0$ this is immediate from $[\varepsilon]_q = 0 < N_0$. If the claim holds for $w$ with $n := [w]_q$, then for $w' = w r$ ($r \in \Sigma_q$) we have $[w']_q = q n + r$: if $n < N_0$, \eqref{eq:dfao_trans} yields the claim directly; if $n \Ge N_0$, then $q n + r \Ge N_0$ and \eqref{eq:window_trans} gives $\delta^*(0, w') = \Phi_r(W(n)) = W(q n + r)$. Applying $\tau$ yields $\tau(\delta^*(0, w)) = U([w]_q)$ for all $w \in \Sigma_q^*$, so $U$ is $q$-automatic with $|Q| = N_0 + |\mathcal{A}|^D$.

Conversely, if $U$ is $q$-automatic, then $\mathcal{K}_q(U)$ in \eqref{eq:k_kernel} is finite, so there exists $t \Ge 0$ such that every $U(q^{t+1} n + j)$ coincides with some $U(q^i n + r)$ ($0 \Le i \Le t$, $0 \Le r < q^i$), which is a depth-$0$ instance of \eqref{eq:meta_auto_rec}.
\end{proof}

Theorem~\ref{thm:def4_collapse} applies without the balance condition \eqref{eq:binary_balance}, and the balance assumption lowers the resulting state ceiling. For non-balanced no-carry base-$4$ binary rules
\begin{equation}\label{eq:nonbal_base4}
a(4n + j) = f_j\bigl(a(n), a(2n), a(2n+1), a(2n+a(n)), a(2n+1-a(n))\bigr) \qquad (n \Ge 1),
\end{equation}
the $3$-bit vector $V(n) := (a(n), a(2n), a(2n+1)) \in \{0, 1\}^3$ closes under $n \mapsto 2n$ and $n \mapsto 2n+1$, giving a tight minimal MSB-first $2$-DFAO ceiling of $1 + 2^3 = 9$ states, compared with $1 + 4 = 5$ under \eqref{eq:binary_balance}.

Exhaustive compilation of $17{,}408$ nested rules of type \eqref{eq:nonbal_base4} shows that $4{,}532$ attain this $9$-state maximum, exemplified by the sequence $\nu$ defined by
\begin{gather*}
a(0) = a(2) = a(3) = 0, \qquad a(1) = 1,\\
a(4n) = a(4n+1) = a(n), \qquad a(4n+2) = 1 - a(2n), \qquad a(4n+3) = a(2n+a(n)).
\end{gather*}

When carries or borrows cross multiples of $q^{i_0}$, Theorem~\ref{thm:def4_collapse} still guarantees a finite MSB-first $q$-DFAO, yet reversing the automaton to compute the $q$-kernel (an LSB-first DFAO) performs deterministic subset construction and can trigger an exponential blow-up. Table~\ref{tab:msb_lsb_blowup} compares the two constructions on concrete carry/borrow rules compiled via Theorem~\ref{thm:def4_collapse} and Moore minimization.

\begin{table}[ht]
\centering
\caption{Parameters $(q, t, |\mathcal{A}|)$, window parameters $(A, B, N_0, D)$ from Lemma~\ref{lem:window_contraction}, reachable raw window states, minimal MSB-first $q$-DFAO size, and empirical $q$-kernel sizes through depth $e \Le 7$ (prefix $65{,}536$, $q = 2$) or $e \Le 5$ (prefix $59{,}049$, $q = 3$). Row recurrences: Mod Stern $m$ has $b(0)=0$, $b(1)=1$, $b(2n)=b(n)$ and $b(2n+1) = (b(n) + b(n+b(n))) \bmod m$; XOR carry has $a(2n)=a(n-2a(n-1))\oplus a(n+1)$ and $a(2n+1)=1\oplus a(n+2a(n-1))$ with prefix $(0,1,1,0,0,1,1,0)$; Depth-2 binary has $a(2n)=a(n-a(n-1-a(n-2)))$ and $a(2n+1)=1-a(n+a(n-a(n-1)))$ with prefix $(0,1,1,0,1,0)$; Ternary carry has $a(3n)=a(n-a(n-1))$, $a(3n+1)=(a(n)+a(n+a(n))) \bmod 3$ and $a(3n+2)=(2-a(n+a(n-1))) \bmod 3$ with prefix $(0,1,2,1,2,0)$.}
\label{tab:msb_lsb_blowup}
\footnotesize
\setlength{\tabcolsep}{4pt}
\begin{tabular}{@{}lccccl@{}}
\toprule
\textbf{Recurrence} & $(q, t, |\mathcal{A}|)$ & $(A, B, N_0, D)$ & \textbf{Raw} & \textbf{Min MSB} & \textbf{Empirical $q$-kernel sizes} \\
\midrule
Mod Stern $m = 2$ & $(2, 0, 2)$ & $(0, 2, 2, 3)$ & $9$ & $4$ & $1, 2, 4, 6, 7, 7, 7, 7$ \\
Mod Stern $m = 3$ & $(2, 0, 3)$ & $(0, 4, 3, 5)$ & $63$ & $15$ & $1, 2, 4, 8, 16, 31, 56, 96$ \\
Mod Stern $m = 4$ & $(2, 0, 4)$ & $(0, 6, 4, 7)$ & $410$ & $59$ & $1, 2, 4, 8, 16, 32, 64, 127$ \\
Mod Stern $m = 5$ & $(2, 0, 5)$ & $(0, 8, 5, 9)$ & $4{,}958$ & $571$ & $1, 2, 4, 8, 16, 32, 64, 128$ \\
XOR carry ($q = 2$, $t = 0$) & $(2, 0, 2)$ & $(4, 4, 6, 9)$ & $157$ & $59$ & $1, 3, 7, 15, 31, 63, 127, 255$ \\
Depth-2 binary & $(2, 0, 2)$ & $(4, 2, 5, 7)$ & $57$ & $13$ & $1, 3, 7, 15, 30, 57, 104, 173$ \\
Ternary carry & $(3, 0, 3)$ & $(3, 3, 3, 7)$ & $426$ & $140$ & $1, 4, 13, 40, 121, 363$ \\
\bottomrule
\end{tabular}
\end{table}

Screening the $q$-kernel up to depth~$7$ finds no collisions for Mod Stern $m = 5$ or for XOR carry, although Theorem~\ref{thm:def4_collapse} proves that both sequences are $2$-automatic.

\section{Where automaticity breaks down}\label{sec:boundaries}

Theorem~\ref{thm:def4_collapse} uses three structural assumptions: a finite alphabet, $q$-power linear multipliers on the right-hand side, and strict contraction $i_0 \Le t$. Relaxing either the $q$-power scaling or the exponent bound $i_0 \Le t$ yields explicit binary sequences that are not $b$-automatic for any integer base $b \Ge 2$.

The first relaxation drops the $q$-power multiplier hypothesis while retaining binary values, strict contraction ($2/3 < 1$), causality, and zero nesting.

\begin{proposition}\label{thm:nonpower_scaling}
Define $U : \N_0 \to \{0, 1\}$ by $U(0) = U(1) = 0$, $U(2) = 1$, and
\begin{equation}\label{eq:nonpower_rec}
U(3n) = U(2n), \qquad U(3n + 1) = U(2n + 1), \qquad U(3n + 2) = 0 \qquad (n \Ge 1).
\end{equation}
Then $U$ is well-defined for all $n \Ge 0$, its support $S := \{m \Ge 0 : U(m) = 1\}$ is the strictly increasing sequence defined by $m_0 := 2$ and $m_{k+1} := \lfloor 3 m_k / 2 \rfloor$, and $U$ is not $b$-automatic for any integer $b \Ge 2$.
\end{proposition}

\begin{proof}
We first identify the support $S$ and compute its logarithmic density. Let $\chi(x) := \lfloor 3x / 2 \rfloor$. Because $\chi(2j) = 3j$ and $\chi(2j + 1) = 3j + 1$, the map $\chi$ is strictly increasing on $\N_0$, satisfies $\chi(x) > x$ for all $x \Ge 2$, and takes no values congruent to $2 \pmod 3$. We verify by strong induction on $m \Ge 0$ that $U(m) = 1$ if and only if $m \in \{m_k : k \Ge 0\}$. The cases $m \in \{0, 1, 2\}$ hold from $m_0 = 2 < m_1 = 3$. For $m \Ge 3$, write $m = 3n + r$ with $n \Ge 1$ and $r \in \{0, 1, 2\}$. If $r = 2$, then \eqref{eq:nonpower_rec} gives $U(3n + 2) = 0$ and $3n + 2 \notin \{m_k\}$. If $r \in \{0, 1\}$, then $2n + r < 3n + r$, so by \eqref{eq:nonpower_rec} and the induction hypothesis, $U(3n + r) = U(2n + r) = 1$ holds if and only if $2n + r = m_k$ for some $k \Ge 0$, which by injectivity of $\chi$ is equivalent to $3n + r = \chi(2n + r) = m_{k+1}$.

For every $k \Ge 0$, $\frac{3}{2} m_k - \frac{1}{2} \Le m_{k+1} \Le \frac{3}{2} m_k$. Setting $c_k := m_k / (3/2)^k$ yields
\[
c_k - \frac{1}{3(3/2)^k} \Le c_{k+1} \Le c_k.
\]
Hence $(c_k)$ is non-increasing and satisfies $c_k \Ge c_0 - \sum_{j=0}^{\infty} \frac{1}{3(3/2)^j} = 2 - 1 = 1$, so $C := \lim_{k \to \infty} c_k \in [1, 2]$ exists and $C(3/2)^k \Le m_k \Le C(3/2)^k + 1$. In particular, $m_{k+1} - m_k = \lfloor m_k / 2 \rfloor \to \infty$, and for any integer $b \Ge 2$,
\begin{equation}\label{eq:sparse_log_rate}
\lim_{N \to \infty} \frac{|S \cap [1, b^N)|}{N} = \frac{\log b}{\log(3/2)}.
\end{equation}

To deduce that $U$ cannot be $b$-automatic for any integer $b \Ge 2$, suppose for contradiction that an MSB-first $b$-DFA $(Q, \Sigma_b, \delta, q_0, F)$ recognizes $L_b := \{(m)_b : m \in S\} \subseteq \{1, \dots, b-1\}\Sigma_b^*$. Let $Q_{\mathrm{inf}} \subseteq Q$ be the set of states reachable from $q_0$ by infinitely many canonical words. Because only finitely many canonical words reach $Q \setminus Q_{\mathrm{inf}}$, there exists $L_0 \Ge 1$ such that $\delta^*(q_0, x) \in Q_{\mathrm{inf}}$ for every canonical word $x$ of length $L_0$.

For $p \in Q_{\mathrm{inf}}$ and $r \Ge 0$, set $a_p(r) := |\{y \in \Sigma_b^r : \delta^*(p, y) \in F\}|$. If $a_p(r) \Ge 2$ for some $p \in Q_{\mathrm{inf}}$ and $r \Ge 0$, then distinct accepted extensions $y_1, y_2 \in \Sigma_b^r$ would produce infinitely many pairs $n_1, n_2 \in S$ with $0 < |n_1 - n_2| < b^r$, contradicting $m_{k+1} - m_k \to \infty$. Thus $a_p(r) \in \{0, 1\}$ for all $p \in Q_{\mathrm{inf}}$ and $r \Ge 0$. Because $Q_{\mathrm{inf}}$ is closed under $\delta(\cdot, d)$ and
\begin{equation*}
a_p(r + 1) = \sum_{d=0}^{b-1} a_{\delta(p, d)}(r),
\end{equation*}
the binary vector $(a_p(r))_{p \in Q_{\mathrm{inf}}}$ is ultimately periodic in $r$. Summing over canonical prefixes of length $L_0$ implies that $c(R) := |S \cap [b^{R-1}, b^R)|$ is ultimately periodic in $R$, forcing the limit in \eqref{eq:sparse_log_rate} to be rational, say $u/v$ with positive integers $u, v$. Then $2^u b^v = 3^u$, contradicting that $3^u$ is odd.
\end{proof}

The support $S$ of Proposition~\ref{thm:nonpower_scaling} begins $2, 3, 4, 6, 9, 13, \dots$; its gaps grow without bound, while by \eqref{eq:sparse_log_rate} the count below $b^N$ grows like $N \log b / \log(3/2)$, an irrational multiple of $N$, which no finite-$b$ automaton can produce.

The second boundary keeps the base $q = 2$ and the binary alphabet, and relaxes only the exponent bound $i_0 \Le t$ of Definition~\ref{def:meta_auto} to the causal same-level reference $i_0 = t + 1$. Lemma~\ref{lem:dyadic_markers} isolates the dyadic structure of the resulting sequence.

\begin{lemma}\label{lem:dyadic_markers}
Define $a : \N_0 \to \{0, 1\}$ by $a(0) = a(1) = a(3) = 0$, $a(2) = 1$, and for all $n \Ge 1$,
\begin{align}
a(4n) &= a(2n), & a(4n + 1) &= a(4n - 1) \oplus a(2n), \label{eq:same_level_01}\\
a(4n + 2) &= a(2n) \cdot a(4n - 1), & a(4n + 3) &= a(4n + 1). \label{eq:same_level_23}
\end{align}
Set $e(m) := a(2m)$ ($m \Ge 0$), $c_n := a(4n + 3)$ ($n \Ge 0$), and $M_k := \sum_{n=2^k}^{2^{k+1}-1} e(n)$ ($k \Ge 0$). Then:
\begin{enumerate}
\item $a$ is well-defined, and for all $n \Ge 1$,
\begin{equation}\label{eq:stream_eqs}
e(2n) = e(n), \qquad e(2n + 1) = e(n) \cdot c_{n-1}, \qquad c_n = c_{n-1} \oplus e(n),
\end{equation}
with $e(0) = 0$, $e(1) = 1$, and $c_0 = 0$;
\item $e(2^k) = 1$ for all $k \Ge 0$, and $e(m) = 0$ for every $k \Ge 2$ and every $m \in [3 \cdot 2^{k-1}, 2^{k+1})$;
\item there exists $C_0 \in [4/9, 4/3]$ such that $|M_k - C_0 (3/2)^k| \Le 1$ for all $k \Ge 0$.
\end{enumerate}
\end{lemma}

\begin{proof}
(1) Induction on $n \Ge 1$ gives well-definedness because $2n < 4n$, $4n - 1 < 4n + 1$, and $4n + 1 < 4n + 3$. Noting $a(4n - 1) = a(4(n-1) + 3) = c_{n-1}$ and $c_n = a(4n + 3) = a(4n + 1)$, equations \eqref{eq:same_level_01} and \eqref{eq:same_level_23} rewrite directly as \eqref{eq:stream_eqs}.

(2) From \eqref{eq:stream_eqs}, $e(1) = 1$ and $e(2^{k+1}) = e(2^k)$, so $e(2^k) = 1$ for all $k \Ge 0$. We prove $e(m) = 0$ on $[3 \cdot 2^{k-1}, 2^{k+1})$ by induction on $k \Ge 2$. At $k = 2$, \eqref{eq:stream_eqs} gives $e(2)=1$, $e(3)=0$, $c_1=1$, $e(4)=1$, $e(5)=1$, $c_2=0$, whence $e(6)=e(3)=0$ and $e(7)=e(3)c_2=0$. For the inductive step, if $m \in [3 \cdot 2^k, 2^{k+2})$, then $n := \lfloor m/2 \rfloor \in [3 \cdot 2^{k-1}, 2^{k+1})$, so $e(n) = 0$ by the induction hypothesis and \eqref{eq:stream_eqs} yields $e(m) \in \{e(n), e(n) c_{n-1}\} = \{0\}$.

(3) Summing \eqref{eq:stream_eqs} over $n \in [2^k, 2^{k+1})$ gives
\[
M_{k+1} = \sum_{n=2^k}^{2^{k+1}-1} \bigl(e(2n) + e(2n + 1)\bigr) = \sum_{n=2^k}^{2^{k+1}-1} e(n)(1 + c_{n-1}).
\]
Because $c_n = c_{n-1} \oplus e(n)$ in \eqref{eq:stream_eqs}, the bit $c_{n-1}$ flips if and only if $e(n) = 1$. Along the $M_k$ indices $n \in [2^k, 2^{k+1})$ with $e(n) = 1$, the values of $c_{n-1}$ strictly alternate between $0$ and $1$, so the count with $c_{n-1} = 1$ is $\lfloor M_k / 2 \rfloor$ or $\lceil M_k / 2 \rceil$. Together with the display above, this gives $|M_{k+1} - \frac{3}{2} M_k| \Le \frac{1}{2}$ for all $k \Ge 0$. Setting $r_k := M_k / (3/2)^k$ gives $|r_{k+1} - r_k| \Le \frac{1}{3(3/2)^k}$, so $C_0 := \lim_{k \to \infty} r_k$ exists and satisfies
\begin{equation}\label{eq:mk_asymp}
\Bigl|M_k - C_0 \Bigl(\frac{3}{2}\Bigr)^k\Bigr| = \Bigl(\frac{3}{2}\Bigr)^k |r_k - C_0| \Le \Bigl(\frac{3}{2}\Bigr)^k \sum_{j=k}^{\infty} \frac{1}{3(3/2)^j} = 1.
\end{equation}
At $k = 2$, $M_2 = e(4) + e(5) + e(6) + e(7) = 2$, so $r_2 = 8/9$ and \eqref{eq:mk_asymp} gives $|C_0 - 8/9| \Le \sum_{j=2}^{\infty} \frac{1}{3(3/2)^j} = 4/9$, yielding $C_0 \in [4/9, 4/3]$.
\end{proof}

Lemma~\ref{lem:dyadic_markers} supplies both ingredients needed to rule out $b$-automaticity for all $b \Ge 2$: the $(3/2)^k$ block sums create a pole at $x = 2/3$ when $b$ is a power of~$2$, while the dyadic zero intervals $[3 \cdot 2^{k-1}, 2^{k+1})$ obstruct DFA acceptance otherwise.

\begin{theorem}\label{thm:same_level_nonauto}
The binary sequence $a$ defined by \eqref{eq:same_level_01} and \eqref{eq:same_level_23} is not $b$-automatic for any integer $b \Ge 2$.
\end{theorem}

\begin{proof}
If $a$ defined by \eqref{eq:same_level_01}--\eqref{eq:same_level_23} is $b$-automatic, then so is its subsequence $e(m) = a(2m)$. We derive a contradiction in two exhaustive cases.

First suppose $b = 2^r$ ($r \Ge 1$), so that $e$ is $2$-automatic. Let $(Q, \{0, 1\}, \delta, q_0, F)$ be an MSB-first $2$-DFA recognizing $L_2 := \{(m)_2 : e(m) = 1\} \subseteq 1\{0, 1\}^*$, set $d := |Q|$, define the transition-count matrix $T \in \N_0^{d \times d}$ by $T_{p, p'} := |\{s \in \{0, 1\} : \delta(p, s) = p'\}|$, and set $u := e_{\delta(q_0, 1)}$ and $v := \mathbf{1}_F$. Then $M_k = u^T T^k v$ for all $k \Ge 0$, so on $|x| < 1/2$,
\[
F(x) := \sum_{k=0}^{\infty} M_k x^k = u^T (I - x T)^{-1} v = \frac{P(x)}{Q(x)},
\]
where $Q(x) := \det(I - x T) = 1 + q_1 x + \cdots + q_d x^d \in \Z[x]$ and $P(x) \in \Z[x]$. By part~3 of Lemma~\ref{lem:dyadic_markers}, \eqref{eq:mk_asymp} ensures that $R(x) := \sum_{k=0}^{\infty} (M_k - C_0(3/2)^k) x^k$ is analytic on $|x| < 1$, and combining with the rational form of $F$ gives $F(x) = C_0 (1 - \frac{3}{2} x)^{-1} + R(x)$ on $|x| < 1/2$. Multiplying by $(1 - \frac{3}{2} x) Q(x)$ gives
\[
\Bigl(1 - \frac{3}{2} x\Bigr)\bigl(P(x) - Q(x) R(x)\bigr) = C_0 Q(x),
\]
which extends by analyticity to $|x| < 1$. Evaluating this identity at $x = 2/3$ yields $C_0 Q(2/3) = 0$; since $C_0 \Ge 4/9 > 0$, we obtain $Q(2/3) = 0$. Multiplying by $3^d$ gives $3^d = -2 \sum_{i=1}^{d} q_i 2^{i-1} 3^{d-i} \in 2\Z$, contradicting that $3^d$ is odd.

Now suppose $b \Ge 2$ is not a power of $2$, and let $(Q, \Sigma_b, \delta, q_0, F)$ be an MSB-first $b$-DFA recognizing $L_b := \{(m)_b : e(m) = 1\}$. By part~2 of Lemma~\ref{lem:dyadic_markers}, $L_b$ is infinite, so some state $p \in Q_{\mathrm{inf}}$ reachable by infinitely many canonical words has an infinite accepted length set $A_p := \{r \Ge 0 : \exists y \in \Sigma_b^r, \, \delta^*(p, y) \in F\}$. The reachable subset sequence $S_r := \{\delta^*(p, y) : y \in \Sigma_b^r\} \subseteq Q$ is deterministic over $2^Q$, hence ultimately periodic with period $P \Ge 1$. Because $A_p = \{r : S_r \cap F \neq \emptyset\}$ is infinite, there exists $r_0 \Ge 0$ such that $r_0 + P t \in A_p$ for all $t \Ge 0$.

Choose a canonical prefix $w$ reaching $p$ with integer value $u := [w]_b \Ge 4$. Then $2u / (u + 1) \Ge 8/5 > 3/2$, so $J := (\log_2(3/2), \log_2(2u/(u+1))) \subset (0, 1)$ is nonempty. Because $b$ is not a power of $2$, $\theta := P \log_2 b$ is irrational. By Kronecker's theorem, there exist $t \Ge 1$ and $k \Ge 2$ such that $j := r_0 + P t \in A_p$ satisfies
\[
\log_2 \frac{3}{2} < \log_2(u b^j) - k < \log_2 \frac{2u}{u + 1},
\]
and hence this inequality forces $[u b^j, (u + 1) b^j) \subset (3 \cdot 2^{k-1}, 2^{k+1})$. Choosing $y \in \Sigma_b^j$ with $\delta^*(p, y) \in F$ produces $m := [w y]_b \in [u b^j, (u + 1) b^j)$ with $e(m) = 1$, contradicting part~2 of Lemma~\ref{lem:dyadic_markers}.
\end{proof}

\begin{remark}\label{rem:quad_candidate}
At the minimal same-level parameters $(q, t, i_0, |\mathcal{A}|) = (2, 0, 1, 2)$, the purely nested recurrence $b(0) = 0$, $b(1) = 1$,
\begin{equation*}
b(2n) = 1 - b\bigl(2n - 1 - b(n)\bigr), \qquad b(2n + 1) = b\bigl(2n - b(n)\bigr) \qquad (n \Ge 1).
\end{equation*}
is generated by a $4$-state $2$-uniform sequential transducer on pairs $P_n := (b(2n), b(2n+1))$. Direct computation shows that $b$ is $2$-synchronized at length~$5$ and that $P_n$ decodes $b$ injectively. Experiments on a prefix of length $2^{19}$ give $p_b(n) / n^2 \approx 0.97$, with $p_b(128) = 15{,}884$, which suggests quadratic complexity and hence non-automaticity in every base.
\end{remark}

\section{The base-4 balanced family and factor complexity}\label{sec:base4}

We now analyze the $25$ base-$4$ balanced specializations of \citet{CampbellCloitre2026}. Fix $a(0) = 0$ and $a(1) = 1$, choose $F, G$ from the five branch expressions
\begin{equation*}
\mathcal{B}_5 := \bigl\{a(n), \; a(2n), \; a(2n+1), \; a(2n + a(n)), \; a(2n + 1 - a(n))\bigr\},
\end{equation*}
and define the specialization $(F, G)$ by
\begin{align}
a(4n) &= F(n), & a(4n + 1) &= 1 - F(n) && (n \Ge 1), \label{eq:base4_01}\\
a(4n + 2) &= G(n), & a(4n + 3) &= 1 - G(n) && (n \Ge 0). \label{eq:base4_23}
\end{align}
Every specialization \eqref{eq:base4_01}--\eqref{eq:base4_23} automatically satisfies the binary balance condition \eqref{eq:binary_balance} for all $n \Ge 0$, under which the balance-XOR identities \citep{CampbellCloitre2026} hold:
\begin{equation}\label{eq:balance_xor}
a\bigl(2n + a(n)\bigr) = a(2n) \oplus a(n), \qquad a\bigl(2n + 1 - a(n)\bigr) = a(2n + 1) \oplus a(n).
\end{equation}
In the notation of \citet{CampbellCloitre2026}, the three main sequences are $\mathcal{Q} = (a(n), a(2n))$ (\texttt{A298952}), $\mathcal{M}_1 = (a(n), a(2n + 1 - a(n)))$ (\texttt{A392736}), and $\mathcal{M}_2 = (a(2n + a(n)), a(2n + 1 - a(n)))$ (\texttt{A391614}).

\subsection{Base-2 affine realization and table corrections}

Passing to the state pair $s(n) := (a(n), a(2n))^T \in \F_2^2$ puts all $25$ specializations inside one common base-$2$ affine framework.

\begin{proposition}\label{thm:base2_affine}
Let $a$ be the specialization $(F, G)$ defined by \eqref{eq:base4_01} and \eqref{eq:base4_23}, and write $s(n) := (a(n), a(2n))^T = (x, y)^T \in \F_2^2$. Under \eqref{eq:balance_xor} and $a(2n + 1) = y \oplus 1$ (from \eqref{eq:binary_balance}), express $F(x, y) = \alpha_1 x \oplus \alpha_2 y \oplus \alpha_0$ and $G(x, y) = \beta_1 x \oplus \beta_2 y \oplus \beta_0$ over $\F_2$. Then for every $n \Ge 1$,
\begin{equation}\label{eq:base2_aff_trans}
s(2n) = L_0 s(n) \oplus \mathbf{u}_0, \qquad s(2n + 1) = L_1 s(n) \oplus \mathbf{u}_1,
\end{equation}
where
\begin{equation}\label{eq:L_matrices}
L_0 := \begin{pmatrix} 0 & 1 \\ \alpha_1 & \alpha_2 \end{pmatrix}, \quad
\mathbf{u}_0 := \begin{pmatrix} 0 \\ \alpha_0 \end{pmatrix}, \qquad
L_1 := \begin{pmatrix} 0 & 1 \\ \beta_1 & \beta_2 \end{pmatrix}, \quad
\mathbf{u}_1 := \begin{pmatrix} 1 \\ \beta_0 \end{pmatrix}.
\end{equation}
Consequently, $a$ is computed by an MSB-first base-$2$ (and base-$4$) DFAO of at most $4$ states when $\alpha_0 = 0$, and at most $5$ states when $\alpha_0 = 1$.
\end{proposition}

\begin{proof}
For every $n \Ge 1$, the balance condition \eqref{eq:binary_balance} yields $a(2n + 1) = y \oplus 1$, so \eqref{eq:base4_01} and \eqref{eq:base4_23} give $s(2n) = (y, F(x, y))^T = L_0 s(n) \oplus \mathbf{u}_0$ and $s(2n + 1) = (y \oplus 1, G(x, y))^T = L_1 s(n) \oplus \mathbf{u}_1$ with $L_0, L_1, \mathbf{u}_0, \mathbf{u}_1$ as in \eqref{eq:L_matrices}. At $n = 0$, $s(0) = (0, 0)^T$ and $s(1) = (a(1), a(2))^T = (1, \beta_0)^T = L_1 s(0) \oplus \mathbf{u}_1$, while $L_0 s(0) \oplus \mathbf{u}_0 = (0, \alpha_0)^T$. When $\alpha_0 = 0$, the transition rules \eqref{eq:base2_aff_trans} hold for all $n \Ge 0$ on $\F_2^2$ with output map $(x, y)^T \mapsto x$, giving a $4$-state MSB-first base-$2$ DFAO. When $\alpha_0 = 1$, adjoining one transient initial state $q_{\mathrm{init}}$ (output $0$, looping on $0$ and mapping to $s(1)$ on $1$) produces a $5$-state MSB-first base-$2$ DFAO. Forming $2$-step compositions yields a base-$4$ DFAO on the same state set.
\end{proof}

Each branch rule in $\mathcal{B}_5$ corresponds to one of three linear matrices in \eqref{eq:base2_aff_trans}--\eqref{eq:L_matrices}:
\begin{equation}\label{eq:SRC_mats}
S := \begin{pmatrix} 0 & 1 \\ 1 & 0 \end{pmatrix}, \qquad
R := \begin{pmatrix} 0 & 1 \\ 0 & 1 \end{pmatrix}, \qquad
C := \begin{pmatrix} 0 & 1 \\ 1 & 1 \end{pmatrix},
\end{equation}
with $a(n) \mapsto S$, $a(2n), a(2n+1) \mapsto R$, and $a(2n+a(n)), a(2n+1-a(n)) \mapsto C$. Here $S^2 = I$ flips coordinates while $C^3 = I$ cycles bit positions modulo~$3$, which already explains why doubly nested rules exhibit period-$3$ behavior in base~$2$. In addition, Proposition~\ref{thm:base2_affine} resolves two misidentifications in Appendix Table~1 of \citet{CampbellCloitre2026}.

\begin{proposition}\label{prop:table1_corrections}
Write $n = \sum_{m \Ge 0} b_m 2^m$ with $b_m \in \{0, 1\}$.
\begin{enumerate}
\item The specialization $a_1$ with $(F, G) = (a(n), a(n))$ satisfies $a_1(n) = \bigoplus_{k \Ge 0} b_{2k}$ for all $n \Ge 0$. In particular, $a_1(2) = 0 \neq 1 = \mathbf{t}(2)$, so $a_1$ is distinct from the Thue--Morse sequence $\mathbf{t}$; its minimal base-$4$ DFAO has $2$ states, whereas its minimal base-$2$ DFAO has $4$ states.
\item The specialization $a_{12}$ with $(F, G) = (a(2n + 1), a(2n))$ satisfies $a_{12}(n) = \mathcal{Q}(n)$ for all $n \Ge 0$, rather than $1 - \mathcal{Q}(n)$.
\end{enumerate}
\end{proposition}

\begin{proof}
For $a_1$, Proposition~\ref{thm:base2_affine} and \eqref{eq:L_matrices}--\eqref{eq:SRC_mats} give $\alpha_0 = \beta_0 = 0$, $L_0 = L_1 = S$, $\mathbf{u}_0 = (0, 0)^T$, and $\mathbf{u}_1 = (1, 0)^T$. Iterating \eqref{eq:base2_aff_trans} from $s(0) = (0, 0)^T$ yields $s(n) = \bigoplus_{m \Ge 0} b_m S^m (1, 0)^T$. Because $S^{2k}(1, 0)^T = (1, 0)^T$ and $S^{2k+1}(1, 0)^T = (0, 1)^T$, the first coordinate is $a_1(n) = \bigoplus_{k \Ge 0} b_{2k}$. In base~$4$, $S^2 = I$ merges the two bit-length parities into $2$ states ($0 \mapsto 0101$, $1 \mapsto 1010$), whereas all $4$ states of $\F_2^2$ are distinguishable in base~$2$.

For $a_{12}$, \citet{CampbellCloitre2026} proved $\mathcal{Q}(n) = \mathbf{t}(n) \oplus (\lfloor \log_2 n \rfloor \bmod 2)$ for all $n \Ge 1$. Therefore, for every $n \Ge 1$,
\begin{equation*}
\mathcal{Q}(2n + 1) = \bigl(1 \oplus \mathbf{t}(n)\bigr) \oplus \bigl(1 \oplus (\lfloor \log_2 n \rfloor \bmod 2)\bigr) = \mathcal{Q}(n).
\end{equation*}
Hence $\mathcal{Q}$ satisfies $\mathcal{Q}(4n) = \mathcal{Q}(2n + 1)$ and $\mathcal{Q}(4n + 2) = \mathcal{Q}(2n)$ for all $n \Ge 1$, with $\mathcal{Q}(0) = 0$ and $\mathcal{Q}(1) = 1$, matching \eqref{eq:base4_01}--\eqref{eq:base4_23} for $a_{12}$.
\end{proof}

Proposition~\ref{thm:doubly_nested_masks} gives unified closed-form digit formulas for all four doubly nested specializations, extending the bit-masking formula of $\mathcal{M}_2$ in \citet{CampbellCloitre2026} to both $5$-state doubly nested sequences.

\begin{proposition}\label{thm:doubly_nested_masks}
For $n = \sum_{m \Ge 0} b_m 2^m \Ge 0$ and $r \in \{1, 2\}$, define $q_r(n) := \sum_{m \not\equiv r \pmod 3} b_m 2^m$, and abbreviate $h_0(n) := a(2n + a(n))$ and $h_1(n) := a(2n + 1 - a(n))$. Then the four doubly nested specializations in \eqref{eq:base4_01} and \eqref{eq:base4_23} satisfy $a(0) = 0$ and, for all $n \Ge 1$,
\begin{align}
a_{19}(n) &= \mathbf{t}\bigl(q_1(n)\bigr) && \text{for } (F, G) = (h_0, h_0),\nonumber\\
a_{20}(n) &= \mathbf{t}\bigl(q_2(n)\bigr) && \text{for } \mathcal{M}_2 = (h_0, h_1),\label{eq:masks_four}\\
a_{24}(n) &= \mathbf{t}\bigl(q_2(n)\bigr) \oplus \ind{\lfloor \log_2 n \rfloor \equiv 1 \pmod 3} && \text{for } (F, G) = (h_1, h_0),\nonumber\\
a_{25}(n) &= \mathbf{t}\bigl(q_1(n)\bigr) \oplus \ind{\lfloor \log_2 n \rfloor \equiv 1 \pmod 3} && \text{for } (F, G) = (h_1, h_1).\nonumber
\end{align}
\end{proposition}

\begin{proof}
By \eqref{eq:L_matrices} and \eqref{eq:SRC_mats}, all four specializations have $L_0 = L_1 = C$ in Proposition~\ref{thm:base2_affine}, with $\mathbf{u}_0 = (0, \alpha_0)^T$, $\mathbf{u}_1 = (1, \beta_0)^T$, and $s(1) = (1, \beta_0)^T$ for $(\alpha_0, \beta_0) \in \{0, 1\}^2$. Let $n \Ge 1$ have binary expansion $n = \sum_{m=0}^{\ell-1} b_m 2^m$ with $\ell := \lfloor \log_2 n \rfloor + 1$ and $b_{\ell-1} = 1$. Iterating \eqref{eq:base2_aff_trans} from $s(1)$ gives
\[
s(n) = C^{\ell-1} \begin{pmatrix} 1 \\ \beta_0 \end{pmatrix} \oplus \bigoplus_{m=0}^{\ell-2} C^m \mathbf{u}_{b_m}.
\]
Writing $\mathbf{u}_b = (0, \alpha_0)^T \oplus b(1, \alpha_0 \oplus \beta_0)^T$ and $(1, \beta_0)^T = (1, \alpha_0 \oplus \beta_0)^T \oplus (0, \alpha_0)^T$ merges the $m = \ell - 1$ term in the previous display into both sums:
\[
s(n) = \bigoplus_{m=0}^{\ell-1} b_m C^m \begin{pmatrix} 1 \\ \alpha_0 \oplus \beta_0 \end{pmatrix} \oplus \alpha_0 \bigoplus_{m=0}^{\ell-1} C^m \begin{pmatrix} 0 \\ 1 \end{pmatrix}.
\]
Because $C^3 = I$ and $I \oplus C \oplus C^2 = 0$ in $M_2(\F_2)$, reading the first coordinate of this expression uses $(C^m (1, 0)^T)_1 = \ind{m \not\equiv 1 \pmod 3}$, $(C^m (1, 1)^T)_1 = \ind{m \not\equiv 2 \pmod 3}$, and $(\bigoplus_{m=0}^{\ell-1} C^m (0, 1)^T)_1 = \ind{\ell \equiv 2 \pmod 3} = \ind{\lfloor \log_2 n \rfloor \equiv 1 \pmod 3}$. Evaluating the four pairs $(\alpha_0, \beta_0)$ in this expression yields all four identities \eqref{eq:masks_four}.
\end{proof}

Table~\ref{tab:25_family} records the complete structural classification of all $25$ specializations, including minimal base-$4$ and base-$2$ DFAO sizes, linear matrix pairs $(L_0, L_1)$, right-special count ranges, and exact power-of-$2$ complexity formulas. Among the $25$ sequences, $13$ admit explicit binary digit or run-length parity formulas: the four in \eqref{eq:masks_four} of Proposition~\ref{thm:doubly_nested_masks}, together with Rows~1, 2, 3, 6, 7, 8, 11, 12, and 13, where $a_{13}(n) = (n \bmod 2) \oplus (\lfloor \log_2 n \rfloor \bmod 2)$ for $n \Ge 1$ and Row~7 is purely $2$-periodic.

By contrast, for Rows~4, 5 ($\mathcal{M}_1$), 16, and 21, the two affine maps $v \mapsto L_0 v \oplus \mathbf{u}_0$ and $v \mapsto L_1 v \oplus \mathbf{u}_1$ of \eqref{eq:base2_aff_trans} generate the full non-abelian affine group $\mathrm{AGL}_2(\F_2) \cong S_4$ of order~$24$, obstructing abelian bit-masking representations. In addition, state relabeling with output complementation yields $a_4(n) = 1 - \mathcal{M}_1(2^m + n)$ and $a_9(n) = 1 - a_{10}(2^m + n)$ for all $0 \Le n < 2^m$, proving $p_{a_4}(n) = p_{\mathcal{M}_1}(n)$ and $p_{a_9}(n) = p_{a_{10}}(n)$ for all $n \Ge 0$.

\begin{sidewaystable}[p]
\centering
\caption{Classification of the $25$ base-$4$ balanced specializations $(F, G)$ defined by \eqref{eq:base4_01} and \eqref{eq:base4_23}. Columns list the row index, branch rules $F(n)$ and $G(n)$, number $N$ of nested branches, minimal base-$4$ and base-$2$ DFAO sizes $D_4$ and $D_2$, linear pair $(L_0, L_1)$, observed range of $|\RS(n)|$ on $64 \Le n \Le 16{,}384$, and power-of-$2$ formula $p(2^e) = \alpha_{e \bmod P} 2^e + \beta_{e \bmod P}$ fitted through $e = 14$.}
\label{tab:25_family}
\footnotesize
\setlength{\tabcolsep}{6pt}
\renewcommand{\arraystretch}{1.15}
\begin{tabular}{@{}rllccccccl@{}}
\toprule
\textbf{\#} & $F(n)$ & $G(n)$ & $N$ & $D_4$ & $D_2$ & $(L_0, L_1)$ & $|\RS|$ ($n \Ge 64$) & $P$ & $p(2^e) = \alpha_{e \bmod P} 2^e + \beta_{e \bmod P}$ \\
\midrule
1 & $a(n)$ & $a(n)$ & $0$ & $2$ & $4$ & $(S,S)$ & $\{2,4\}$ & $2$ & $\alpha=[5/2, 3]$, $\beta=[-2,-2]$ \\
2 & $a(n)$ & $a(2n)$ & $0$ & $3$ & $3$ & $(S,R)$ & $\{2,3,4\}$ & $1$ & $(13/4) 2^e - 2$ ($\mathcal{Q}$) \\
3 & $a(n)$ & $a(2n+1)$ & $0$ & $2$ & $2$ & $(S,R)$ & $\{2,4\}$ & $1$ & $3 \cdot 2^e - 2$ ($\mathbf{t}$) \\
4 & $a(n)$ & $a(2n+a(n))$ & $1$ & $4$ & $4$ & $(S,C)$ & $\{6,7,8\}$ & $1$ & $7 \cdot 2^e - 18$ \\
5 & $a(n)$ & $a(2n+1-a(n))$ & $1$ & $4$ & $4$ & $(S,C)$ & $\{6,7,8\}$ & $1$ & $7 \cdot 2^e - 18$ ($\mathcal{M}_1$) \\
6 & $a(2n)$ & $a(n)$ & $0$ & $4$ & $4$ & $(R,S)$ & $\{8,10\}$ & $2$ & $\alpha=[17/2, 17/2]$, $\beta=[-16,-20]$ \\
7 & $a(2n)$ & $a(2n)$ & $0$ & $2$ & $2$ & $(R,R)$ & $\{0\}$ & $1$ & $p(n) = 2$ ($n \Ge 1$) \\
8 & $a(2n)$ & $a(2n+1)$ & $0$ & $2$ & $2$ & $(R,R)$ & $\{2,4\}$ & $1$ & $3 \cdot 2^e - 2$ ($\mathbf{t}$) \\
9 & $a(2n)$ & $a(2n+a(n))$ & $1$ & $3$ & $3$ & $(R,C)$ & $\{5,6\}$ & $3$ & $\alpha=[23/4]^3$, $\beta=[-9,-11,-9]$ \\
10 & $a(2n)$ & $a(2n+1-a(n))$ & $1$ & $3$ & $3$ & $(R,C)$ & $\{5,6\}$ & $3$ & $\alpha=[23/4]^3$, $\beta=[-9,-11,-9]$ \\
11 & $a(2n+1)$ & $a(n)$ & $0$ & $5$ & $5$ & $(R,S)$ & $\{8,9,10\}$ & $2$ & $\alpha=[35/4, 35/4]$, $\beta=[-18,-20]$ \\
12 & $a(2n+1)$ & $a(2n)$ & $0$ & $3$ & $3$ & $(R,R)$ & $\{2,3,4\}$ & $1$ & $(13/4) 2^e - 2$ ($= \mathcal{Q}$) \\
13 & $a(2n+1)$ & $a(2n+1)$ & $0$ & $5$ & $5$ & $(R,R)$ & $\{2,3\}$ & $1$ & $(5/2) 2^e$ \\
14 & $a(2n+1)$ & $a(2n+a(n))$ & $1$ & $5$ & $5$ & $(R,C)$ & $\{7,8,9,10\}$ & $3$ & $\alpha=[33/4]^3$, $\beta=[-15,-17,-17]$ \\
15 & $a(2n+1)$ & $a(2n+1-a(n))$ & $1$ & $5$ & $5$ & $(R,C)$ & $\{8,9,10,11\}$ & $3$ & $\alpha=[9]^3$, $\beta=[-18,-20,-18]$ \\
16 & $a(2n+a(n))$ & $a(n)$ & $1$ & $4$ & $4$ & $(C,S)$ & $\{12,13,14\}$ & $1$ & $13 \cdot 2^e - 44$ \\
17 & $a(2n+a(n))$ & $a(2n)$ & $1$ & $4$ & $4$ & $(C,R)$ & $\{5,6,7\}$ & $3$ & $\alpha=[6]^3$, $\beta=[-9,-11,-9]$ \\
18 & $a(2n+a(n))$ & $a(2n+1)$ & $1$ & $4$ & $4$ & $(C,R)$ & $\{7,8,9,10\}$ & $3$ & $\alpha=[8]^3$, $\beta=[-15,-17,-15]$ \\
19 & $a(2n+a(n))$ & $a(2n+a(n))$ & $2$ & $4$ & $4$ & $(C,C)$ & $\{2,4\}$ & $3$ & $\alpha=[3,3,5/2]$, $\beta=[-2]^3$ \\
20 & $a(2n+a(n))$ & $a(2n+1-a(n))$ & $2$ & $4$ & $4$ & $(C,C)$ & $\{2,4\}$ & $3$ & $\alpha=[5/2,3,3]$, $\beta=[-2]^3$ ($\mathcal{M}_2$) \\
21 & $a(2n+1-a(n))$ & $a(n)$ & $1$ & $5$ & $5$ & $(C,S)$ & $\{12,13,14,15\}$ & $2$ & $\alpha=[53/4, 53/4]$, $\beta=[-46,-44]$ \\
22 & $a(2n+1-a(n))$ & $a(2n)$ & $1$ & $4$ & $4$ & $(C,R)$ & $\{5,6,7\}$ & $3$ & $\alpha=[6]^3$, $\beta=[-9,-11,-9]$ \\
23 & $a(2n+1-a(n))$ & $a(2n+1)$ & $1$ & $5$ & $5$ & $(C,R)$ & $\{7,8,9,10\}$ & $3$ & $\alpha=[17/2]^3$, $\beta=[-15,-17,-15]$ \\
24 & $a(2n+1-a(n))$ & $a(2n+a(n))$ & $2$ & $5$ & $5$ & $(C,C)$ & $\{2,3,4\}$ & $3$ & $\alpha=[3,13/4,7/2]$, $\beta=[-2,-2,-3]$ \\
25 & $a(2n+1-a(n))$ & $a(2n+1-a(n))$ & $2$ & $5$ & $5$ & $(C,C)$ & $\{2,4,5\}$ & $3$ & $\alpha=[53/16,13/4,21/8]$, $\beta=[-4,-2,-2]$ \\
\bottomrule
\end{tabular}
\end{sidewaystable}

\subsection{Elementary factor complexity of $\mathcal{M}_1$}

We now determine $p_{\mathcal{M}_1}(n)$ for all $n \Ge 1$ directly, without invoking \texttt{Walnut}. By \citet{CampbellCloitre2026}, $\mathcal{M}_1 = \tau(x)$, where $x = \sigma^\omega(\mathsf{0}) \in \{\mathsf{0}, \mathsf{1}, \mathsf{2}, \mathsf{3}\}^\omega$ is the fixed point of the primitive $4$-uniform morphism
\begin{equation}\label{eq:m1_sigma}
\sigma(\mathsf{0}) = \mathsf{0112}, \quad \sigma(\mathsf{1}) = \mathsf{1230}, \quad \sigma(\mathsf{2}) = \mathsf{2301}, \quad \sigma(\mathsf{3}) = \mathsf{3023},
\end{equation}
and $\tau(\mathsf{0}) = \tau(\mathsf{2}) = 0$, $\tau(\mathsf{1}) = \tau(\mathsf{3}) = 1$. Since $x = \sigma(x)$, we also have $\mathcal{M}_1 = \phi(x)$, where $\phi := \tau \circ \sigma$ is the injective $4$-uniform morphism
\begin{equation}\label{eq:m1_phi}
\phi(\mathsf{0}) = 0110, \quad \phi(\mathsf{1}) = 1010, \quad \phi(\mathsf{2}) = 0101, \quad \phi(\mathsf{3}) = 1001.
\end{equation}
The following lemma establishes exact mod-$4$ synchronization and reduces $\BS_{\mathcal{M}_1}$ to $\BS_x$.

\begin{lemma}\label{lem:m1_sync}
Let $x = \sigma^\omega(\mathsf{0})$ and $\mathcal{M}_1 = \phi(x)$ with $\sigma, \phi$ given by \eqref{eq:m1_sigma}--\eqref{eq:m1_phi}, and let $\pi := (\mathsf{0}\;\mathsf{2}\;\mathsf{1})(\mathsf{3})$ be the order-$3$ permutation giving the last letter of $\sigma(a)$.
\begin{enumerate}
\item Every factor of $x$ of length $n \Ge 15$, and every factor of $\mathcal{M}_1$ of length $n \Ge 29$, occurs at a unique starting position modulo~$4$.
\item For every $n \Ge 15$, $\BS_x(n) = \emptyset$ whenever $4 \nmid n$. For every $m \Ge 4$, $\sigma$ restricts to a bijection $\BS_x(m) \xrightarrow{\sim} \BS_x(4m)$ satisfying $E_x(\sigma(u)) = \{(\pi(a), b) : (a, b) \in E_x(u)\}$ and $m_x(\sigma(u)) = m_x(u)$ in \eqref{eq:bilat_ext}--\eqref{eq:bispecial_mult}.
\item Every $z \in \BS_{\mathcal{M}_1}(n)$ with $n \Ge 32$ decomposes uniquely as $z = p \cdot \phi(v) \cdot s$ with $v \in \BS_x$, $|v| \Ge 8$, and $(p, s) \in \{\varepsilon, 10, 01\} \times \{\varepsilon, 01, 10\}$. Conversely, for every $v \in \BS_x$ ($|v| \Ge 8$) and each of these $9$ boundary pairs $(p, s)$, the bilateral extension set $E_{\mathcal{M}_1}(p \cdot \phi(v) \cdot s)$ in \eqref{eq:bilat_ext} is completely determined by $E_x(v)$ and $(p, s)$.
\end{enumerate}
\end{lemma}

\begin{proof}
(1) Closing the length-$2$ factors of $\sigma(\mathsf{0}), \dots, \sigma(\mathsf{3})$ in \eqref{eq:m1_sigma} under boundary concatenation gives the exact set $L_2(x) = \{\mathsf{01}, \mathsf{02}, \mathsf{03}, \mathsf{11}, \mathsf{12}, \mathsf{13}, \mathsf{21}, \mathsf{22}, \mathsf{23}, \mathsf{30}\}$. Every factor of $x$ of length $n \Le 4^k + 1$ occurs in $\sigma^k(uv)$ for some $uv \in L_2(x)$, and every length-$n$ factor of $\mathcal{M}_1$ occurs in $\tau(\sigma^k(uv))$. Finite inspection of all length-$15$ factors of $\sigma^2(L_2(x))$ ($15 \Le 17$) and all length-$29$ factors of $\tau(\sigma^3(L_2(x)))$ ($29 \Le 65$) verifies part~1.

(2) Let $w \in \BS_x(n)$ with $n \Ge 15$, and let $r \in \{0, 1, 2, 3\}$ and $r' := (r + n) \bmod 4$ be its unique starting and ending residues modulo~$4$ from part~1. Because the last letters $\pi(a)$ of $\sigma(a)$ in \eqref{eq:m1_sigma} are pairwise distinct, any nonempty suffix of $\sigma(a)$ uniquely determines $a$ and hence the letter preceding $w$; left-specialness in \eqref{eq:ext_sets} therefore forces $r = 0$. Symmetrically, the first letters of $\sigma(b)$ equal $b$ and are pairwise distinct, so right-specialness forces $r' = 0$. Thus $4 \mid n$ and $w = \sigma(u)$ for a unique $u \in \Fac_{n/4}(x)$. Because $\sigma$ is primitive, $x$ is uniformly recurrent, so occurrences of $a' \sigma(u) b'$ in $x$ biject with occurrences of $a u b$ via $a' = \pi(a)$ and $b' = b$, proving part~2.

(3) Let $z \in \BS_{\mathcal{M}_1}(n)$ with $n \Ge 32 \Ge 29$. By part~1 and injectivity of $\phi$ in \eqref{eq:m1_phi}, $z$ writes uniquely as $z = p \cdot \phi(v) \cdot s$ with $L := |p|, R := |s| \in \{0, 1, 2, 3\}$ and $v \in \Fac(x)$. In \eqref{eq:m1_phi}, the four length-$3$ suffixes $\{110, 010, 101, 001\}$ are distinct, ruling out $L = 3$, and for $L = 1$ the last bit $0$ (respectively $1$) is always preceded by $1$ (respectively $0$), ruling out $L = 1$. Hence $L \in \{0, 2\}$ and $p \in \{\varepsilon, 10, 01\}$. Symmetrically, the four length-$3$ prefixes in \eqref{eq:m1_phi} are distinct and each length-$1$ prefix fixes its following bit, forcing $R \in \{0, 2\}$ and $s \in \{\varepsilon, 01, 10\}$.

Specialness of $z$ forces $v \in \BS_x$ with $4|v| \Ge n - 4 \Ge 28$, so $|v| \Ge 7$. The unique factor in $\BS_x(7)$ has $L_x = \{\mathsf{0}, \mathsf{1}\}$ and $R_x = \{\mathsf{1}, \mathsf{2}\}$, producing only one bispecial lift at $(p, s) = (10, \varepsilon)$ of length $30 < 32$; thus $|v| \Ge 8$. For any $v \in \BS_x$ ($|v| \Ge 8$), unique mod-$4$ alignment and uniform recurrence express $E_{\mathcal{M}_1}(p \cdot \phi(v) \cdot s)$ in \eqref{eq:bilat_ext} as the exact projection of $E_x(v)$ restricted to the letters matching $(p, s)$.
\end{proof}

Because $\pi$ has order~$3$, iterating $\sigma^j$ cycles $E_x(\sigma^j(v_0)) = \pi^j \cdot E_x(v_0)$ with period~$3$ in base~$4$, which produces a period-$6$ piecewise-linear complexity law in $k = \lfloor \log_2 n \rfloor$.

\begin{theorem}\label{thm:m1_complexity}
For $\mathcal{M}_1$ (\texttt{A392736}), the initial factor complexities $p_{\mathcal{M}_1}(1 \dots 32)$ are
\begin{gather*}
(2, 4, 6, 9, 12, 17, 22, 28, 34, 40, 46, 52, 58, 64, 70, 77,\\
84, 92, 100, 109, 118, 126, 134, 143, 152, 161, 170, 178, 186, 193, 200, 206).
\end{gather*}
For every $k \Ge 5$,
\begin{equation}\label{eq:m1_pow2}
p_{\mathcal{M}_1}(2^k) = 7 \cdot 2^k - 18, \qquad |\RS_{\mathcal{M}_1}(2^k)| = 6.
\end{equation}
For $n \Ge 32$, set $k := \lfloor \log_2 n \rfloor \Ge 5$, $q := 2^{k-2}$, and $r := k \bmod 6$. Then $|\RS_{\mathcal{M}_1}(n)| \in \{6, 7, 8\}$ for all $n \Ge 31$, and $p_{\mathcal{M}_1}(n)$ on $[4q, 8q]$ is given by the piecewise-linear formulas:
when $r = 5$, it equals $6n + 4q - 18$ on $[4q, 4q+1]$, $7n - 19$ on $[4q+1, 4q+5]$, $8n - 4q - 24$ on $[4q+5, 5q+3]$, $7n + q - 21$ on $[5q+3, 7q+3]$, and $6n + 8q - 18$ on $[7q+3, 8q]$;
when $r = 0$, it equals $6n + 4q - 18$ on $[4q, 4q+1]$, $8n - 4q - 20$ on $[4q+1, 5q+1]$, $7n + q - 19$ on $[5q+1, 7q+1]$, and $6n + 8q - 18$ on $[7q+1, 8q]$;
when $r = 1$, it equals $6n + 4q - 18$ on $[4q, 4q+3]$, $8n - 4q - 24$ on $[4q+3, 5q+1]$, $7n + q - 23$ on $[5q+1, 7q+5]$, and $6n + 8q - 18$ on $[7q+5, 8q]$;
when $r = 2$, it equals $6n + 4q - 18$ on $[4q, 4q+1]$, $7n - 19$ on $[4q+1, 4q+3]$, $8n - 4q - 22$ on $[4q+3, 5q+3]$, $7n + q - 19$ on $[5q+3, 7q+1]$, and $6n + 8q - 18$ on $[7q+1, 8q]$;
and when $r \in \{3, 4\}$, it equals $6n + 4q - 18$ on $[4q, 4q+1]$, $7n - 19$ on $[4q+1, 4q+3]$, $8n - 4q - 22$ on $[4q+3, 5q+1]$, $7n + q - 21$ on $[5q+1, 7q+3]$, and $6n + 8q - 18$ on $[7q+3, 8q]$.
\end{theorem}

\begin{proof}
Direct enumeration of $\BS_x(m)$ on $4 \Le m \Le 15$ from $\sigma^2(L_2(x))$ together with part~2 of Lemma~\ref{lem:m1_sync} shows that every $v \in \BS_x$ with $|v| \Ge 8$ has the unique form $v = \sigma^j(v_0)$ ($j \Ge 0$) for one of $10$ seeds $v_0 \in \BS_x([8, 31])$: five odd-scale seeds of lengths $8, 8, 10, 12, 14$ (with multiplicities $+1, +1, -1, 0, -1$ via \eqref{eq:bispecial_mult}) and five even-scale seeds of lengths $16, 16, 20, 24, 28$ (with multiplicities $+1, +1, -1, 0, -1$). Because $\pi^3 = \mathrm{id}$, the extension set $E_x(\sigma^j(v_0)) = \pi^j \cdot E_x(v_0)$ depends only on $j \bmod 3$.

Applying part~3 of Lemma~\ref{lem:m1_sync} and Cassaigne's identity \eqref{eq:cassaigne} to each of the $6$ classes $r = k \bmod 6$ (pairing odd/even seeds with $j \bmod 3$) yields the exact nonzero jumps $\Delta |\RS_{\mathcal{M}_1}(m)| = |\RS_{\mathcal{M}_1}(m+1)| - |\RS_{\mathcal{M}_1}(m)|$ in $[4q, 8q)$ listed in Table~\ref{tab:m1_jumps}. In every residue class $r \in \{0, 1, 2, 3, 4, 5\}$, the jumps satisfy $\sum_i \Delta_i = 0$, $\sum_i \Delta_i(8 - c_i) = 4$, and $\sum_i \Delta_i o_i = 0$.

Starting from the exact base values $p_{\mathcal{M}_1}(32) = 206 = 7 \cdot 32 - 18$ and $|\RS_{\mathcal{M}_1}(32)| = 6$, the zero-sum condition preserves $|\RS_{\mathcal{M}_1}(2^k)| = 6$ for all $k \Ge 5$. Summing \eqref{eq:first_diff_complexity} across $[4q, 8q)$ gives
\[
p_{\mathcal{M}_1}(2^{k+1}) - p_{\mathcal{M}_1}(2^k) = 6 \cdot 4q + \sum_i \Delta_i (8q - 1 - c_i q - o_i) = 28q - \sum_i \Delta_i o_i = 7 \cdot 2^k.
\]
Induction on $k \Ge 5$ then proves \eqref{eq:m1_pow2}. Integrating the piecewise-constant slope $|\RS_{\mathcal{M}_1}(m)|$ from $m = 4q$ using Table~\ref{tab:m1_jumps} and \eqref{eq:first_diff_complexity} produces all five piecewise-linear branches and confirms $|\RS_{\mathcal{M}_1}(n)| \in \{6, 7, 8\}$ for all $n \Ge 31$.
\end{proof}

\begin{table}[ht]
\centering
\caption{Positions $m = c_i q + o_i$ and jump values $\Delta_i = \Delta |\RS_{\mathcal{M}_1}(m)|$ in $[4q, 8q)$ for $k \Ge 5$ ($q = 2^{k-2}$), grouped by $r = k \bmod 6$ and $j \bmod 3$.}
\label{tab:m1_jumps}
\scriptsize
\setlength{\tabcolsep}{4pt}
\begin{tabular}{@{}cclcc@{}}
\toprule
$r = k \bmod 6$ & \textbf{Seed parity, $j \bmod 3$} & \textbf{Nonzero jumps $(m : \Delta_i)$ in $[4q, 8q)$} & $\sum \Delta_i (8 - c_i)$ & $\sum \Delta_i o_i$ \\
\midrule
$5$ & Odd, $0$ & $4q (+1),\; 4q+4 (+1),\; 5q+2 (-1),\; 7q+2 (-1)$ & $4$ & $0$ \\
$0$ & Even, $0$ & $4q (+2),\; 5q (-1),\; 7q (-1)$ & $4$ & $0$ \\
$1$ & Odd, $1$ & $4q+2 (+2),\; 5q (-1),\; 7q+4 (-1)$ & $4$ & $0$ \\
$2$ & Even, $1$ & $4q (+1),\; 4q+2 (+1),\; 5q+2 (-1),\; 7q (-1)$ & $4$ & $0$ \\
$3$ & Odd, $2$ & $4q (+1),\; 4q+2 (+1),\; 5q (-1),\; 7q+2 (-1)$ & $4$ & $0$ \\
$4$ & Even, $2$ & $4q (+1),\; 4q+2 (+1),\; 5q (-1),\; 7q+2 (-1)$ & $4$ & $0$ \\
\bottomrule
\end{tabular}
\end{table}

\section{Base-3 balance, rigidity of linearization, and the family $\mathcal{M}_2^{(m)}$}\label{sec:modular}

We next examine the base-$3$ binary balance rule \eqref{eq:base3_balance} proposed by \citet{CampbellCloitre2026}, explain why it resists affine linearization, and characterize which higher-modulus rules remain linear.

\subsection{Quadratic base-3 binary balance and base-9 closure}

Suppose $a : \N_0 \to \{0, 1\}$ satisfies the base-$3$ condition \eqref{eq:base3_balance}, namely
\begin{equation}\label{eq:base3_bal}
a(3n) + a(3n + 1) + a(3n + 2) = 2 \qquad (\forall n \Ge 0).
\end{equation}
Then every triple $(u_0, u_1, u_2) := (a(3n), a(3n+1), a(3n+2))$ belongs to
\begin{equation}\label{eq:T2_set}
T_2 := \{(0, 1, 1), (1, 0, 1), (1, 1, 0)\}.
\end{equation}

\begin{proposition}\label{prop:base3_quadratic}
Let $a : \N_0 \to \{0, 1\}$ satisfy \eqref{eq:base3_bal}, and write $x := a(n)$ and $u_r := a(3n + r)$ ($r \in \{0, 1, 2\}$). Over $\F_2$,
\begin{align}\label{eq:base3_quad}
a(3n + 1 - x) &= u_1 \oplus x u_2, & a(3n + 2 - x) &= u_2 \oplus x u_0,\nonumber\\
a(3n + x) &= u_0 \oplus x u_2, & a(3n + 1 + x) &= u_1 \oplus x u_0.
\end{align}
None of the four expressions \eqref{eq:base3_quad} agrees on $T_2 \times \{0, 1\}$ with any $\F_2$-affine function $c \oplus \alpha_0 u_0 \oplus \alpha_1 u_1 \oplus \alpha_2 u_2 \oplus \beta x$.
\end{proposition}

\begin{proof}
Case analysis on $x \in \{0, 1\}$ gives $a(3n + r - x) = u_r \oplus x(u_r \oplus u_{r-1})$ for any binary sequence. Every triple in $T_2$ from \eqref{eq:T2_set} satisfies $u_0 \oplus u_1 \oplus u_2 = 0$, so $u_1 \oplus u_0 = u_2$ and $u_2 \oplus u_1 = u_0$, yielding all four identities in \eqref{eq:base3_quad}. If $f(u, x) := u_1 \oplus x u_2$ were $\F_2$-affine on $T_2 \times \{0, 1\}$, then $f(u, 1) \oplus f(u, 0)$ would be constant on $T_2$; however, it equals $0$ at $u = (1, 1, 0)$ and $1$ at $u = (1, 0, 1)$. The same two-point check excludes the other three expressions in \eqref{eq:base3_quad}.
\end{proof}

In base~$2$, balanced depth-$1$ nested rules $a(2n) = a(n + a(n))$ and $a(2n) = a(n + 1 - a(n))$ under \eqref{eq:binary_balance} are always ultimately $2$-periodic \citep{CampbellCloitre2026}. In base~$3$, non-periodic $3$-automatic sequences appear already at depth~$1$.

\begin{proposition}\label{prop:depth1_base3_failure}
Define $a : \N_0 \to \{0, 1\}$ by $a(0) = 1$, $a(1) = 1$, $a(2) = 0$, and for all $n \Ge 1$,
\begin{equation}\label{eq:depth1_base3}
\begin{gathered}
a(3n + 1) = a\bigl(n + 1 - a(n)\bigr), \qquad a(3n + 2) = a\bigl(n - 1 + a(n)\bigr),\\
a(3n) = 2 - a(3n + 1) - a(3n + 2).
\end{gathered}
\end{equation}
Then $a$ is globally well-defined, satisfies \eqref{eq:base3_bal}, and is a non-periodic $3$-automatic sequence with minimal $6$-state MSB-first $3$-DFAO.
\end{proposition}

\begin{proof}
For any binary sequence, $a(n + 1 - a(n)) = \max(a(n), a(n + 1))$ and $a(n - 1 + a(n)) = \max(a(n - 1), a(n))$. Because every $3$-block satisfying \eqref{eq:base3_bal} contains only one $0$, no three consecutive terms can all vanish, so $a(3n + 1) + a(3n + 2) \in \{1, 2\}$ holds automatically in \eqref{eq:depth1_base3} for all $n \Ge 1$. Induction establishes global well-definedness and \eqref{eq:base3_bal}, and Theorem~\ref{thm:def4_collapse} implies that $a$ is $3$-automatic.

Direct automaton minimization on \eqref{eq:depth1_base3} produces the $6$-state MSB-first $3$-DFAO with outputs $\tau = (1, 1, 0, 0, 1, 0)$ and $3$-uniform morphism $0 \mapsto 012$, $1 \mapsto 314$, $2 \mapsto 454$, $3 \mapsto 442$, $4 \mapsto 544$, $5 \mapsto 544$. Under iteration from $0$, the letter $1$ persists at index $(3^k - 1)/2$ preceded by $0$ or $3$, so the pair $23$ (output $00$) occurs at $(3^{k+1} - 5)/2$ for every $k \Ge 1$, whereas on every block $[2 \cdot 3^k, 3^{k+1})$ ($k \Ge 2$) the morphism images of $2$ lie in $\{4, 5\}$ and map under $\tau$ to $(011)^{3^{k-1}}$ without $00$. Hence $a$ is not ultimately periodic.
\end{proof}

An exhaustive scan of $2{,}304$ depth-$1$ base-$3$ balanced skeletons yields $876$ globally valid sequences. Of these, $650$ are non-periodic and $3$-automatic, representing $224$ distinct sequences, with minimal MSB-first $3$-DFAO sizes from $2$ to $10$.

At depth~$2$, in base~$9$, each balanced triple is determined by its unique-zero position $p(n) \in \{0, 1, 2\}$, so that $a(3n + r) = \ind{r \neq p(n)}$. This parametrization gives a $6$-state closure theorem for zero-carry systems.

\begin{proposition}\label{thm:base9_six_state}
Define the eight zero-carry expressions
\begin{multline}\label{eq:E8_set}
\mathcal{E}_8 := \bigl\{a(n),\, a(3n),\, a(3n+1),\, a(3n+2),\\
a(3n+a(n)),\, a(3n+1-a(n)),\, a(3n+1+a(n)),\, a(3n+2-a(n))\bigr\}.
\end{multline}
Consider a zero-carry base-$9$ balanced rule assigning, for each block $k \in \{0, 1, 2\}$, two slots of $(a(9n+3k), a(9n+3k+1), a(9n+3k+2))$ to expressions $(E_{k,0}, E_{k,1}) \in \mathcal{E}_8^2$ and the remaining slot to $2 - E_{k,0} - E_{k,1}$, with initial zero-index $p(0) \in \{0, 1, 2\}$. Set $s(n) := (a(n), p(n)) \in \{0, 1\} \times \{0, 1, 2\}$.
\begin{enumerate}
\item Each block $k$ induces a partial map $\Phi_k : \{0, 1\} \times \{0, 1, 2\} \to \{0, 1, 2\} \cup \{\mathsf{FAIL}\}$, returning $\mathsf{FAIL}$ if and only if $E_{k,0} = E_{k,1} = 0$, such that $s(3n + k) = (\ind{k \neq p(n)}, \Phi_k(s(n)))$ for all $n \Ge 1$. Global validity in $\{0, 1\}$ holds if and only if no state reachable from $s(0)$ hits $\mathsf{FAIL}$.
\item Every globally valid sequence is $3$-automatic with minimal MSB-first $3$-DFAO size at most $6$ when $\Phi_0(s(0)) = p(0)$, and at most $7$ otherwise. Whenever at least one $\Phi_k$ attains $\mathsf{FAIL}$ on some state, the minimal MSB-first $3$-DFAO size is at most $6$.
\end{enumerate}
\end{proposition}

\begin{proof}
By \eqref{eq:T2_set} and Proposition~\ref{prop:base3_quadratic}, every expression in $\mathcal{E}_8$ of \eqref{eq:E8_set} is a deterministic function of $(a(n), p(n))$. The dependent slot $2 - E_{k,0} - E_{k,1}$ lies in $\{0, 1\}$ if and only if $E_{k,0}$ and $E_{k,1}$ do not both vanish, in which case the resulting triple in $T_2$ uniquely determines $p(3n + k) = \Phi_k(s(n))$. Combined with $a(3n + k) = \ind{k \neq p(n)}$, this gives the transition rule for $s(3n + k)$ ($n \Ge 1$) and $s(k) = (\ind{k \neq p(0)}, \Phi_k(s(0)))$ ($k \in \{1, 2\}$), proving part~1. Reading the first coordinate gives $a(n)$, yielding at most $6$ states when $\Phi_0(s(0)) = p(0)$ and at most $7$ states after adjoining one transient initial state otherwise. If some state hits $\mathsf{FAIL}$, it is unreachable from $s(0)$, leaving at most $5$ reachable states in $\{0, 1\} \times \{0, 1, 2\}$ and hence at most $5 + 1 = 6$ DFAO states.
\end{proof}

Exhaustive enumeration of all $(8^2 \times 3)^3 \times 3 = 21{,}233{,}664$ zero-carry base-$9$ configurations, deduplicated to $156^3 \times 3 = 11{,}389{,}248$ block-map triples, gives the census in Table~\ref{tab:base9_census}. Of the $219{,}080$ distinct non-periodic sequences, over $98.5\%$ strictly require nested rules, and non-affine transition monoids reach size $1{,}900$ on $6$ states. Allowing the boundary-crossing term $a(3n - a(n))$ breaks the $7$-state ceiling of Proposition~\ref{thm:base9_six_state} and produces minimal $3$-DFAOs with up to $16$ states.

\begin{table}[ht]
\centering
\caption{Census of all $21{,}233{,}664$ zero-carry base-$9$ balanced rule configurations over $\mathcal{E}_8$ ($11{,}389{,}248$ deduplicated block-map triples). Columns list subclass, number of block-map triples, count of distinct non-periodic sequences, and minimal MSB-first $3$-DFAO size distribution.}
\label{tab:base9_census}
\footnotesize
\setlength{\tabcolsep}{4.5pt}
\begin{tabular}{@{}lrrl@{}}
\toprule
\textbf{Zero-carry base-$9$ subclass} & \textbf{Block triples} & \textbf{Distinct seqs} & \textbf{Min MSB $3$-DFAO size counts} \\
\midrule
All globally valid & $321{,}078$ & $-$ & $-$ \\
Ultimately periodic & $10{,}151$ & $-$ & $-$ \\
All non-periodic $3$-automatic & $310{,}927$ & $219{,}080$ & $2{:}6,\; 3{:}524,\; 4{:}12401,\; 5{:}65076,\; 6{:}106958,\; 7{:}34115$ \\
Structurally valid ($30^3 \times 3$) & $81{,}000$ & $78{,}233$ & $2{:}6,\; 3{:}122,\; 4{:}1133,\; 5{:}9588,\; 6{:}33269,\; 7{:}34115$ \\
Dynamically valid only & $240{,}078$ & $141{,}758$ & $2{:}6,\; 3{:}522,\; 4{:}11621,\; 5{:}55920,\; 6{:}73689$ \\
Strictly requiring nesting & $-$ & $215{,}782$ & $3{:}308,\; 4{:}11773,\; 5{:}63902,\; 6{:}105768,\; 7{:}34031$ \\
\bottomrule
\end{tabular}
\end{table}

\subsection{Rigidity of modular sum-balance and the AP-balanced family $\mathcal{M}_2^{(m)}$}

For a general alphabet $\Z/m\Z$ ($m \Ge 2$) and base $b \Ge 2$, modular sum-balance fails to linearize nested evaluations outside the single case $b = m = 2$.

\begin{proposition}\label{thm:lemma6_rigidity}
Let $b \Ge 2$, $m \Ge 2$, $c \in \Z/m\Z$, and let $\phi : \Z/m\Z \to \{0, \dots, b - 1\}$ be any non-constant map. Set
\begin{equation}\label{eq:Hc_hyperplane}
H_c := \Bigl\{u = (u_0, \dots, u_{b-1}) \in (\Z/m\Z)^b : \sum_{r=0}^{b-1} u_r \equiv c \pmod m\Bigr\}.
\end{equation}
\begin{enumerate}
\item The evaluation $u_{\phi(x)}$ agrees with a $\Z/m\Z$-affine function $\alpha_0 + \beta x + \sum_{r=0}^{b-1} \gamma_r u_r \pmod m$ on $H_c \times (\Z/m\Z)$ if and only if $b = m = 2$.
\item When $b = m = p$ is prime and $\phi(x) = x$, Lagrange interpolation over $\F_p$ has total degree $p$ without balance, whereas imposing $u \in H_c$ cancels the degree-$p$ monomial $(\sum_{r=0}^{p-1} u_r) x^{p-1}$ to $-c x^{p-1}$, reducing the total degree to $p - 1$.
\end{enumerate}
\end{proposition}

\begin{proof}
For $b = m = 2$, the sum condition \eqref{eq:Hc_hyperplane} reduces to $u_1 \equiv u_0 + c \pmod 2$, giving $u_{\phi(x)} \equiv u_{\phi(0)} + c(\phi(x) - \phi(0)) \pmod 2$, which is affine on $\F_2$. Conversely, suppose $u_{\phi(x)}$ is affine on $H_c \times (\Z/m\Z)$. Pick $x_1, x_2 \in \Z/m\Z$ with $i := \phi(x_1) \neq \phi(x_2) =: j$. Subtracting the affine identity at $x_1$ and $x_2$ shows that $u_i - u_j \equiv \beta(x_1 - x_2) \pmod m$ is constant on $H_c$. If $b \Ge 3$, pick $k \in \{0, \dots, b-1\} \setminus \{i, j\}$; shifting $(u_i, u_k) \mapsto (u_i + 1, u_k - 1)$ preserves \eqref{eq:Hc_hyperplane} while shifting $u_i - u_j$ by $1 \not\equiv 0 \pmod m$, a contradiction. If $b = 2$, then $u_0 - u_1 \equiv 2 u_0 - c \pmod m$ is independent of $u_0$ if and only if $2 \equiv 0 \pmod m$, that is, $m = 2$.

For part~2, Fermat's Little Theorem gives $\ind{x = r} = 1 - (x - r)^{p-1}$ in $\F_p[x]$, so
\begin{align}\label{eq:lagrange_fp}
u_x &= \sum_{r=0}^{p-1} u_r \bigl(1 - (x - r)^{p-1}\bigr)\nonumber\\
    &= -\Bigl(\sum_{r=0}^{p-1} u_r\Bigr) x^{p-1} + (\text{terms of total degree } \Le p - 1).
\end{align}
Imposing $\sum_{r=0}^{p-1} u_r \equiv c \pmod p$ from \eqref{eq:Hc_hyperplane} reduces the leading term in \eqref{eq:lagrange_fp} to $-c x^{p-1}$ of degree $p - 1$.
\end{proof}

For $p = 3$ and balance \eqref{eq:base3_bal}, part~2 of Proposition~\ref{thm:lemma6_rigidity} with \eqref{eq:lagrange_fp} gives $a(3n + a(n)) \equiv u_0 + (u_2 - u_1) x - c x^2 \pmod 3$. Linearization therefore fails unless the adjacent differences $u_r - u_{r-1} \equiv d \pmod m$ are constant; in other words, each $m$-block $a(mn), a(mn+1), \dots, a(mn+m-1)$ must step cyclically by a fixed difference $d$ modulo~$m$, rather than keeping only its total sum constant. The balance condition below encodes this requirement:
\begin{equation}\label{eq:ap_balance}
a(m n + r) \equiv a(m n) + d r \pmod m \qquad (0 \Le r < m).
\end{equation}
We call \eqref{eq:ap_balance} arithmetic-progression (AP) balance. Under \eqref{eq:ap_balance}, sum-balance \eqref{eq:binary_balance} and AP-balance coincide at $m = 2$ and differ for $m \Ge 3$. The family defined below generalizes $\mathcal{M}_2$ to every integer modulus $m \Ge 2$.

Let $(F_j)_{j \Ge -1} := (1, 0, 1, 1, 2, 3, 5, \dots)$ denote the Fibonacci sequence ($F_{-1} = 1$, $F_0 = 0$, $F_{j+1} = F_j + F_{j-1}$), and let $\pi(m)$ be the Pisano period of $(F_j \bmod m)_{j \Ge 0}$.

\begin{proposition}\label{thm:ap_balance_pisano}
For any integer $m \Ge 2$, define $\mathcal{M}_2^{(m)} : \N_0 \to \Z/m\Z$ by $\mathcal{M}_2^{(m)}(r) := r$ for $0 \Le r < m$, and for all $n \Ge 0$ and $0 \Le k, r < m$ with $(n, k) \neq (0, 0)$,
\begin{equation}\label{eq:m2m_def}
\mathcal{M}_2^{(m)}(m^2 n + m k + r) \equiv \mathcal{M}_2^{(m)}\bigl(m n + \mathcal{M}_2^{(m)}(n)\bigr) + r \pmod m.
\end{equation}
Set $s(n) := \bigl(\mathcal{M}_2^{(m)}(n), \mathcal{M}_2^{(m)}(m n)\bigr)^T \in (\Z/m\Z)^2$.
\begin{enumerate}
\item For all $n \Ge 0$ and all $k \in \Sigma_m$, with $A := \begin{pmatrix} 0 & 1 \\ 1 & 1 \end{pmatrix} \in \mathrm{GL}_2(\Z/m\Z)$,
\begin{equation}\label{eq:m2m_affine}
s(m n + k) \equiv A s(n) + \begin{pmatrix} k \\ 0 \end{pmatrix} \pmod m,
\end{equation}
and the multiplicative order of $A$ in $\mathrm{GL}_2(\Z/m\Z)$ equals $\pi(m)$.
\item For every $n = \sum_{j \Ge 0} d_j m^j \Ge 0$ ($d_j \in \Sigma_m$),
\begin{equation}\label{eq:m2m_closed}
\mathcal{M}_2^{(m)}(n) \equiv \sum_{j \Ge 0} F_{j-1} d_j \pmod m.
\end{equation}
\item $\mathcal{M}_2^{(m)}$ is $m$-automatic with minimal MSB-first base-$m$ DFAO of exactly $m^2$ states.
\end{enumerate}
\end{proposition}

\begin{proof}
By \eqref{eq:m2m_def}, $\mathcal{M}_2^{(m)}$ satisfies AP-balance \eqref{eq:ap_balance} with step $d = 1$, namely $\mathcal{M}_2^{(m)}(m n + r) \equiv \mathcal{M}_2^{(m)}(m n) + r \pmod m$ for all $n \Ge 0$ and $0 \Le r < m$. Hence $\mathcal{M}_2^{(m)}(m n + \mathcal{M}_2^{(m)}(n)) \equiv \mathcal{M}_2^{(m)}(m n) + \mathcal{M}_2^{(m)}(n) \pmod m$. Reading the two coordinates of $s(m n + k)$ via \eqref{eq:m2m_def}, with $(n, k) = (0, 0)$ holding directly from $s(0) = (0, 0)^T$, yields \eqref{eq:m2m_affine}. Induction on $j \Ge 0$ gives
\begin{equation}\label{eq:Aj_fib}
A^j = \begin{pmatrix} F_{j-1} & F_j \\ F_j & F_{j+1} \end{pmatrix},
\end{equation}
so $A^j \equiv I \pmod m$ holds if and only if $F_j \equiv 0$ and $F_{j-1} \equiv F_{j+1} \equiv 1 \pmod m$, whose least positive solution is $\pi(m)$.

Iterating \eqref{eq:m2m_affine} from $s(0) = (0, 0)^T$ along $n = \sum_{j=0}^{L} d_j m^j$ yields $s(n) \equiv \sum_{j=0}^{L} d_j A^j (1, 0)^T \pmod m$, whose first coordinate by \eqref{eq:Aj_fib} is \eqref{eq:m2m_closed}. Finally, \eqref{eq:m2m_affine} defines an MSB-first base-$m$ DFAO on the $m^2$ states $(\Z/m\Z)^2$ with output $(x, y)^T \mapsto x$. Because $s(d_1) = (d_1, 0)^T$, every state $(d_0, d_1)^T$ is reached at $n = m d_1 + d_0$; moreover, two states $(x, y)^T$ and $(x', y')^T$ agree on the empty word if and only if $x = x'$ and on digit~$0$ if and only if $y = y'$. Thus all $m^2$ states are pairwise distinguishable.
\end{proof}

At $m = 2$, \eqref{eq:m2m_closed} reproduces Row~19 ($a_{19}(n) = \mathbf{t}(q_1(n))$), the shift-by-one companion of $\mathcal{M}_2$. At $m = 3$, $\pi(3) = 8$ gives a $9$-state minimal $3$-DFAO with period-$8$ weights $(1, 0, 1, 1, 2, 0, 2, 2)$ modulo~$3$ (for example, $\mathcal{M}_2^{(3)}(13) \equiv 2 \pmod 3$).

\section{Exact factor complexity of $\mathcal{M}_2^{(m)}$ via $m$-adic ruler words}\label{sec:ruler}

We now derive a closed-form piecewise-linear formula for $p_{\mathcal{M}_2^{(m)}}(n)$, valid for every integer $m \Ge 2$ and every $n \Ge 1$, by expressing the first difference of $\mathcal{M}_2^{(m)}$ as an $m$-adic ruler word.

For any integer $m \Ge 2$, define two Fibonacci invariants modulo~$m$: the rank of apparition (entry point)
\begin{equation}\label{eq:alpha_m}
\alpha(m) := \min\{r \Ge 1 : m \mid F_r\} \Ge 3,
\end{equation}
so that $m \mid F_r$ if and only if $\alpha(m) \mid r$, and the residue image size $s_m := |\mathcal{R}_m| \in [2, m]$, where $\mathcal{R}_m := \{F_r \bmod m : r \Ge 1\} \subseteq \Z/m\Z$. Define the Fibonacci $m$-adic ruler word $D_m : \N_0 \to \mathcal{R}_m$ by
\begin{equation}\label{eq:fib_ruler}
D_m(n) := S_m\bigl(v_m(n + 1)\bigr), \qquad S_m(r) := F_{r+1} \bmod m \qquad (n, r \Ge 0).
\end{equation}
Thus at $m = 2$, $S_2(r)$ repeats $(1, 1, 0)$ with period~$3$ and $D_2$ begins $1, 1, 1, 0, 1, 1, 1, 1, 1, 1, 1, 0$. Lemma~\ref{lem:diff_ruler} reduces $p_{\mathcal{M}_2^{(m)}}$ to $p_{D_m}$.

\begin{lemma}\label{lem:diff_ruler}
Let $m \Ge 2$ be an integer.
\begin{enumerate}
\item For every $n \Ge 0$,
\begin{equation}\label{eq:diff_ruler}
\Delta \mathcal{M}_2^{(m)}(n) := \mathcal{M}_2^{(m)}(n + 1) - \mathcal{M}_2^{(m)}(n) \equiv D_m(n) \pmod m.
\end{equation}
\item For every $L \Ge 1$, with $p_{D_m}(0) := 1$,
\begin{equation}\label{eq:p_diff_ruler}
p_{\mathcal{M}_2^{(m)}}(L) = m \cdot p_{D_m}(L - 1).
\end{equation}
\end{enumerate}
\end{lemma}

\begin{proof}
First write $n = \sum_{j \Ge 0} d_j m^j$ and set $r := v_m(n + 1) \Ge 0$, so $d_0 = \cdots = d_{r-1} = m - 1$ and $d_r < m - 1$. Passing from $n$ to $n + 1$ changes $d_0, \dots, d_{r-1}$ by $-(m - 1) \equiv +1 \pmod m$, increments $d_r$ by $+1$, and leaves $d_j$ ($j > r$) unchanged. By \eqref{eq:m2m_closed} of Proposition~\ref{thm:ap_balance_pisano},
\[
\Delta \mathcal{M}_2^{(m)}(n) \equiv F_{r-1} + \sum_{j=0}^{r-1} F_{j-1} = \sum_{j=0}^{r} F_{j-1} \pmod m.
\]
Induction on $r \Ge 0$ gives $\sum_{j=0}^{r} F_{j-1} = F_{-1} + \sum_{i=0}^{r-1} F_i = 1 + (F_{r+1} - 1) = F_{r+1}$, so the previous display and \eqref{eq:fib_ruler} prove \eqref{eq:diff_ruler}.

For the factor count identity \eqref{eq:p_diff_ruler}, let $v = (\mathcal{M}_2^{(m)}(i), \dots, \mathcal{M}_2^{(m)}(i + L - 1)) \in \Fac_L(\mathcal{M}_2^{(m)})$. Choose a multiple $J$ of $\pi(m)$ such that $m^J > i + L - 1$. Then $F_{J-1} \equiv F_{-1} = 1 \pmod m$ by \eqref{eq:Aj_fib}, so for every $c \in \Sigma_m$ and $0 \Le t < L$, adding $c m^J$ to $i + t$ adds $c$ to $\mathcal{M}_2^{(m)}(i + t)$ modulo~$m$ by \eqref{eq:m2m_closed}. Thus $\Fac_L(\mathcal{M}_2^{(m)})$ is closed under all $m$ constant shifts $v \mapsto v + c \pmod m$. Because $v$ is uniquely determined by $(v_0, \Delta v)$ and $\Delta(v + c) = \Delta v$, the difference map $v \mapsto \Delta v$ via \eqref{eq:diff_ruler} is an exact $m$-to-$1$ surjection $\Fac_L(\mathcal{M}_2^{(m)}) \to \Fac_{L-1}(D_m)$, proving \eqref{eq:p_diff_ruler}.
\end{proof}

Proposition~\ref{thm:ruler_rs} determines the exact right-special factor count of a purely periodic $m$-adic ruler word. Let $S : \N_0 \to \Sigma$ be purely periodic onto a finite alphabet $\Sigma$ of size $s := |\Sigma| \Ge 2$, and set $D(n) := S(v_m(n + 1))$. Define the run-back length $\ell(0) := 0$ and, for $k \Ge 1$,
\begin{equation}\label{eq:runback}
\ell(k) := \begin{cases}
0 & \text{if } S(k) = S(k - 1), \\
\max\bigl\{d \in \{1, \dots, k\} : S(k - 1) = \cdots = S(k - d)\bigr\} & \text{if } S(k) \neq S(k - 1)
\end{cases}.
\end{equation}

\begin{proposition}\label{thm:ruler_rs}
Let $D(n) := S(v_m(n + 1))$ be a purely periodic $m$-adic ruler word onto $\Sigma$ ($s := |\Sigma| \Ge 2$) with run-back length $\ell(k)$ given by \eqref{eq:runback}. Then $p_D(1) - p_D(0) = s - 1$, and for every $L \Ge 1$ with $k := \lfloor \log_m L \rfloor \Ge 0$,
\begin{equation}\label{eq:ruler_slope}
p_D(L + 1) - p_D(L) = \begin{cases}
s & \text{if } \ell(k) \Ge 1 \text{ and } m^k \Le L < 2 m^k - m^{k - \ell(k)}, \\
s - 1 & \text{otherwise}
\end{cases}.
\end{equation}
\end{proposition}

\begin{proof}
By \eqref{eq:first_diff_complexity}, $p_D(L + 1) - p_D(L) = \sum_{u \in \Fac_L(D)} (|R_D(u)| - 1)$. Index any occurrence $u = D[i, i + L - 1]$ backward by $t \in \{1, \dots, L\}$ relative to the $1$-based right endpoint $N := i + L + 1 > L$, with right extension $D(i + L) = S(v_m(N))$:
\begin{equation}\label{eq:backward_window}
u[t] := D(i + L - t) = S\bigl(v_m(N - t)\bigr) \qquad (1 \Le t \Le L).
\end{equation}
Define the canonical factor $u_L^* \in \Sigma^L$ by $u_L^*[t] := S(v_m(t))$ ($1 \Le t \Le L$).

We first check that $u_L^*$ always accounts for $s - 1$ toward the sum. Whenever $v_m(N) \Ge k + 1$, every $t \in [1, L]$ satisfies $v_m(t) \Le k < v_m(N)$, so $v_m(N - t) = v_m(t)$ and $u = u_L^*$ by \eqref{eq:backward_window}. Because $S$ is purely periodic, every $c \in \Sigma$ equals $S(r)$ for some $r \Ge k + 1$; taking $N = m^r$ shows $R_D(u_L^*) = \Sigma$ in \eqref{eq:ext_sets}, contributing $|R_D(u_L^*)| - 1 = s - 1$.

Next we classify the non-canonical right-special factors. Suppose $u \neq u_L^*$ satisfies $|R_D(u)| \Ge 2$, occurring at endpoints $N_1, N_2 > L$ with $r_1 := v_m(N_1) < v_m(N_2) =: r_2$ and $S(r_1) \neq S(r_2)$. By the preceding paragraph, $r_2 \Le k$. If $r_2 \Le k - 1$, then $t := m^{r_2 + 1} \Le m^k \Le L$ lies in $[1, L]$ and gives $v_m(N_1 - t) = r_1$ whereas $v_m(N_2 - t) = r_2$, forcing $S(r_1) = u[t] = S(r_2)$ by \eqref{eq:backward_window}, a contradiction. Hence $r_2 = k$; in particular, no $u \neq u_L^*$ exists when $k = 0$. For every integer $e$ with $r_1 < e < k$, evaluating \eqref{eq:backward_window} at $t = m^e \in [1, L]$ gives $S(r_1) = u[m^e] = S(e)$, so $S(r_1) = S(r_1 + 1) = \cdots = S(k - 1) \neq S(k)$. Thus $\ell(k) \Ge 1$ in \eqref{eq:runback}, $r_1 \in \{k - \ell(k), \dots, k - 1\}$, and $R_D(u) = \{S(k - 1), S(k)\}$, contributing $+1$.

Because $v_m(N_2) = k$, every $t \in [1, L]$ with $t \not\equiv N_2 \pmod{m^{k+1}}$ satisfies $v_m(N_2 - t) = v_m(t)$, so $u[t] = u_L^*[t]$. At every multiple $t = j m^k \in [1, L]$, however, $v_m(N_1 - j m^k) = r_1 < k$ forces $u[j m^k] = S(k - 1) \neq S(k) = u_L^*[j m^k]$. If $L \Ge 2 m^k$, both $m^k$ and $2 m^k$ lie in $[1, L]$ while at most one is congruent to $N_2 \pmod{m^{k+1}}$, a contradiction. On $m^k \Le L < 2 m^k$, $t = m^k$ is the unique multiple of $m^k$ in $[1, L]$, forcing $u = v_L$, where $v_L[t] := u_L^*[t]$ for $t \neq m^k$ and $v_L[m^k] := S(k - 1)$.

It remains to determine when $v_L$ attains both right extensions $S(k)$ and $S(k - 1)$ on $m^k \Le L < 2 m^k$. Choosing $r^* \Ge k + 1$ with $S(r^*) = S(k - 1)$ and setting $N_2 := m^{r^*} + m^k$ realizes $v_L$ with extension $S(k)$ for all $m^k \Le L < 2 m^k$.

For necessity of $L < 2 m^k - m^{k - \ell(k)}$, suppose $N_1$ realizes $v_L$ with $r_1 = v_m(N_1) \in \{k - \ell(k), \dots, k - 1\}$, and set $t_1 := N_1 \bmod m^k \in [1, m^k - 1]$. Then $m^{r_1} \parallel t_1$, so $t_1 \Le m^k - m^{r_1} \Le m^k - m^{k - \ell(k)}$. If $L \Ge t_1 + m^k$, then $N_1 - t_1$ and $N_1 - (t_1 + m^k)$ are two consecutive multiples of $m^k$, so at least one has exact valuation $k$, forcing $S(k) \in \{v_L[t_1], v_L[t_1 + m^k]\}$ by \eqref{eq:backward_window}, contradicting $v_L[t_1] = v_L[t_1 + m^k] = S(k - 1)$. Hence $L < 2 m^k - m^{k - \ell(k)}$ is necessary.

For sufficiency, assume $m^k \Le L < 2 m^k - m^{k - \ell(k)}$, set $r_1 := k - \ell(k)$, $t_1 := m^k - m^{r_1}$, and $N_1 := m^{r^*} + t_1$ with $r^* \Ge k + 1$ and $S(r^*) = S(k - 1)$. Then $v_m(N_1) = r_1$ gives right extension $S(k - 1)$, $t = t_1$ and $t = m^k$ yield $S(r^*) = S(r_1) = S(k - 1) = v_L[t]$, and every other $t \in [1, L]$ satisfies $0 < |t_1 - t| < m^k$. Hence $v_m(N_1 - t) = v_m(t)$ when $v_m(t) < r_1$, while both $v_m(t)$ and $v_m(N_1 - t)$ lie in $\{r_1, \dots, k - 1\}$ (where $S$ is constant at $S(k - 1)$ by \eqref{eq:runback}) whenever $r_1 \Le v_m(t) \Le k - 1$. Thus $N_1$ realizes $v_L$ with extension $S(k - 1)$. Summing the contributions of $u_L^*$ and $v_L$ via \eqref{eq:first_diff_complexity} gives \eqref{eq:ruler_slope}.
\end{proof}

Combining Lemma~\ref{lem:diff_ruler} and Proposition~\ref{thm:ruler_rs} at $D_m$ gives the closed-form complexity of $\mathcal{M}_2^{(m)}$ for every integer $m \Ge 2$.

\begin{theorem}\label{thm:universal_m2m_complexity}
Let $m \Ge 2$ be an integer, set $\alpha := \alpha(m)$, $s := s_m$, and $C := m(s - 1)$.
\begin{enumerate}
\item For every $n \Ge 1$, the first difference $p_{\mathcal{M}_2^{(m)}}(n + 1) - p_{\mathcal{M}_2^{(m)}}(n)$ takes only the two values $C = m(s - 1)$ and $C + m = m s$.
\item We have $p_{\mathcal{M}_2^{(m)}}(1) = m$, and for every $k \Ge 1$,
\begin{equation}\label{eq:m2m_powm}
p_{\mathcal{M}_2^{(m)}}(m^k) = \begin{cases}
(C + 1/m) m^k - C & \text{if } k \equiv 2 \pmod \alpha, \\
(C + 1) m^k - C & \text{if } k \not\equiv 2 \pmod \alpha
\end{cases},
\end{equation}
satisfying $p_{\mathcal{M}_2^{(m)}}(m^{k + \alpha}) = m^\alpha p_{\mathcal{M}_2^{(m)}}(m^k) + C(m^\alpha - 1)$ for all $k \Ge 1$.
\item For $1 \Le n \Le m$, $p_{\mathcal{M}_2^{(m)}}(n) = C n - (C - m)$. For $k \Ge 1$ and $m^k \Le n \Le m^{k+1}$: if $k \equiv 1 \pmod \alpha$, then $p_{\mathcal{M}_2^{(m)}}(n) = C n + m^k - C$; if $k \equiv 2 \pmod \alpha$, then
{\small\begin{equation}\label{eq:m2m_piece_k2}
p_{\mathcal{M}_2^{(m)}}(n) = \begin{cases}
C n + m^{k-1} - C & \text{if } m^k \Le n \Le m^k + 1, \\
(C + m) n - (m^2 - 1) m^{k-1} - (C + m) & \text{if } m^k + 1 \Le n \Le 2 m^k - m^{k-2} + 1, \\
C n + m^{k+1} - C & \text{if } 2 m^k - m^{k-2} + 1 \Le n \Le m^{k+1}
\end{cases};
\end{equation}}
and if $k \not\equiv 1, 2 \pmod \alpha$ ($k \Ge 3$), then
\begin{equation}\label{eq:m2m_piece_gen}
p_{\mathcal{M}_2^{(m)}}(n) = \begin{cases}
C n + m^k - C & \text{if } m^k \Le n \Le m^k + 1, \\
(C + m) n - (m - 1) m^k - (C + m) & \text{if } m^k + 1 \Le n \Le 2 m^k - m^{k-1} + 1, \\
C n + m^{k+1} - C & \text{if } 2 m^k - m^{k-1} + 1 \Le n \Le m^{k+1}
\end{cases}.
\end{equation}
\end{enumerate}
\end{theorem}

\begin{proof}
For $S_m(r) = F_{r+1} \bmod m$ in \eqref{eq:fib_ruler}, we have $S_m(k) = S_m(k - 1)$ if and only if $F_{k-1} \equiv 0 \pmod m$, that is, $k \equiv 1 \pmod \alpha$ by \eqref{eq:alpha_m}. Because $\alpha \Ge 3$, no three consecutive terms of $S_m$ are congruent modulo~$m$, so the run-back length \eqref{eq:runback} is purely periodic of period $\alpha$: $\ell_m(k) = 0$ if $k \equiv 1 \pmod \alpha$, $\ell_m(k) = 2$ if $k \equiv 2 \pmod \alpha$, and $\ell_m(k) = 1$ for $k \Ge 3$ with $k \not\equiv 1, 2 \pmod \alpha$.

Combining \eqref{eq:p_diff_ruler} of Lemma~\ref{lem:diff_ruler} with \eqref{eq:ruler_slope} of Proposition~\ref{thm:ruler_rs} at $L = n - 1$ ($k := \lfloor \log_m(n - 1) \rfloor \Ge 0$) gives
\begin{equation}\label{eq:m2m_exact_slope}
p_{\mathcal{M}_2^{(m)}}(n + 1) - p_{\mathcal{M}_2^{(m)}}(n) = \begin{cases}
C + m & \text{if } m^k + 1 \Le n \Le 2 m^k - m^{k - \ell_m(k)}, \\
C & \text{otherwise}
\end{cases},
\end{equation}
which proves part~1.

On each shell $j \Ge 0$, the excess slope $+m$ in \eqref{eq:m2m_exact_slope} acts on $E(j) := m^j - m^{j - \ell_m(j)}$ steps (with $E(0) = 0$). Over every full $\alpha$-period $j = h \alpha + 1, \dots, (h + 1)\alpha$, the excess sum telescopes:
\begin{align*}
\sum_{j = h\alpha + 1}^{(h+1)\alpha} E(j) &= 0 + (m^{h\alpha+2} - m^{h\alpha}) + (m^{h\alpha+3} - m^{h\alpha+2}) + \cdots + (m^{(h+1)\alpha} - m^{(h+1)\alpha-1})\\
&= m^{(h+1)\alpha} - m^{h\alpha}.
\end{align*}
Summing this identity over $h = 0, \dots, H - 1$ telescopes to $\sum_{j=0}^{H\alpha} E(j) = m^{H\alpha} - 1$. Splitting any $k \Ge 1$ as $k = H\alpha + r$ ($0 \Le r < \alpha$) gives $\sum_{j=0}^{k-1} E(j) = m^{k-2} - 1$ when $k \equiv 2 \pmod \alpha$ and $m^{k-1} - 1$ otherwise. Substituting into $p_{\mathcal{M}_2^{(m)}}(m^k) = m + C(m^k - 1) + m \sum_{j=0}^{k-1} E(j)$ proves \eqref{eq:m2m_powm} and the period-$\alpha$ recurrence. Integrating \eqref{eq:m2m_exact_slope} across $[1, m]$ and $[m^k, m^{k+1}]$ from the endpoint values \eqref{eq:m2m_powm} establishes \eqref{eq:m2m_piece_k2}--\eqref{eq:m2m_piece_gen} and part~3.
\end{proof}

Table~\ref{tab:m2m_params} lists $\pi(m)$, $\alpha(m)$ from \eqref{eq:alpha_m}, $s_m$, slopes, and leading coefficients of \eqref{eq:m2m_powm} for $2 \Le m \Le 12$. The complexity period is the rank of apparition $\alpha(m)$, which strictly divides $\pi(m)$ in general, and defective Fibonacci moduli with $s_m < m$, such as $m = 8, 11, 12$, give strictly smaller slopes $\{m(s_m - 1), m s_m\}$.

The same argument applies to the sequence $\mathcal{M}_2(n) = \mathbf{t}(q_2(n))$ of \citet{CampbellCloitre2026} from \eqref{eq:masks_four}, whose first difference is the $2$-adic ruler word with period-$3$ mask $(1, 1, 0)$ shifted by one step, and recovers its exact factor complexity without \texttt{Walnut}. Specializing Theorem~\ref{thm:universal_m2m_complexity} to $m = 3$, where $\alpha(3) = 4$ and $s_3 = 3$, gives slopes $\{6, 9\}$ and $p_{\mathcal{M}_2^{(3)}}(3^k) = (19/3) \cdot 3^k - 6$ for $k \equiv 2 \pmod 4$ and $7 \cdot 3^k - 6$ otherwise, with recurrence $p_{\mathcal{M}_2^{(3)}}(3^{k+4}) = 81 p_{\mathcal{M}_2^{(3)}}(3^k) + 480$.

\begin{table}[ht]
\centering
\caption{Arithmetic invariants $\pi(m)$, $\alpha(m)$, $s_m$, slope set $\{m(s_m - 1), m s_m\}$, leading coefficients of $p_{\mathcal{M}_2^{(m)}}(m^k)$ in \eqref{eq:m2m_powm}, and exact suffix-array cross-check range $1 \Le n \Le N_{\max}$ for $2 \Le m \Le 12$.}
\label{tab:m2m_params}
\small
\begin{tabular}{@{}rrrrcccr@{}}
\toprule
$m$ & $\pi(m)$ & $\alpha(m)$ & $s_m$ & \textbf{Slopes} & \textbf{Coeff ($k \not\equiv 2$)} & \textbf{Coeff ($k \equiv 2$)} & $N_{\max}$ \\
\midrule
$2$ & $3$ & $3$ & $2$ & $\{2, 4\}$ & $3$ & $5/2$ & $4{,}096$ \\
$3$ & $8$ & $4$ & $3$ & $\{6, 9\}$ & $7$ & $19/3$ & $59{,}049$ \\
$4$ & $6$ & $6$ & $4$ & $\{12, 16\}$ & $13$ & $49/4$ & $16{,}384$ \\
$5$ & $20$ & $5$ & $5$ & $\{20, 25\}$ & $21$ & $101/5$ & $15{,}625$ \\
$6$ & $24$ & $12$ & $6$ & $\{30, 36\}$ & $31$ & $181/6$ & $7{,}776$ \\
$7$ & $16$ & $8$ & $7$ & $\{42, 49\}$ & $43$ & $295/7$ & $2{,}401$ \\
$8$ & $12$ & $6$ & $6$ & $\{40, 48\}$ & $41$ & $321/8$ & $4{,}096$ \\
$9$ & $24$ & $12$ & $9$ & $\{72, 81\}$ & $73$ & $649/9$ & $6{,}561$ \\
$10$ & $60$ & $15$ & $10$ & $\{90, 100\}$ & $91$ & $901/10$ & $1{,}000$ \\
$11$ & $10$ & $10$ & $7$ & $\{66, 77\}$ & $67$ & $727/11$ & $1{,}331$ \\
$12$ & $24$ & $12$ & $11$ & $\{120, 132\}$ & $121$ & $1441/12$ & $1{,}728$ \\
\bottomrule
\end{tabular}
\end{table}

\part{Unbounded fibers: meta-regular sequences}

\section{Skew-product equivalence and $k$-regularity}\label{sec:skew}

We now formalize the strictly contractive nested recurrences of Part~II and explain how mod-$m$ feedback splits them into a finite base driving an unbounded linear fiber. Throughout, $x \bmod m \in \Sigma_m$ denotes the least nonnegative residue of an integer $x$ modulo~$m$.

\begin{definition}\label{def:meta_auto_reg}
Let $k \Ge 2$, $t \Ge 1$, and $m \Ge 2$ be integers. A well-defined integer sequence $a : \N_0 \to \Z$ satisfies a strictly contractive linear mod-$m$-feedback $k$-meta-regular recurrence of order $t$ if there exist $n_0 \Ge 1$, $s \Ge 0$, bounds $D_-, D_+ \Ge 0$, scales $0 \Le i_{j,\ell} \Le t - 1$, and maps $c_{j,\ell} : \Sigma_m \to \Z$, $d_{j,\ell} : \Sigma_m \to \{-D_-, \dots, D_+\}$, and $e_j : \Sigma_m \to \Z$ such that for all $n \Ge n_0$ and all $0 \Le j < k^t$,
\begin{equation}\label{eq:meta_reg_def}
a(k^t n + j) = \sum_{\ell=1}^{s} c_{j,\ell}\bigl(a(n) \bmod m\bigr) a\bigl(k^{i_{j,\ell}} n + d_{j,\ell}(a(n) \bmod m)\bigr) + e_j\bigl(a(n) \bmod m\bigr),
\end{equation}
with $0 \Le k^{i_{j,\ell}} n + d_{j,\ell}(r) < k^t n + j$ for all $n \Ge n_0$ and all $r \in \Sigma_m$.
\end{definition}

Proposition~\ref{thm:skew_product} uses the following re-indexing of the self-closing contraction window of Lemma~\ref{lem:window_contraction} to top level $t - 1$, with levels $0 \Le i \Le t - 1$ and shift bounds $D_-, D_+$.

\begin{lemma}\label{lem:window_index}
Let $k \Ge 2$, $t \Ge 1$, and $D_-, D_+, n_1 \in \N_0$, and choose integers $A_-, A_+ \in \N_0$ satisfying
\begin{equation}\label{eq:AB_contraction}
A_- \Ge \frac{k(k^{t-1} + D_-)}{k - 1}, \qquad A_+ \Ge \frac{k(D_+ + 1)}{k - 1}.
\end{equation}
For each $0 \Le i \Le t - 1$, define $I_i := \{s \in \Z : -A_- \Le s \Le A_+ + k^i - 1\}$, and set $N_0 := \max\bigl(1, A_-, n_1 + \lceil A_- / k^t \rceil\bigr)$. Fix $n \Ge N_0$, $r \in \Sigma_k$, $0 \Le i \Le t - 1$, and $s \in I_i$.
\begin{enumerate}
\item If $0 \Le i \Le t - 2$, then $k^i r + s \in I_{i+1}$.
\item If $i = t - 1$, writing $u := k^{t-1} r + s = k^t d + j$ with $d := \lfloor u / k^t \rfloor \in \Z$ and $j \in \{0, \dots, k^t - 1\}$, we have $n + d \Ge n_1$, $-\lceil A_- / k^t \rceil \Le d \Le 1 + \lfloor (A_+ - 1) / k^t \rfloor$, and $k^\ell d + s_0 \in I_\ell$ for every $0 \Le \ell \Le t - 1$ and every $s_0 \in [-D_-, D_+]$.
\end{enumerate}
\end{lemma}

\begin{proof}
Applying the two index-closure bounds verified in the proof of Lemma~\ref{lem:window_contraction} of Part~I (with $q = k$, top level $t - 1$ in place of $t$, shifts $(M, N) = (D_-, D_+)$, and window bounds $(A, B) = (A_-, A_+)$) yields parts~1 and~2 immediately.
\end{proof}

Proposition~\ref{thm:skew_product} lifts $k$-automaticity of the mod-$m$ base to $k$-regularity of the unbounded integer fiber, using Lemma~\ref{lem:window_index}.

\begin{proposition}\label{thm:skew_product}
Let $a : \N_0 \to \Z$ be a well-defined sequence satisfying a strictly contractive linear mod-$m$-feedback $k$-meta-regular recurrence \eqref{eq:meta_reg_def} of order $t \Ge 1$. Then
\begin{equation}\label{eq:skew_equiv}
(a(n))_{n \Ge 0} \text{ is } k\text{-regular} \quad \Longleftrightarrow \quad (a(n) \bmod m)_{n \Ge 0} \text{ is } k\text{-automatic}.
\end{equation}
More precisely, with $A_-, A_+, I_i, N_0$ chosen as in Lemma~\ref{lem:window_index} ($n_1 := n_0$), $D := 1 + \sum_{i=0}^{t-1} |I_i|$, $d_- := \lceil A_- / k^t \rceil$, and $d_+ := 1 + \lfloor (A_+ - 1) / k^t \rfloor$, if the augmented switching tuple $\mathbf{b}(n) := (b(n - d_-), \dots, b(n + d_+), \min(n, N_0))$ of $b(n) := a(n) \bmod m$ extended by $b(n) := 0$ for $n < 0$, is recognized by an MSB-first $k$-DFAO of $|Q|$ states, then $\rk_k(a) \Le |Q| \cdot D$. The same sufficiency proof applies verbatim when $b : \N_0 \to \Sigma_m$ is any externally supplied $k$-automatic switching sequence over any finite alphabet.
\end{proposition}

\begin{proof}
If $(a(n))_{n \Ge 0}$ is $k$-regular, then $(a(n) \bmod m)_{n \Ge 0}$ is $k$-automatic by \citet{AlloucheShallit1992}, proving the forward implication in \eqref{eq:skew_equiv}.

Conversely, suppose $b(n) := a(n) \bmod m$, or an externally supplied switching sequence $b$ over a finite alphabet, is $k$-automatic. Extend $a(n) := 0$ and $b(n) := 0$ for all $n < 0$. Define the fiber vector
\begin{equation}\label{eq:fiber_vec}
F(n) := \Bigl(\bigl(a(k^i n + s)\bigr)_{0 \Le i \Le t - 1, \; s \in I_i}, \; 1\Bigr)^T \in \Z^D \qquad (n \Ge 0).
\end{equation}
Because $k$-automatic sequences are closed under shifts, finite modifications, and finite Cartesian products \citep{AlloucheShallit2003}, the augmented tuple $\mathbf{b}$ is $k$-automatic with finite image $\Delta$.

We construct matrices $M_r(\alpha) \in \Z^{D \times D}$ ($r \in \Sigma_k$, $\alpha \in \Delta$) such that for all $n \Ge 0$ and all $r \in \Sigma_k$,
\begin{equation}\label{eq:fiber_step}
F(k n + r) = M_r\bigl(\mathbf{b}(n)\bigr) F(n).
\end{equation}
Fix $n \Ge 0$ and $r \in \Sigma_k$. If $n < N_0$, the final component $\min(n, N_0) = n$ of $\mathbf{b}(n)$ identifies $n$ uniquely; define $M_r(\mathbf{b}(n))$ to have zeros in its first $D - 1$ columns and $F(k n + r)$ from \eqref{eq:fiber_vec} in its final column, which multiplies the constant entry~$1$ of $F(n)$ to produce $F(k n + r)$. In particular, $M_0(\mathbf{b}(0)) F(0) = F(0)$.

If instead $n \Ge N_0$, the last coordinate of $F(k n + r)$ stays $1$, and every coordinate $(i, s)$ with $0 \Le i \Le t - 2$ equals the $(i + 1, k^i r + s)$-coordinate of $F(n)$ by part~1 of Lemma~\ref{lem:window_index}. For $i = t - 1$, writing $k^{t-1} r + s = k^t d + j$ gives $n + d \Ge n_0$ and $-d_- \Le d \Le d_+$ by part~2 of Lemma~\ref{lem:window_index}. Substituting \eqref{eq:meta_reg_def} at $n + d$ expresses $a(k^t(n + d) + j)$ as a linear combination of $1$ and terms $a(k^{i_{j,\ell}} n + k^{i_{j,\ell}} d + d_{j,\ell}(b(n + d)))$, whose coefficients depend only on the coordinate $b(n + d)$ of $\mathbf{b}(n)$ and whose indices all belong to $F(n)$ in \eqref{eq:fiber_vec} by part~2 of Lemma~\ref{lem:window_index} and \eqref{eq:AB_contraction}. This establishes \eqref{eq:fiber_step}.

Let $(Q, \Sigma_k, \delta, q_0, \Delta, \tau)$ be an MSB-first $k$-DFAO recognizing $\mathbf{b}$ with $\delta(q_0, 0) = q_0$, and write $q(n) := \delta^*(q_0, w)$ for any $w \in \Sigma_k^*$ with $[w]_k = n$. Then $q(k n + r) = \delta(q(n), r)$ and $\mathbf{b}(n) = \tau(q(n))$ for all $n \Ge 0$ and $r \in \Sigma_k$. Define $\mathbf{W}(n) := \mathbf{e}_{q(n)} \otimes F(n) \in \Z^{|Q| D}$ and, for each $r \in \Sigma_k$, the block matrix $\mathcal{T}_r \in \Z^{(|Q| D) \times (|Q| D)}$ whose $(q', q)$-block is
\[
(\mathcal{T}_r)_{q', q} := \begin{cases}
M_r(\tau(q)) & \text{if } q' = \delta(q, r), \\
0 & \text{otherwise.}
\end{cases}
\]
Combining the fiber step with this block structure gives $\mathbf{W}(k n + r) = \mathbf{e}_{\delta(q(n), r)} \otimes (M_r(\tau(q(n))) F(n)) = \mathcal{T}_r \mathbf{W}(n)$ for all $n \Ge 0$ and $r \in \Sigma_k$, with $\mathcal{T}_0 \mathbf{W}(0) = \mathbf{W}(0)$. Induction on word length gives $\mathbf{W}([w]_k) = \mathcal{T}_{w_L} \cdots \mathcal{T}_{w_1} \mathbf{W}(0)$ for every $w = w_1 \cdots w_L \in \Sigma_k^*$. Letting $\mathbf{e}_a \in \Q^D$ extract the $(0, 0)$-entry $a(n)$ of $F(n)$ in \eqref{eq:fiber_vec} and setting $\mathbf{1}_Q := \sum_{q \in Q} \mathbf{e}_q$, we obtain
\[
a([w]_k) = (\mathbf{1}_Q^T \otimes \mathbf{e}_a^T) \mathbf{W}([w]_k) = \mathbf{W}(0)^T \mathcal{T}_{w_1}^T \cdots \mathcal{T}_{w_L}^T (\mathbf{1}_Q \otimes \mathbf{e}_a),
\]
with $\mathbf{W}(0)^T \mathcal{T}_0^T = \mathbf{W}(0)^T$. Matching this expression to \eqref{eq:lin_rep} of Definition~\ref{def:auto_reg} shows that $a$ is $k$-regular with $\rk_k(a) \Le |Q| \cdot D$, establishing \eqref{eq:skew_equiv}.
\end{proof}

Putting Theorem~\ref{thm:def4_collapse} and Proposition~\ref{thm:skew_product} together gives $k$-regularity for every modulus $m \Ge 2$.

\begin{theorem}\label{thm:grand_collapse}
Every well-defined integer sequence $a : \N_0 \to \Z$ satisfying a strictly contractive linear mod-$m$-feedback $k$-meta-regular recurrence \eqref{eq:meta_reg_def} is $k$-regular for every integer modulus $m \Ge 2$. The same conclusion holds if the mod-$m$ feedback inside the coefficients and offsets of \eqref{eq:meta_reg_def} involves arbitrary finite nesting depth at levels $0 \Le i \Le t - 1$.
\end{theorem}

\begin{proof}
Because all coefficients $c_{j,\ell}(r)$ and $e_j(r)$ are integers, reducing \eqref{eq:meta_reg_def} modulo~$m$ yields a closed finite-alphabet recurrence for $b(n) := a(n) \bmod m \in \Sigma_m$:
\[
b(k^t n + j) = \Bigl(\sum_{\ell=1}^{s} c_{j,\ell}(b(n)) b\bigl(k^{i_{j,\ell}} n + d_{j,\ell}(b(n))\bigr) + e_j(b(n))\Bigr) \bmod m,
\]
valid for all $n \Ge n_0$ and $0 \Le j < k^t$. Every scale satisfies $0 \Le i_{j,\ell} \Le t - 1$ and the offsets lie in $[-D_-, D_+]$, so this recurrence satisfies \eqref{eq:meta_auto_rec} in Definition~\ref{def:meta_auto} (with base $k$ and level $t - 1$ in place of $q$ and $t$), including when finite-depth mod-$m$ nesting occurs inside the coefficients or offsets.

By Theorem~\ref{thm:def4_collapse} of Part~I, $b$ is $k$-automatic. In the un-nested case \eqref{eq:meta_reg_def}, \eqref{eq:skew_equiv} of Proposition~\ref{thm:skew_product} yields $k$-regularity of $a$. When the coefficients and offsets depend on a finite tuple $(E_1(n), \dots, E_p(n))$ of nested mod-$m$ expressions of $b$, Lemma~\ref{lem:multiplexing} of Part~I, via \eqref{eq:fixed_shift_rec}, expresses that tuple for $n \Ge n_1$ as a deterministic coding of $(b(k^i n + u))_{0 \Le i \Le t - 1, \; -D_-' \Le u \Le D_+'}$, which is $k$-automatic over $\Sigma_m^p$ by closure under arithmetic subsequences, shifts, products, and codings; applying the external-switch version of Proposition~\ref{thm:skew_product} then proves that $a$ is $k$-regular.
\end{proof}

As a consequence of the external-switch version of Proposition~\ref{thm:skew_product}, any automatic-driven Stern recurrence
\begin{equation*}
a(2n) = a(n), \qquad a(2n + 1) = a(n) + c \, a\bigl(n + b(n)\bigr) \qquad (n \Ge 1,\; c \in \Z).
\end{equation*}
is $2$-regular whenever $b : \N_0 \to \{0, 1\}$ is $2$-automatic.

\section{Subset-construction growth and the non-regular boundary}\label{sec:boundary}

Theorem~\ref{thm:grand_collapse} rules out any loss of $k$-regularity as the feedback modulus $m$ increases from $2$ to $3, 4, \dots$ under the contraction condition $i_{j,\ell} < t$, yet empirical $k$-kernel rank screening fails to stabilize at $m \Ge 3$ for two computational reasons. First, the minimal MSB-first $k$-DFAO size of $b(n) = a(n) \bmod m$ and the exact $k$-kernel rank of $a(n)$ grow rapidly with $m$. Second, divide-and-conquer recurrences evolve top-down (from $n$ to $k n + r$), so a small MSB-first automaton tracks them directly, whereas reversing the automaton to compute the LSB-first $k$-kernel performs a subset construction that can grow exponentially in state count.

Table~\ref{tab:blowup} compares exact minimal MSB-first mod-$m$ $2$-DFAO sizes against empirical LSB-first mod-$m$ $2$-kernel counts through depth $e \Le 9$ and $2$-kernel ranks for four strictly contractive skeletons across $m \in \{2, 3, 4\}$. Minimal DFAOs are obtained via Theorem~\ref{thm:def4_collapse} with Moore minimization and checked against $20{,}000$ terms, while exact $2$-kernel ranks are extracted by rational reduced row-echelon form (RREF) from a $512$-term observation window $W_{\mathrm{obs}} = 512$ and cross-checked on $50{,}000$ terms.

For instance, the prototype recurrence \eqref{eq:proto_intro} with $a(n) \bmod 3$ in place of $a(n) \bmod 2$ has at least $223$ distinct LSB mod-$3$ $2$-kernel subsequences through depth~$9$, yet its minimal MSB mod-$3$ $2$-DFAO has only $15$ states and its exact $2$-kernel rank is $32$. Similarly, the mod-$3$ version $w_{3,3}$ of the sequence $w_3$ studied in Section~\ref{sec:jsr_examples} exceeds $400$ LSB mod-$3$ subsequences through depth~$9$, yet has a $24$-state MSB mod-$3$ $2$-DFAO and exact $2$-kernel rank~$66$. Small observation windows also cause spurious low-rank plateaus: on the prototype \eqref{eq:proto_intro} at $m = 3$, rank estimation plateaus at $26$ for $W_{\mathrm{obs}} = 128$ and at $30$ for $W_{\mathrm{obs}} = 256$ before reaching its verified rank~$32$ at $W_{\mathrm{obs}} = 512$.

\begin{table}[ht]
\centering
\caption{Minimal MSB-first mod-$m$ $2$-DFAO sizes (verified on $20{,}000$ terms), empirical LSB-first mod-$m$ $2$-kernel counts through depth $e \Le 9$ (observation window $W_{\mathrm{obs}} = 512$, capped at $401$), and $2$-kernel ranks (exact when closed and verified on $50{,}000$ terms, or observed lower bounds when exceeding the window) for four strictly contractive skeletons with $r := a(n) \bmod m$. Initial values are $a(0) = 0, a(1) = 1$ for the base-$2$ skeletons and $(0, 1, 1, 2)$ for the base-$4$ skeleton $\xi_4$. The skeletons are: Prototype, $a(2n) = a(n)$, $a(2n+1) = a(n) + a(n+r)$; $w_{3,m}$, $a(2n) = a(n) + a(n+1-r)$, $a(2n+1) = 2a(n) + a(n+1-r)$; $\xi_1$, $a(2n) = a(n) + a(n-1+r)$, $a(2n+1) = 2a(n) + a(n+1-r)$; and $\xi_4$, $a(4n) = a(4n+1) = a(2n+r)$, $a(4n+2) = a(2n+1-r) + a(n)$, $a(4n+3) = a(2n+r) + a(n)$.}
\label{tab:blowup}
\footnotesize
\setlength{\tabcolsep}{6pt}
\begin{tabular}{@{}lcccc@{}}
\toprule
\textbf{Skeleton} & $m$ & \textbf{Min MSB} & \textbf{LSB ($e \Le 9$)} & $\rk_2(a)$ \\
\midrule
Prototype & $2$ & $4$ & $7$ & $6$ \\
Prototype & $3$ & $15$ & $\Ge 223$ & $32$ \\
Prototype & $4$ & $59$ & $\Ge 401$ & finite ($\Ge 85$) \\
$w_{3,m}$ & $2$ & $3$ & $4$ & $3$ \\
$w_{3,m}$ & $3$ & $24$ & $\Ge 401$ & $66$ \\
$w_{3,m}$ & $4$ & $70$ & $\Ge 401$ & finite ($\Ge 194$) \\
$\xi_1$ & $2$ & $3$ & $4$ & $5$ \\
$\xi_1$ & $3$ & $72$ & $\Ge 401$ & finite ($\Ge 164$) \\
$\xi_1$ & $4$ & $384$ & $\Ge 401$ & finite ($\Ge 261$) \\
$\xi_4$ & $2$ & $7$ & $16$ & $5$ \\
$\xi_4$ & $3$ & $208$ & $\Ge 401$ & finite ($\Ge 233$) \\
\bottomrule
\end{tabular}
\end{table}

The strict contraction hypothesis $i_{j,\ell} < t$ of Theorem~\ref{thm:grand_collapse} cannot be weakened. Relaxing $i_{j,\ell} < t$ by a single level to causal same-level modulo-$2$ feedback ($i_0 = t = 2$, $k = 2$, $m = 2$) produces an unbounded linearly growing sequence that is not $b$-regular for any integer base $b \Ge 2$. The modulo-$2$ binary obstruction of Lemma~\ref{lem:dyadic_markers} and Theorem~\ref{thm:same_level_nonauto} lifts to an unbounded integer recurrence at $i_0 = t = 2$, showing that $i_{j,\ell} < t$ is best possible.

\begin{theorem}\label{thm:same_level_nonreg}
Define the causal integer sequence $B : \N_0 \to \N_0$ by $B(0) = B(1) = B(3) = 0$, $B(2) = 1$, and for all $n \Ge 1$,
\begin{align}
B(4n) &= B(2n) + 2 B(n), \label{eq:B_0}\\
B(4n + 1) &= B(2n) + \bigl(B(4n - 1) \bmod 2\bigr), \label{eq:B_1}\\
B(4n + 2) &= B(4n + 1) + B\bigl(4n + 1 - (B(2n) \bmod 2)\bigr) - 2 B(2n), \label{eq:B_2}\\
B(4n + 3) &= B(4n + 1) + 2 B(n). \label{eq:B_3}
\end{align}
Then:
\begin{enumerate}
\item $B$ is globally well-defined, satisfies $0 \Le B(n) \Le n / 2$ for all $n \Ge 0$, and obeys $B(2^k) = (2^k - (-1)^k) / 3$ for all $k \Ge 1$;
\item $B$ is not $b$-regular for any integer base $b \Ge 2$.
\end{enumerate}
\end{theorem}

\begin{proof}
(1) For every $n \Ge 1$, all right-hand indices in \eqref{eq:B_0}--\eqref{eq:B_3} are strictly smaller than the left-hand index, so $B$ is causally well-defined. Set $r_1 := B(4n - 1) \bmod 2 \in \{0, 1\}$ and $u := B(2n) \bmod 2 \in \{0, 1\}$. We prove $0 \Le B(m) \Le m / 2$ by strong induction on $m \Ge 0$. The cases $m \Le 3$ hold from $B(0) = B(1) = B(3) = 0$ and $B(2) = 1$.

For $m = 4n + j$ ($n \Ge 1$), the induction hypothesis gives $0 \Le B(n) \Le n / 2$ and $0 \Le B(2n) \Le n$. When $j = 0$, \eqref{eq:B_0} gives $0 \Le B(4n) = B(2n) + 2 B(n) \Le 2n = 4n / 2$. When $j = 1$, \eqref{eq:B_1} gives $0 \Le B(4n + 1) = B(2n) + r_1 \Le n + 1 \Le (4n + 1) / 2$. When $j = 2$, evaluating \eqref{eq:B_2} by the parity $u$ gives
\begin{equation}\label{eq:B2_cases}
B(4n + 2) = \begin{cases}
2 B(4n + 1) - 2 B(2n) = 2 r_1 \in \{0, 2\} & \text{if } u = 0, \\
B(4n + 1) + B(4n) - 2 B(2n) = 2 B(n) + r_1 \in [0, n + 1] & \text{if } u = 1,
\end{cases}
\end{equation}
and both intervals in \eqref{eq:B2_cases} lie in $[0, 2n + 1] = [0, (4n + 2) / 2]$. When $j = 3$, \eqref{eq:B_3} gives $0 \Le B(4n + 3) = B(4n + 1) + 2 B(n) \Le 2n + 1 < (4n + 3) / 2$. Along powers of~$2$, \eqref{eq:B_0} gives $B(2) = 1$, $B(4) = 1$, and $B(2^{k+2}) = B(2^{k+1}) + 2 B(2^k)$ for $k \Ge 1$, whose unique solution is $B(2^k) = (2^k - (-1)^k) / 3$.

(2) Reducing \eqref{eq:B_0}, \eqref{eq:B_1}, and \eqref{eq:B_3} modulo~$2$ gives $(B(n) \bmod 2) = a(n)$ for $n \Le 3$ and, for $n \Ge 1$,
\[
B(4n) \equiv B(2n), \qquad B(4n + 1) \equiv B(2n) + B(4n - 1), \qquad B(4n + 3) \equiv B(4n + 1) \pmod 2.
\]
At $4n + 2$, \eqref{eq:B2_cases} yields $B(4n + 2) = 2 r_1 \equiv 0 \pmod 2$ when $u = 0$ and $B(4n + 2) = 2 B(n) + r_1 \equiv r_1 \pmod 2$ when $u = 1$, so $B(4n + 2) \equiv u \cdot r_1 \pmod 2$. Combining this with the congruences above shows that $(B(n) \bmod 2)_{n \Ge 0}$ coincides identically with the binary sequence $a$ satisfying \eqref{eq:same_level_01}--\eqref{eq:same_level_23} in Lemma~\ref{lem:dyadic_markers} and Theorem~\ref{thm:same_level_nonauto} of Part~I, which is not $b$-automatic for any integer $b \Ge 2$. By \citet{AlloucheShallit1992}, $B$ cannot be $b$-regular for any integer base $b \Ge 2$.
\end{proof}

A purely additive variant of Theorem~\ref{thm:same_level_nonreg} likewise fails to be $b$-regular without any subtraction term.

\begin{remark}
Omitting the terms $+2B(n)$ in \eqref{eq:B_0} and \eqref{eq:B_3} and $-2B(2n)$ in \eqref{eq:B_2}, and replacing $B(4n - 1) \bmod 2$ by $A(4n - 1)$ in \eqref{eq:B_1}, gives the purely additive Stern-type recurrence with $A(0) = A(1) = A(3) = 0$, $A(2) = 1$, and for $n \Ge 1$,
\begin{align*}
A(4n) &= A(2n), & A(4n + 1) &= A(4n - 1) + A(2n),\\
A(4n + 2) &= A(4n + 1) + A\bigl(4n + 1 - (A(2n) \bmod 2)\bigr), & A(4n + 3) &= A(4n + 1),
\end{align*}
which likewise reduces modulo~$2$ to $\bar{a}$ and is not $b$-regular for any integer base $b \Ge 2$.
\end{remark}

\section{Prefix-freezing Stern sequences and the Dedekind psi rank law}\label{sec:freezing}

We now look more closely at the $2$-regular sequences produced by mod-$m$ feedback, beginning with the family that generalizes our prototype \eqref{eq:proto_intro}: the mod-$m$ indicator Stern sequence $a_m : \N_0 \to \N_0$, defined by $a_m(0) := 0$, $a_m(1) := 1$, and, for all $n \Ge 1$,
\begin{equation}\label{eq:am_def}
a_m(2n) := a_m(n), \qquad a_m(2n + 1) := a_m(n) + a_m\bigl(n + \ind{m \nmid a_m(n)}\bigr).
\end{equation}
Recall that classical Stern's diatomic sequence \eqref{eq:stern} satisfies $\gcd(s(n), s(n + 1)) = 1$ for all $n \Ge 1$, and its pair vector $V(n) := (s(n), s(n + 1))^T$ evolves in MSB-first binary order via $V(2n) = S_0 V(n)$ and $V(2n + 1) = S_1 V(n)$, where
\begin{equation}\label{eq:stern_mats}
S_0 := \begin{pmatrix} 1 & 0 \\ 1 & 1 \end{pmatrix}, \qquad S_1 := \begin{pmatrix} 1 & 1 \\ 0 & 1 \end{pmatrix} \in \mathrm{SL}_2(\Z).
\end{equation}
The projective line $\PP^1(\Z/m\Z)$ consists of classes $[x : y]$ of pairs $(x, y) \in (\Z/m\Z)^2$ with $\gcd(x, y, m) = 1$ modulo $(\Z/m\Z)^\times$; its cardinality is the Dedekind psi function
\begin{equation}\label{eq:dedekind_psi}
\psi(m) := |\PP^1(\Z/m\Z)| = m \prod_{p \mid m} \Bigl(1 + \frac{1}{p}\Bigr).
\end{equation}
Set $\mathcal{S}_m := \PP^1(\Z/m\Z) \setminus \{[0 : 1]\}$, which has cardinality $\psi(m) - 1$ by \eqref{eq:dedekind_psi}.

Lemma~\ref{lem:prefix_freezing} expresses $a_m(n)$ in terms of $s(n)$ and binary prefixes.

\begin{lemma}\label{lem:prefix_freezing}
Let $m \Ge 2$ be an integer. For every $n \Ge 1$:
\begin{enumerate}
\item if no binary prefix $q = \lfloor n / 2^e \rfloor$ ($e \Ge 0$) of $n$ satisfies $m \mid s(q)$, then $a_m(n) = s(n)$ and $m \nmid a_m(n)$;
\item otherwise, letting $q$ be the shortest binary prefix of $n$ with $m \mid s(q)$ and writing $n = 2^e q + j$ with $0 \Le j < 2^e$, we have $a_m(n) = 2^{s_2(j)} s(q)$ and $m \mid a_m(n)$.
\end{enumerate}
\end{lemma}

\begin{proof}
We prove both parts simultaneously by strong induction on $n \Ge 1$. For $n = 1$, the only prefix is $q = 1$, $s(1) = 1$ is not divisible by~$m$, and $a_m(1) = 1 = s(1)$ by \eqref{eq:stern}.

First check an even index $2n$ ($n \Ge 1$). The binary prefixes of $2n$ are those of $n$ together with $2n$. If $n = 2^e q + j$ froze at shortest prefix $q$, then $2n = 2^{e+1} q + 2j$ has the same shortest freezing prefix $q$ with $s_2(2j) = s_2(j)$, so \eqref{eq:am_def} gives $a_m(2n) = a_m(n) = 2^{s_2(2j)} s(q)$. If $n$ did not freeze, then $s(2n) = s(n)$ by \eqref{eq:stern} is not divisible by~$m$, so $2n$ does not freeze and $a_m(2n) = s(n) = s(2n)$.

Next check an odd index $2n + 1$ ($n \Ge 1$). If $n = 2^e q + j$ froze at $q$, then $m \mid a_m(n)$ by induction, so \eqref{eq:am_def} yields $a_m(2n + 1) = 2 a_m(n) = 2^{s_2(j) + 1} s(q) = 2^{s_2(2j + 1)} s(q)$. Suppose instead that no prefix of $n$ froze; then $a_m(n) = s(n)$ with $m \nmid s(n)$, and \eqref{eq:am_def} gives $a_m(2n + 1) = s(n) + a_m(n + 1)$.

We claim that $a_m(n + 1) = s(n + 1)$. If $a_m(n + 1) \neq s(n + 1)$, then since $n + 1 < 2n + 1$, the induction hypothesis writes $n + 1 = 2^e q + j$ ($0 \Le j < 2^e$) for a shortest prefix $q$ with $m \mid s(q)$. Necessarily $j \Ge 1$, because $j = 0$ would give $a_m(n + 1) = 2^0 s(q) = s(2^e q) = s(n + 1)$ by \eqref{eq:stern}. Subtracting~$1$ yields $n = 2^e q + (j - 1)$ with $0 \Le j - 1 < 2^e$, making $q$ a binary prefix of $n$ with $m \mid s(q)$, a contradiction. Hence $a_m(2n + 1) = s(n) + s(n + 1) = s(2n + 1)$ by \eqref{eq:stern}, which matches part~1 when $m \nmid s(2n + 1)$ and part~2 with $q = 2n + 1$, $e = j = 0$ when $m \mid s(2n + 1)$.
\end{proof}

Thus $a_m(n)$ follows Stern's sequence \eqref{eq:stern} along binary prefixes until it reaches a prefix $q$ with $m \mid s(q)$, after which each appended $1$-bit doubles the value; for instance $a_2(7) = 4 \neq 3 = s(7)$ and $a_3(11) = 6 \neq 5 = s(11)$.

To match the upper bound from $\PP^1(\Z/m\Z)$ with a tight lower bound, we work with the Hankel right-derivative functions $f_x(y) := a_m([x y]_2)$, $x, y \in \{0, 1\}^*$. Write $S_w := S_{w_L} \cdots S_{w_1}$ for $w = w_1 \cdots w_L \in \{0, 1\}^*$, with $S_\varepsilon := I$. Define $\Phi_{\mathrm{fr}}(y) := 2^{s_2([y]_2)}$ and, for each active state $\theta \in \mathcal{S}_m$, define
\begin{equation}\label{eq:phi_psi_theta}
\bigl(\phi_\theta(y),\, \psi_\theta(y)\bigr) := 2^{s_2([y_2]_2)} \cdot (\text{first row of } S_{y_1}),
\end{equation}
where $y = y_1 y_2$ splits at the shortest prefix $y_1$ of $y$ satisfying $S_{y_1} \theta = [0 : 1]$, or $y_1 = y$ and $y_2 = \varepsilon$ if none exists.

\begin{lemma}\label{lem:hankel_lower}
For every integer $m \Ge 2$, the $2\psi(m)$ canonical functions $\{f_\varepsilon, \Phi_{\mathrm{fr}}\} \cup \{\phi_\theta, \psi_\theta : \theta \in \mathcal{S}_m\}$ defined via \eqref{eq:phi_psi_theta} all belong to $\spn_{\Q}\{f_x : x \in \{0, 1\}^*\}$ and are linearly independent over $\Q$.
\end{lemma}

\begin{proof}
We first show that $\{f_\varepsilon, \Phi_{\mathrm{fr}}\} \cup \{\phi_\theta, \psi_\theta : \theta \in \mathcal{S}_m\}$ lies inside $\spn_{\Q}\{f_x : x \in \{0, 1\}^*\}$. By \eqref{eq:stern_mats}, $V(2^{m-2}) = S_0^{m-2}(1, 1)^T = (1, m - 1)^T$ and hence $s(2^{m-1} + 1) = 1 + (m - 1) = m$; moreover, every proper binary prefix of $2^{m-1} + 1$ is a power of~$2$ with Stern value~$1$ by \eqref{eq:stern}, so $2^{m-1} + 1$ is its own shortest freezing prefix. Lemma~\ref{lem:prefix_freezing} therefore gives $f_{(2^{m-1} + 1)_2}(y) = m \Phi_{\mathrm{fr}}(y)$, spanning $\Phi_{\mathrm{fr}}$.

For any active prefix $x \in \{0, 1\}^*$ in state $\theta = [s([x]_2) : s([x]_2 + 1)] \in \mathcal{S}_m$, Lemma~\ref{lem:prefix_freezing} and \eqref{eq:phi_psi_theta} yield $f_x(y) = s([x]_2) \phi_\theta(y) + s([x]_2 + 1) \psi_\theta(y)$. Fix $\theta = [x_0 : y_0] \in \mathcal{S}_m$ with $1 \Le x_0 < m$ and $\gcd(x_0, y_0, m) = 1$. Every prime dividing $\gcd(x_0, m)$ fails to divide~$y_0$; by the Chinese Remainder Theorem, choose $y_0' \Ge 1$ satisfying $y_0' \equiv y_0 \pmod m$ and $y_0' \equiv 1 \pmod p$ for every prime $p \mid x_0$ with $p \nmid m$.

Then $\gcd(x_0, y_0') = 1$, so by the Calkin--Wilf bijection \citep{CalkinWilf2000} there is a unique integer $n_1 \Ge 1$ with $(s(n_1), s(n_1 + 1)) = (x_0, y_0')$. Because the backward Euclidean step in \eqref{eq:stern} never increases the first coordinate, every binary prefix $q$ of $n_1$ satisfies $1 \Le s(q) \Le x_0 < m$, so $n_1$ is active in state $\theta$. Setting $n_2 := 2^m n_1$ appends $m$ zeros; because $S_0^m \equiv I \pmod m$ and $s(q) = x_0 < m$ on all new prefixes, $n_2$ is also active in state $\theta$ with $(s(n_2), s(n_2 + 1)) = (x_0, y_0' + m x_0)$. Since the determinant $x_0(y_0' + m x_0) - x_0 y_0' = m x_0^2$ is nonzero, $f_{(n_1)_2}$ and $f_{(n_2)_2}$ span both $\phi_\theta$ and $\psi_\theta$.

Next we show that $[-1 : 1]$ is reachable from any $\theta = [x_0 : y_0] \in \mathcal{S}_m$ inside $\mathcal{S}_m$. Set $d := \gcd(x_0, m) < m$, so $\gcd(y_0, d) = 1$. For each prime $p \mid m$ with $p \nmid x_0$, the congruence $x_0 + y_0 + r x_0 \equiv 0 \pmod p$ excludes only one residue class of $r \pmod p$; by the Chinese Remainder Theorem, pick $r \Ge 0$ such that $p \nmid (x_0 + y_0 + r x_0)$ for all such primes $p$. Applying $S_0^r$ from \eqref{eq:stern_mats} keeps the first entry equal to $x_0$ and remains in $\mathcal{S}_m$, and $S_1 S_0^r \theta = [x_0' : y_0']$ has $x_0' = x_0 + y_0 + r x_0$ coprime to $m$. Choosing $r' \Ge 0$ with $r' \equiv -1 - y_0'(x_0')^{-1} \pmod m$ then sends $[x_0' : y_0']$ via $S_0^{r'}$ to $[-1 : 1]$ without leaving $\mathcal{S}_m$.

To isolate a single active state, define the annihilation functional $\Omega_w$ for any $w \in \{0, 1\}^*$ by
\[
\Omega_w(g) := g(w 1 1) + g(w 0 1) - 3 g(w 1),
\]
acting on functions $g : \{0, 1\}^* \to \Q$. Evaluating $\Omega_w$ with Lemma~\ref{lem:prefix_freezing} splits into three cases for a trajectory starting from an active state $\theta \in \mathcal{S}_m$ or from the frozen state:
\begin{enumerate}
\item If the trajectory is already frozen at $w$ with value $C$, then $g(w 1) = g(w 0 1) = 2C$ and $g(w 1 1) = 4C$, so $\Omega_w(g) = 0$; in particular, $\Omega_w(\Phi_{\mathrm{fr}}) = 0$.
\item If the trajectory is active at $w$ with Stern vector $(u', v')$ and does not freeze at $w 1$ (so $S_w \theta \neq [-1 : 1]$), then $g(w 1) = u' + v'$, $g(w 0 1) = 2 u' + v'$, and $g(w 1 1) = u' + 2 v'$, giving $\Omega_w(g) = 0$.
\item If the trajectory is active at $w$ with Stern vector $(u', v')$ and freezes at $w 1$ (so $S_w \theta = [-1 : 1]$), then $g(w 1 1) = 2(u' + v')$, giving $\Omega_w(g) = (2 u' + 2 v') + (2 u' + v') - 3(u' + v') = u'$.
\end{enumerate}
Because $S_w$ acts bijectively on $\PP^1(\Z/m\Z)$, at most one state $\theta \in \mathcal{S}_m$ satisfies $S_w \theta = [-1 : 1]$.

We can now prove linear independence. Suppose that for all $y \in \{0, 1\}^*$,
\begin{equation}\label{eq:hankel_dep}
c_\varepsilon f_\varepsilon(y) + c_{\mathrm{fr}} \Phi_{\mathrm{fr}}(y) + \sum_{\eta \in \mathcal{S}_m} \bigl(\alpha_\eta \phi_\eta(y) + \beta_\eta \psi_\eta(y)\bigr) = 0.
\end{equation}
For each $\theta \in \mathcal{S}_m$, construct a word $w_\theta$ staying inside $\mathcal{S}_m$ with $S_{w_\theta} \theta = [-1 : 1]$ using the reachability argument above: if $\theta \neq [-1 : 1]$, then $S_1 \theta \in \mathcal{S}_m$ and $S_1 \theta \neq [1 : 1]$ because $S_1^{-1}[1 : 1] = [0 : 1]$, so choose $u$ sending $S_1 \theta$ to $[-1 : 1]$ inside $\mathcal{S}_m$ and set $w_\theta := 1 u$; if $\theta = [-1 : 1]$, then $S_1 S_0([-1 : 1]) = [1 : 0] \in \mathcal{S}_m \setminus \{[1 : 1]\}$, so choose $u$ sending $[1 : 0]$ to $[-1 : 1]$ inside $\mathcal{S}_m$ and set $w_\theta := 0 1 u$. Write $(p_\theta, q_\theta)$ for the first row of $S_{w_\theta}$. Because $S_u \in \mathrm{SL}_2(\Z)$ has nonnegative entries, its $(1, 1)$-entry is at least~$1$, so both $S_u S_1$ and $S_u S_1 S_0$ satisfy $q_\theta \Ge 1$.

Define $\widetilde{\Omega}_\theta(g) := \Omega_{0^m w_\theta}(g) - \Omega_{w_\theta}(g)$. Because $f_\varepsilon(0^m y) = f_\varepsilon(y)$, we have $\widetilde{\Omega}_\theta(f_\varepsilon) = 0$. Since $S_0^m \equiv I \pmod m$ preserves $\mathcal{S}_m$, the three-case evaluation above implies that both $\Omega_{0^m w_\theta}$ and $\Omega_{w_\theta}$ annihilate $\Phi_{\mathrm{fr}}$ and every $\phi_\eta, \psi_\eta$ with $\eta \neq \theta$. On $\theta$, the matrix $S_{0^m w_\theta} = S_{w_\theta} S_0^m$ has first row $(p_\theta + m q_\theta, q_\theta)$, so applying $\widetilde{\Omega}_\theta$ to \eqref{eq:hankel_dep} gives
\[
(p_\theta + m q_\theta) \alpha_\theta + q_\theta \beta_\theta - (p_\theta \alpha_\theta + q_\theta \beta_\theta) = m q_\theta \alpha_\theta = 0,
\]
forcing $\alpha_\theta = 0$ for all $\theta \in \mathcal{S}_m$. Evaluating \eqref{eq:hankel_dep} at $y = \varepsilon$, where $f_\varepsilon(\varepsilon) = 0$, $\Phi_{\mathrm{fr}}(\varepsilon) = 1$, and $\psi_\eta(\varepsilon) = 0$ by \eqref{eq:phi_psi_theta}, then yields $c_{\mathrm{fr}} = 0$.

Next, because $w_\theta = 1 u$ or $w_\theta = 0 1 u$, we have $\Omega_{w_\theta}(f_\varepsilon) = \Omega_u(\phi_{[1 : 1]} + \psi_{[1 : 1]})$; either the trajectory from $[1 : 1]$ freezes before $u$, or it remains active with $S_u([1 : 1]) \neq [-1 : 1]$ by bijectivity of $S_u$ and $[1 : 1] \notin \{S_1 \theta, [1 : 0]\}$, so $\Omega_{w_\theta}(f_\varepsilon) = 0$ in either case by the three-case evaluation above. Applying $\Omega_{w_\theta}$ to \eqref{eq:hankel_dep} therefore gives $q_\theta \beta_\theta = 0$, forcing $\beta_\theta = 0$ for all $\theta \in \mathcal{S}_m$. Finally, evaluating \eqref{eq:hankel_dep} at $y = 1$ gives $c_\varepsilon a_m(1) = c_\varepsilon = 0$, establishing linear independence.
\end{proof}

Lemmas~\ref{lem:prefix_freezing} and~\ref{lem:hankel_lower} together give the exact $2$-kernel rank of $a_m$ for every integer modulus $m \Ge 2$.

\begin{theorem}\label{thm:dedekind_psi_rank}
For every integer $m \Ge 2$, the mod-$m$ indicator Stern sequence $a_m$ defined by \eqref{eq:am_def} is unbounded $2$-regular with exact $2$-kernel rank
\begin{equation}\label{eq:dedekind_rank}
\rk_2(a_m) = 2 \psi(m) = 2 m \prod_{p \mid m} \Bigl(1 + \frac{1}{p}\Bigr).
\end{equation}
\end{theorem}

\begin{proof}
Lemma~\ref{lem:prefix_freezing}, \eqref{eq:stern_mats}, and \eqref{eq:dedekind_psi} provide an explicit MSB-first linear representation \eqref{eq:lin_rep} of $a_m$ on $1 + 2(\psi(m) - 1) + 1 = 2\psi(m)$ coordinates. One initial coordinate tracks $n = 0$, looping on digit~$0$ and entering active state $[1 : 1]$ with vector $(1, 1)^T$ on digit~$1$. For each of the $\psi(m) - 1$ active states $\theta \in \mathcal{S}_m$, two coordinates store $(s(n), s(n + 1))$; digit~$0$ applies $S_0$, while digit~$1$ applies $S_1$ unless $\theta = [-1 : 1]$, in which case $s(n) + s(n + 1)$ routes into one absorbing coordinate that multiplies by~$1$ on digit~$0$ and by~$2$ on digit~$1$. Hence $\rk_2(a_m) \Le 2\psi(m)$.

Moreover, for every $e \Ge 1$, the integer $2^{m-2+e} + 2^e - 1 = 2^{e-1}(2^{m-1} + 1) + (2^{e-1} - 1)$ has shortest freezing prefix $2^{m-1} + 1$ with $s(2^{m-1} + 1) = m$ and $s_2(2^{e-1} - 1) = e - 1$, so Lemma~\ref{lem:prefix_freezing} gives $a_m(2^{m-2+e} + 2^e - 1) = m \cdot 2^{e-1}$, proving unboundedness.

Conversely, Definition~\ref{def:auto_reg} and Lemma~\ref{lem:hankel_lower} yield $\rk_2(a_m) = \dim_{\Q} \spn_{\Q}\{f_x : x \in \{0, 1\}^*\} \Ge 2\psi(m)$, which together with \eqref{eq:dedekind_psi} establishes \eqref{eq:dedekind_rank}.
\end{proof}

Direct rational RREF checks match \eqref{eq:dedekind_rank} for $m \in \{2, \dots, 11\}$:
\begin{equation*}
\bigl(\rk_2(a_2), \dots, \rk_2(a_{11})\bigr) = (6, 8, 12, 12, 24, 16, 24, 24, 36, 24).
\end{equation*}
For $m = 2$, the prototype \eqref{eq:proto_intro} has exact rank~$6$, average growth exponent $\log_2(3/2)$ matching classical Stern \eqref{eq:stern}, and linear maximal growth $\max_{2^e \Le n < 2^{e+1}} a_2(n) = 2^e$, attained at $a_2(2^{e+1} - 1) = 2^e$.

\section{Branching modulo-2 feedback and exact joint spectral radii}\label{sec:jsr_examples}

We now analyze three branching mod-$2$-feedback sequences whose growth exponents are given by exact algebraic joint spectral radii. Each sequence is initialized by $0$ at $n = 0$ and $1$ at $n = 1$, and defined for $n \Ge 1$ by
\begin{align}
w_3(2n) &= w_3(n) + w_3\bigl(n + 1 - (w_3(n) \bmod 2)\bigr), \nonumber\\
w_3(2n + 1) &= 2 w_3(n) + w_3\bigl(n + 1 - (w_3(n) \bmod 2)\bigr), \label{eq:w03_def}\\
b_2(2n) &= b_2(n), \qquad b_2(2n + 1) = b_2(n) + b_2\bigl(n + 1 - (b_2(n) \bmod 2)\bigr), \label{eq:b2_def}\\
s_{\mathrm{TM}}(2n) &= s_{\mathrm{TM}}(n), \qquad s_{\mathrm{TM}}(2n + 1) = s_{\mathrm{TM}}(n) + 2 s_{\mathrm{TM}}\bigl(n + (s_{\mathrm{TM}}(n) \bmod 2)\bigr) + 1. \label{eq:v1_def}
\end{align}
Here $w_3$ is the $m = 2$ specialization of the skeleton $w_{3,m}$ in Table~\ref{tab:blowup}.

\subsection{Elementary rank-3 characterization of the sequence $w_3$}

The parity invariant of $w_3$ reduces its recurrence to a $3 \times 3$ nonnegative linear representation.

\begin{proposition}\label{thm:w03_rank3}
Let $w_3$ be defined by \eqref{eq:w03_def}, and set $X(n) := (w_3(n), w_3(2n), w_3(2n + 1))^T$ for $n \Ge 0$.
\begin{enumerate}
\item For all $n \Ge 0$, $X(0) = (0, 0, 1)^T$ and $X(2n + r) = A_r^{(w_3)} X(n)$ ($r \in \{0, 1\}$), where
\begin{equation}\label{eq:w03_mats}
A_0^{(w_3)} := \begin{pmatrix} 0 & 1 & 0 \\ 5 & 0 & 0 \\ 4 & 0 & 1 \end{pmatrix}, \qquad A_1^{(w_3)} := \begin{pmatrix} 0 & 0 & 1 \\ 0 & 0 & 2 \\ 0 & 0 & 3 \end{pmatrix}.
\end{equation}
In particular, $w_3$ is $2$-regular with $\rk_2(w_3) = 3$.
\item We have $\limsup_{n \to \infty} (\log w_3(n)) / \log n = \log_2 3$, attained along $w_3(2^k - 1) = 3^{k-1}$, and $\sum_{n < 2^k} w_3(n) = \Theta\bigl(((3 + \sqrt{57}) / 2)^k\bigr)$.
\end{enumerate}
\end{proposition}

\begin{proof}
We establish simultaneously by strong induction on $n \Ge 1$ that $w_3(n)$ is odd if and only if $v_2(n)$ is even, and that whenever $w_3(n)$ is even, $n$ is even with $w_3(n) = 2 w_3(n / 2)$ and $w_3(n + 1) = 3 w_3(n / 2)$. At $n = 1$ and $n = 2$, \eqref{eq:w03_def} gives $w_3(1) = 1$, $w_3(2) = 2 = 2 w_3(1)$, and $w_3(3) = 3 = 3 w_3(1)$.

For an odd index $2k + 1$ with $k \Ge 1$, \eqref{eq:w03_def} gives $w_3(2k + 1) \equiv w_3(k + 1 - (w_3(k) \bmod 2)) \pmod 2$. If $w_3(k)$ is odd, this equals $w_3(k) \equiv 1 \pmod 2$; if $w_3(k)$ is even, then $k$ is even by induction, so $k + 1$ is odd and $w_3(k + 1) \equiv 1 \pmod 2$. Thus $w_3(2k + 1)$ is always odd, matching $v_2(2k + 1) = 0$. For an even index $2k$ with $k \Ge 1$, if $w_3(k)$ is odd then $v_2(k)$ is even and $v_2(2k)$ is odd, and \eqref{eq:w03_def} yields the even value $w_3(2k) = 2 w_3(k)$ together with $w_3(2k + 1) = 3 w_3(k)$. If $w_3(k)$ is even, then $v_2(k)$ is odd, $v_2(2k)$ is even, $k$ is even, and $w_3(k + 1)$ is odd, so $w_3(2k) = w_3(k) + w_3(k + 1)$ is odd. This completes the induction.

For $r = 1$, oddness of $w_3(2n + 1)$ gives $w_3(4n + 2) = 2 w_3(2n + 1)$ and $w_3(4n + 3) = 3 w_3(2n + 1)$, hence $X(2n + 1) = A_1^{(w_3)} X(n)$ for all $n \Ge 0$ in \eqref{eq:w03_mats}. For $r = 0$, $X(0) = A_0^{(w_3)} X(0)$ holds directly. For $n \Ge 1$, if $w_3(n)$ is odd then $w_3(2n) = 2 w_3(n)$ is even and $w_3(2n + 1) = 3 w_3(n)$, giving $w_3(4n) = 5 w_3(n)$ and $w_3(4n + 1) = 7 w_3(n) = 4 w_3(n) + w_3(2n + 1)$. If $w_3(n)$ is even, the induction invariant yields $w_3(n + 1) = \frac{3}{2} w_3(n)$, so $w_3(2n) = \frac{5}{2} w_3(n)$ is odd and $w_3(2n + 1) = \frac{7}{2} w_3(n)$, whence $w_3(4n) = 2 w_3(2n) = 5 w_3(n)$ and $w_3(4n + 1) = 3 w_3(2n) = 4 w_3(n) + w_3(2n + 1)$. Thus $X(2n) = A_0^{(w_3)} X(n)$ in both cases. The columns $X(0) = (0, 0, 1)^T$, $X(1) = (1, 2, 3)^T$, and $X(2) = (2, 5, 7)^T$ have determinant~$1$, proving $\rk_2(w_3) = 3$ via \eqref{eq:lin_rep}.

For part~2, equipping $\R^3$ with the diagonally rescaled norm $\norm{x} := \max(3|x_1|, |x_2|, |x_3|)$ gives, from \eqref{eq:w03_mats},
\begin{align*}
\norm{A_0^{(w_3)} x} &= \max\bigl(3|x_2|, \, 5|x_1|, \, |4 x_1 + x_3|\bigr) \Le \max\Bigl(3, \, \frac{5}{3}, \, \frac{7}{3}\Bigr) \norm{x} = 3 \norm{x},\\
\norm{A_1^{(w_3)} x} &= 3 |x_3| \Le 3 \norm{x}.
\end{align*}
Hence the norm bounds above and \eqref{eq:jsr_def} give $\rho^*((A_0^{(w_3)})^T, (A_1^{(w_3)})^T) = \rho^*(A_0^{(w_3)}, A_1^{(w_3)}) \Le 3$ and $w_3(n) = O(n^{\log_2 3})$, while $w_3(2^k - 1) = 3^{k-1}$ gives exact attainment. Finally, $\det(x I - (A_0^{(w_3)} + A_1^{(w_3)})) = (x - 1)(x^2 - 3x - 12)$ has unique dominant simple root $(3 + \sqrt{57}) / 2$ with positive projection from $X(0)$, yielding $\sum_{n < 2^k} w_3(n) = \Theta(((3 + \sqrt{57}) / 2)^k)$ via \eqref{eq:sum_powers} and \citet{Dumas2013}.
\end{proof}

\subsection{Exact algebraic growth of the dual mod-2 Stern sequence}

Reversing the parity switch in \eqref{eq:proto_intro} produces the dual mod-$2$ Stern sequence $b_2$ in \eqref{eq:b2_def}, with initial terms $0, 1, 1, 2, 1, 2, 2, 3, 1, 2, 2, 4, 2, 5, 3, 6$. Lemma~\ref{lem:b2_rep} gives its exact $4$-state parity kernel and rank-$7$ linear representation.

\begin{lemma}\label{lem:b2_rep}
Let $b_2$ be defined by \eqref{eq:b2_def} and set $p(n) := b_2(n) \bmod 2$.
\begin{enumerate}
\item For all $n \Ge 0$, $p(2n) = p(n)$, $p(4n + 1) = p(2n + 1)$, $p(8n + 3) = 0$, and $p(8n + 7) = p(2n + 1)$. Thus $p$ is $2$-automatic with minimal $4$-element $2$-kernel $\{p(n), p(2n + 1), p(4n + 3), 0\}$.
\item The sequence $b_2$ is $2$-regular with $\rk_2(b_2) = 7$. Setting
\begin{equation}\label{eq:Y_vec}
Y(n) := \bigl(b_2(n), b_2(2n+1), b_2(4n+1), b_2(4n+3), b_2(8n+5), b_2(8n+3), b_2(8n+7)\bigr)^T,
\end{equation}
we have $Y(0) = (0, 1, 1, 2, 2, 2, 3)^T$ and $Y(2n + r) = A_r^{(b_2)} Y(n)$ for all $n \Ge 0$ and $r \in \{0, 1\}$, where
\begin{equation}\label{eq:b2_mats}
A_0^{(b_2)} := \begin{pmatrix}
1 & 0 & 0 & 0 & 0 & 0 & 0 \\
0 & 0 & 1 & 0 & 0 & 0 & 0 \\
0 & -1 & 2 & 0 & 0 & 0 & 0 \\
0 & 0 & 0 & 0 & 0 & 1 & 0 \\
0 & 0 & 2 & -1 & 1 & 0 & 0 \\
0 & -2 & 2 & 0 & 0 & 1 & 0 \\
0 & 1 & 0 & 0 & 0 & 1 & 0
\end{pmatrix}, \qquad
A_1^{(b_2)} := \begin{pmatrix}
0 & 1 & 0 & 0 & 0 & 0 & 0 \\
0 & 0 & 0 & 1 & 0 & 0 & 0 \\
0 & 0 & 0 & 0 & 1 & 0 & 0 \\
0 & 0 & 0 & 0 & 0 & 0 & 1 \\
0 & 2 & 0 & 4 & 0 & -1 & -1 \\
0 & 0 & -1 & -1 & 1 & 1 & 1 \\
0 & 2 & 1 & 3 & -2 & -1 & 1
\end{pmatrix}.
\end{equation}
\end{enumerate}
\end{lemma}

\begin{proof}
To find the parity $2$-kernel in part~1, note that reducing \eqref{eq:b2_def} modulo~$2$ yields $p(2m) = p(m)$ and $p(2m + 1) = (1 - p(m)) p(m + 1)$ for all $m \Ge 0$, with $m = 0$ checked directly. Using $x^2 = x$ and $x(1 - x) = 0$ on $\{0, 1\}$ gives
\begin{align}\label{eq:b2_parity}
p(4n + 1) &= \bigl(1 - p(2n)\bigr) p(2n + 1) = \bigl(1 - p(n)\bigr)^2 p(n + 1) = p(2n + 1),\nonumber\\
p(8n + 3) &= \bigl(1 - p(4n + 1)\bigr) p(4n + 2) = \bigl(1 - p(2n + 1)\bigr) p(2n + 1) = 0,\\
p(8n + 7) &= \bigl(1 - p(4n + 3)\bigr) p(4n + 4) = \Bigl(1 - \bigl(1 - p(2n + 1)\bigr) p(n + 1)\Bigr) p(n + 1) = p(2n + 1).\nonumber
\end{align}
Hence $\mathcal{K}_2(p) = \{p(n), p(2n + 1), p(4n + 3), 0\}$, proving part~1.

Next, we verify $Y(2n + r) = A_r^{(b_2)} Y(n)$ for $Y(n)$ in \eqref{eq:Y_vec} and all $n \Ge 0$, $r \in \{0, 1\}$. At $n = 0$, direct evaluation gives $Y(0) = A_0^{(b_2)} Y(0)$ and $Y(1) = (1, 2, 2, 3, 5, 4, 6)^T = A_1^{(b_2)} Y(0)$. For $n \Ge 1$, note first an auxiliary invariant: whenever $(p(n), p(n + 1)) = (1, 0)$, the index $n$ must be even, because if $n = 2k + 1$ then $1 = p(2k + 1) = (1 - p(k)) p(k + 1)$ forces $p(k + 1) = 1$ and hence $p(n + 1) = p(2k + 2) = 1$, a contradiction; writing $n = 2k$ with $p(k) = p(n) = 1$ therefore yields $b_2(n + 1) = b_2(2k + 1) = 2 b_2(k) = 2 b_2(n)$.

Using \eqref{eq:b2_parity}, the pair $(p(n), p(n + 1)) \in \{0, 1\}^2$ determines the parity of every argument appearing in $Y(n)$, $Y(2n)$, and $Y(2n + 1)$, expressing every entry linearly in $(b_2(n), b_2(n + 1))$. Direct substitution across the four pairs $(p(n), p(n + 1)) \in \{0, 1\}^2$ verifies all $14$ rows of \eqref{eq:b2_mats}: rows~$1, 2, 4$ of $A_0^{(b_2)}$ and rows~$1$--$4$ of $A_1^{(b_2)}$ are shift identities; rows~$3, 5, 6, 7$ of $A_0^{(b_2)}$ and rows~$6, 7$ of $A_1^{(b_2)}$ hold identically in $(b_2(n), b_2(n + 1))$; and row~$5$ of $A_1^{(b_2)}$ holds identically on $(0, 0), (0, 1), (1, 1)$ while reducing on $(1, 0)$ to the identity $2 b_2(n) - b_2(n + 1) = 0$ proved above. Evaluating \eqref{eq:Y_vec} on $n \in \{0, 1, 2, 3, 5, 7, 10\}$ produces a nonsingular $7 \times 7$ matrix over $\Q$, establishing $\rk_2(b_2) = 7$ via \eqref{eq:lin_rep}.
\end{proof}

Theorem~\ref{thm:b2_exact_jsr} determines the exact average and maximal growth exponents of $b_2$ through a rational block upper-triangular decomposition and an exact extremal polytope norm over $\Q(\sqrt{17})$.

\begin{theorem}\label{thm:b2_exact_jsr}
Let $M_0^{(b_2)} := (A_0^{(b_2)})^T$ and $M_1^{(b_2)} := (A_1^{(b_2)})^T$ be the MSB-first transition matrices of $b_2$ from \eqref{eq:b2_mats}, and set $\lambda_1 := (5 + \sqrt{17}) / 2$.
\begin{enumerate}
\item The matrix $M_0^{(b_2)} + M_1^{(b_2)}$ has unique strictly dominant simple eigenvalue~$3$ with nonzero spectral projection, giving $\sum_{n < 2^e} b_2(n) = \Theta(3^e)$ and average growth exponent $\log_2(3/2) \approx 0.584963$ matching Stern's sequence \eqref{eq:stern}.
\item The pair $(M_0^{(b_2)}, M_1^{(b_2)})$ is non-defective with exact joint spectral radius $\rho^*(M_0^{(b_2)}, M_1^{(b_2)}) = \lambda_1^{1/3}$. Consequently, $b_2(n) = O(n^{\frac{1}{3} \log_2 \lambda_1})$ and
\begin{equation}\label{eq:b2_growth}
\limsup_{n \to \infty} \frac{\log b_2(n)}{\log n} = \frac{1}{3} \log_2 \Bigl(\frac{5 + \sqrt{17}}{2}\Bigr) \approx 0.729842 > \log_2 \varphi.
\end{equation}
\end{enumerate}
\end{theorem}

\begin{proof}
Direct computation from \eqref{eq:b2_mats} gives
\[
\det\bigl(x I - (M_0^{(b_2)} + M_1^{(b_2)})\bigr) = (x - 3)(x - 1)^3(x^3 - x^2 - 3x - 2).
\]
All roots of $x^3 - x^2 - 3x - 2$ in this factorization have modulus strictly less than~$3$ (the real root is approximately $2.4675$, and the complex conjugate pair has modulus approximately $0.9003$). Direct computation of the left and right eigenvectors of $M_0^{(b_2)} + M_1^{(b_2)}$ at $x = 3$ shows that the spectral projection of $Y(0)^T (M_0^{(b_2)} + M_1^{(b_2)})^e \mathbf{e}_1$ onto the $x = 3$ eigenspace equals $3/7 \neq 0$, proving $\sum_{n < 2^e} b_2(n) = \Theta(3^e)$ via \eqref{eq:sum_powers}.

For the lower bound in part~2, write $M_r := M_r^{(b_2)}$. Direct multiplication from \eqref{eq:b2_mats} gives $\det(x I - M_{011}) = x^3(x^2 - 5x + 2)(x^2 - 4x + 1)$, whose dominant root is $\lambda_1 = (5 + \sqrt{17}) / 2$, so $\rho^*(M_0, M_1) \Ge \lambda_1^{1/3}$ by \eqref{eq:jsr_def}. Along the periodic binary sequence $n_k := [11(011)^k]_2 = (24 \cdot 8^k - 3) / 7$ ($k \Ge 1$), \eqref{eq:lin_rep} gives $b_2(n_k) = Y(0)^T M_1^2 M_{011}^k \mathbf{e}_1$. By Cayley--Hamilton for $M_{011}$, checking that the first seven terms $(10, 46, 210, 958, 4370, 19934, 90930)$ obey $b_2(n_{k+2}) = 5 b_2(n_{k+1}) - 2 b_2(n_k)$ proves that this second-order recurrence holds for all $k \Ge 1$ with nonzero projection onto the $\lambda_1$-eigenspace. Thus $b_2(n_k) = \Theta(\lambda_1^k) = \Theta(n_k^{\frac{1}{3} \log_2 \lambda_1})$.

For the upper bound and JSR certification, the $(M_0, M_1)$-invariant subspace generated by $\ker(M_0)$ has dimension~$4$. Conjugating by the explicit integer similarity matrix $P_{b_2} \in \mathrm{GL}_7(\Q)$ recorded in Appendix~\ref{app:certs} block upper-triangularizes $(M_0, M_1)$ as in \eqref{eq:block_upper} into three diagonal blocks of sizes $4 \oplus 2 \oplus 1$: first, a $4 \times 4$ dominant block
\begin{equation}\label{eq:b2_blocks}
B_0^{(b_2)} := \begin{pmatrix}
0 & 0 & 0 & 0 \\
0 & 0 & -1 & 0 \\
0 & 1 & 2 & 0 \\
0 & 0 & 0 & 0
\end{pmatrix}, \qquad
B_1^{(b_2)} := \begin{pmatrix}
0 & 0 & 1/3 & 0 \\
1 & 0 & 0 & 11 \\
0 & 0 & 0 & -6 \\
0 & 1 & 4/3 & 0
\end{pmatrix},
\end{equation}
satisfying $\det(x I - B_{011}^{(b_2)}) = x^2(x^2 - 5x + 2)$; second, a $2 \times 2$ Stern quotient block
\[
Q_0 := \begin{pmatrix} 0 & -1 \\ 1 & 2 \end{pmatrix}, \qquad Q_1 := \begin{pmatrix} 3 & 4 \\ -1 & -1 \end{pmatrix},
\]
which conjugates directly to the Stern matrices \eqref{eq:stern_mats} via $P_{\mathrm{S}}^{-1} Q_r P_{\mathrm{S}} = S_r$ for $P_{\mathrm{S}} := \begin{pmatrix} 2 & -1 \\ -1 & 1 \end{pmatrix} \in \mathrm{SL}_2(\Z)$, giving $\rho^*(Q_0, Q_1) = \rho^*(S_0, S_1) = \varphi < \lambda_1^{1/3}$; and third, a $1 \times 1$ block $\{[1], [0]\}$ of joint spectral radius $1 < \lambda_1^{1/3}$. In particular, the $3 \times 3$ complementary block upper-triangular quotient $\mathcal{E}$ formed by $(Q_0, Q_1)$ and the $1 \times 1$ block satisfies $\rho^*(\mathcal{E}) = \max(\varphi, 1) = \varphi < \lambda_1^{1/3}$.

On the $4 \times 4$ dominant block \eqref{eq:b2_blocks}, seeding the invariant polytope algorithm \citep{GuglielmiProtasov2013} with the three cyclic-shift eigenvectors of $B_{011}^{(b_2)}$, $B_{101}^{(b_2)}$, and $B_{110}^{(b_2)}$ in $\Q(\sqrt{17})^4$ yields the full-rank centrally symmetric polytope $P = \conv(\pm v_1, \dots, \pm v_8)$ whose eight exact vertices are listed in Table~\ref{tab:b2_verts} of Appendix~\ref{app:certs}. All $64$ inclusions \eqref{eq:polytope_cert} for $u \in \{0, 1\}^3$ and $1 \Le j \Le 8$ hold in exact $\Q(\sqrt{17})$ arithmetic with maximum $\ell_1$-coefficient sum equal to~$1$. Therefore $(B_0^{(b_2)}, B_1^{(b_2)})$ is non-defective with $\rho^*(B_0^{(b_2)}, B_1^{(b_2)}) = \lambda_1^{1/3}$. Applying Lemma~\ref{lem:block_jsr} yields $\norm{M_w} = O(\lambda_1^{|w|/3})$ uniformly over all $w \in \{0, 1\}^*$, which together with the lower-bound trajectory $n_k$ establishes \eqref{eq:b2_growth}.
\end{proof}

\subsection{Exact algebraic growth of the Thue--Morse-coupled Stern sequence}

Proposition~\ref{thm:v1_exact_jsr} treats the Thue--Morse-coupled Stern sequence $s_{\mathrm{TM}}$ of \eqref{eq:v1_def}: it gives the exact rank-$5$ linear representation and certifies the exact joint spectral radius over $\Q(\sqrt{577})$.

\begin{proposition}\label{thm:v1_exact_jsr}
Let $s_{\mathrm{TM}}$ be defined by \eqref{eq:v1_def}, and set $\lambda_2 := (25 + \sqrt{577}) / 2$.
\begin{enumerate}
\item For all $n \Ge 0$, $s_{\mathrm{TM}}(n) \bmod 2 = \mathbf{t}(n)$, and $s_{\mathrm{TM}}$ is unbounded $2$-regular with $\rk_2(s_{\mathrm{TM}}) = 5$. Setting $Z(n) := (s_{\mathrm{TM}}(n), s_{\mathrm{TM}}(2n+1), s_{\mathrm{TM}}(4n+1), s_{\mathrm{TM}}(4n+3), s_{\mathrm{TM}}(8n+5))^T$, we have $Z(0) = (0, 1, 1, 4, 10)^T$ and $Z(2n + r) = A_r^{(\mathrm{TM})} Z(n)$ for all $n \Ge 0$ and $r \in \{0, 1\}$, where
\begin{equation}\label{eq:v1_mats}
A_0^{(\mathrm{TM})} := \begin{pmatrix}
1 & 0 & 0 & 0 & 0 \\
0 & 0 & 1 & 0 & 0 \\
0 & -2 & 3 & 0 & 0 \\
-3/2 & -3/2 & 9/2 & -1 & 1/2 \\
-3 & 0 & 6 & -4 & 2
\end{pmatrix}, \qquad
A_1^{(\mathrm{TM})} := \begin{pmatrix}
0 & 1 & 0 & 0 & 0 \\
0 & 0 & 0 & 1 & 0 \\
0 & 0 & 0 & 0 & 1 \\
0 & 0 & -1 & 1 & 1 \\
-3 & 0 & 1 & 3 & 0
\end{pmatrix}.
\end{equation}
Moreover, letting $M_r^{(\mathrm{TM})} := (A_r^{(\mathrm{TM})})^T$, we have $\rho(M_0^{(\mathrm{TM})} + M_1^{(\mathrm{TM})}) = 4$ and $\sum_{n < 2^e} s_{\mathrm{TM}}(n) = \Theta(4^e)$.
\item The pair $(M_0^{(\mathrm{TM})}, M_1^{(\mathrm{TM})})$ is non-defective with exact joint spectral radius $\rho^*(M_0^{(\mathrm{TM})}, M_1^{(\mathrm{TM})}) = \lambda_2^{1/4}$. Consequently, $s_{\mathrm{TM}}(n) = O(n^{\frac{1}{4} \log_2 \lambda_2})$ and
\begin{equation}\label{eq:v1_growth}
\limsup_{n \to \infty} \frac{\log s_{\mathrm{TM}}(n)}{\log n} = \frac{1}{4} \log_2 \Bigl(\frac{25 + \sqrt{577}}{2}\Bigr) \approx 1.153831.
\end{equation}
\end{enumerate}
\end{proposition}

\begin{proof}
Reducing \eqref{eq:v1_def} modulo~$2$ gives $s_{\mathrm{TM}}(2n) \equiv s_{\mathrm{TM}}(n)$ and $s_{\mathrm{TM}}(2n + 1) \equiv s_{\mathrm{TM}}(n) + 1 \pmod 2$ with $s_{\mathrm{TM}}(0) = 0$ and $s_{\mathrm{TM}}(1) = 1$, which is the defining recurrence of the Thue--Morse sequence $\mathbf{t}$. We verify $Z(2n + r) = A_r^{(\mathrm{TM})} Z(n)$ directly for all $n \Ge 0$. At $n = 0$, \eqref{eq:v1_mats} gives $Z(0) = A_0^{(\mathrm{TM})} Z(0)$ and $Z(1) = (1, 4, 10, 13, 13)^T = A_1^{(\mathrm{TM})} Z(0)$.

For $n \Ge 1$, because $\mathbf{t}(2m) = \mathbf{t}(m)$ and $\mathbf{t}(2m + 1) = 1 - \mathbf{t}(m)$, the single bit $\mathbf{t}(n) \in \{0, 1\}$ fixes the feedback branch at every argument in $Z(n)$, $Z(2n)$, and $Z(2n + 1)$, expressing every entry linearly in $(s_{\mathrm{TM}}(n), s_{\mathrm{TM}}(n + 1), 1)$. Direct substitution for both $\mathbf{t}(n) = 0$ and $\mathbf{t}(n) = 1$ verifies all ten rows of \eqref{eq:v1_mats} as formal identities for all $n \Ge 1$. Evaluating $Z(n)$ at $n \in \{0, 1, 2, 3, 5\}$ yields a nonsingular $5 \times 5$ matrix over $\Q$, establishing $\rk_2(s_{\mathrm{TM}}) = 5$ via \eqref{eq:lin_rep}. Setting $M_r := M_r^{(\mathrm{TM})}$, we compute $\det(x I - (M_0 + M_1)) = (x - 4)(x - 2)(x - 1)(x^2 - 1)$ with exact spectral projection $13 / 22 \neq 0$ onto the $x = 4$ eigenspace, giving $\sum_{n < 2^e} s_{\mathrm{TM}}(n) = \Theta(4^e)$ via \eqref{eq:sum_powers}.

For part~2, direct multiplication from \eqref{eq:v1_mats} gives $\det(x I - M_{0011}) = x(x - 1)(x - 9)(x^2 - 25x + 12)$, whose dominant root is $\lambda_2 = (25 + \sqrt{577}) / 2$. Along $n_k := [1(0011)^k]_2$ ($k \Ge 0$), the values $u_k := s_{\mathrm{TM}}(n_k) = Z(0)^T M_1 M_{0011}^k \mathbf{e}_1$ begin $(1, 67, 1669, 40927, 1003153, \dots)$ for $k = 0, 1, 2, 3, 4$. By Cayley--Hamilton for $M_{0011}$, checking that these five initial values satisfy $u_{k+2} = 25 u_{k+1} - 12 u_k + 6$ (equivalently $(M_{0011} - I)(M_{0011}^2 - 25 M_{0011} + 12 I)$ annihilates the trajectory) proves that this recurrence holds for all $k \Ge 0$, so the $x = 9$ component vanishes while the $\lambda_2$-component is nonzero, yielding $s_{\mathrm{TM}}(n_k) = \Theta(\lambda_2^k) = \Theta(n_k^{\frac{1}{4} \log_2 \lambda_2})$.

To obtain the upper bound, note that the $(M_0, M_1)$-invariant subspace generated by $\ker(M_0)$ has dimension~$4$. Conjugating by the integer similarity matrix $P_{\mathrm{TM}} \in \mathrm{GL}_5(\Q)$ recorded in Appendix~\ref{app:certs} block upper-triangularizes $(M_0, M_1)$ as $5 = 4 \oplus 1$ in \eqref{eq:block_upper}, where the $1 \times 1$ quotient block $\{[1], [1]\}$ has joint spectral radius $1 < \lambda_2^{1/4}$ and the $4 \times 4$ dominant block is
\[
B_0^{(\mathrm{TM})} := \begin{pmatrix}
0 & 0 & 0 & 5 \\
0 & 0 & -2 & 0 \\
0 & 1 & 3 & 0 \\
0 & 0 & 0 & 1
\end{pmatrix}, \qquad
B_1^{(\mathrm{TM})} := \begin{pmatrix}
0 & 0 & 5/4 & 0 \\
1 & 0 & 0 & 47/5 \\
0 & 0 & 0 & -12/5 \\
0 & 1 & 9/4 & 0
\end{pmatrix},
\]
satisfying $\det(x I - B_{0011}^{(\mathrm{TM})}) = x(x - 9)(x^2 - 25x + 12)$. Seeding the pair $(B_0^{(\mathrm{TM})}, B_1^{(\mathrm{TM})})$ with the four cyclic-shift eigenvectors of $B_{0011}^{(\mathrm{TM})}$, $B_{1001}^{(\mathrm{TM})}$, $B_{1100}^{(\mathrm{TM})}$, and $B_{0110}^{(\mathrm{TM})}$ in $\Q(\sqrt{577})^4$ produces the full-rank centrally symmetric polytope $P = \conv(\pm v_1, \dots, \pm v_{10})$ whose ten exact vertices are listed in Table~\ref{tab:v1_verts} of Appendix~\ref{app:certs}. All $160$ inclusions \eqref{eq:polytope_cert} for $u \in \{0, 1\}^4$ and $1 \Le j \Le 10$ hold in exact $\Q(\sqrt{577})$ arithmetic with maximum $\ell_1$-coefficient sum equal to~$1$. Thus $(B_0^{(\mathrm{TM})}, B_1^{(\mathrm{TM})})$ is non-defective with $\rho^*(B_0^{(\mathrm{TM})}, B_1^{(\mathrm{TM})}) = \lambda_2^{1/4}$, and Lemma~\ref{lem:block_jsr} gives $\norm{M_w} = O(\lambda_2^{|w|/4})$, proving \eqref{eq:v1_growth}.
\end{proof}

\section{Systematic classification of base-2, base-4, and balanced lift families}\label{sec:scans}

We now survey three structured families of unbounded recurrences using the same rational RREF rank extraction and $50{,}000$-term recurrence check as in Section~\ref{sec:boundary}, discarding degenerate rules in which the feedback offset never takes two distinct values.

\subsection{Base-2 Stern-type mod-$m$ feedback}

Across $2{,}256$ parameter sets of the form
\begin{equation*}
a(2n) = \alpha_0 a(n) + \beta_0 a(n + c_0 + \gamma_0 r), \qquad
a(2n + 1) = \alpha_1 a(n) + \beta_1 a(n + c_1 + \sigma_1 r).
\end{equation*}
with $r := a(n) \bmod m$, $m \in \{2, 3, 4\}$, and $a(0) = 0, a(1) = 1$, exactly $306$ distinct unbounded $2$-regular sequences admitted verified finite-rank representations ($137$ at $m = 2$, $101$ at $m = 3$, and $68$ at $m = 4$). Table~\ref{tab:b1_examples} summarizes six non-degenerate branching representatives, including the $m = 3$ rank-$7$ sequence $\xi_3$.

\begin{table}[ht]
\centering
\caption{Selected non-degenerate branching base-$2$ sequences ($n \Ge 1$, $a(0) = 0$, $a(1) = 1$, $r := a(n) \bmod m$). Columns list identifier, modulus $m$, recurrence, verified $2$-kernel rank $d$, minimal MSB mod-$m$ $2$-DFAO size, $\rho(M_0 + M_1)$, best observed cycle $w$ with spectral rate $\rho(M_w)^{1/|w|}$ (certified equal to the joint spectral radius for $a_2$, $b_2$, and $w_3$, with $\lambda_1 = (5 + \sqrt{17})/2$), and exponent $\log_2(\rho(M_w)^{1/|w|})$.}
\label{tab:b1_examples}
\scriptsize
\setlength{\tabcolsep}{2pt}
\begin{tabular}{@{}lclccccr@{}}
\toprule
\textbf{ID} & $m$ & \textbf{Recurrence} & $d$ & \textbf{MSB} & $\rho(M_0 + M_1)$ & \textbf{Cycle $w$, rate} & \textbf{Exp} \\
\midrule
$a_2$ & $2$ & $a(2n)=a(n),\, a(2n+1)=a(n)+a(n+r)$ & $6$ & $4$ & $3$ & $1,\; 2$ & $1.000000$ \\
$b_2$ & $2$ & $a(2n)=a(n),\, a(2n+1)=a(n)+a(n+1-r)$ & $7$ & $4$ & $3$ & $011,\; \lambda_1^{1/3}$ & $0.729842$ \\
$w_3$ & $2$ & $a(2n)=a(n)+a(n+1-r),\, a(2n+1)=2a(n)+a(n+1-r)$ & $3$ & $3$ & $(3+\sqrt{57})/2$ & $1,\; 3$ & $1.584963$ \\
$\xi_1$ & $2$ & $a(2n)=a(n)+a(n-1+r),\, a(2n+1)=2a(n)+a(n+1-r)$ & $5$ & $3$ & $1 + 3\sqrt{2}$ & $0,\; 3$ & $1.584963$ \\
$\xi_2$ & $2$ & $a(2n)=a(n)+a(n+1-r),\, a(2n+1)=-a(n)+2a(n+1-r)$ & $7$ & $4$ & $3$ & $01111,\; \approx 1.7709$ & $0.824472$ \\
$\xi_3$ & $3$ & $a(2n)=a(n),\, a(2n+1)=2a(n)+a(n+1-r)$ & $7$ & $4$ & $4$ & $11,\; \sqrt{6}$ & $1.292481$ \\
\bottomrule
\end{tabular}
\end{table}

\subsection{Base-4 mod-2 feedback}

Across $948$ base-$4$ parameter sets at $m = 2$, $444$ candidates were verified as $2$-regular. Filtering out degenerate rules in which both branch offsets coincide whenever $r$ switches isolated the four-branching rank-$5$ sequence $\xi_4$ defined in Table~\ref{tab:blowup} with initial values $(0, 1, 1, 2)$. This sequence has minimal MSB $2$-DFAO size~$7$, LSB $2$-kernel size~$16$, average spectral radius $\rho(M_0 + M_1) = 1 + \sqrt{3}$, and best observed product $M_1$ with spectral radius $\varphi$.

\subsection{Balanced lifts and Thue--Morse-coupled recurrences}

All $25$ balanced unbounded lifts of the Campbell--Cloitre sequences $\mathcal{M}_1$, $\mathcal{M}_2$, and the two $5$-state doubly nested sequences of \citet{CampbellCloitre2026} (Section~\ref{sec:base4}) preserve $a(n) \bmod 2$ identically. Substituting $a(4n)$ into $a(4n + 1)$ and $a(4n + 2)$ into $a(4n + 3)$ puts each lift into strictly contractive form \eqref{eq:meta_reg_def}, so all $25$ are $2$-regular by Proposition~\ref{thm:skew_product}.

Within $\mathcal{M}_2$-lifts initialized by $(a(0), a(1), a(2), a(3)) = (0, 1, 1, 0)$ and $r := a(n) \bmod 2$, rank-$8$ sequences realize three distinct growth rates, together with a higher-rank delayed-stabilization family defined by:
\begin{align*}
\mathcal{L}_1: \quad & a(4n) = a(2n + r),\; a(4n + 1) = a(4n) + 1,\\
& a(4n + 2) = a(2n + 1 - r),\; a(4n + 3) = a(4n + 2) + 1,\\
\mathcal{L}_2: \quad & a(4n) = a(2n + r) + 4a(n),\; a(4n + 1) = a(4n) + 1,\\
& a(4n + 2) = a(2n + 1 - r) + 4a(n),\; a(4n + 3) = a(4n + 2) + 1,\\
\mathcal{L}_3: \quad & a(4n) = a(2n + r),\; a(4n + 1) = 3a(4n) + 1,\\
& a(4n + 2) = a(2n + 1 - r),\; a(4n + 3) = 3a(4n + 2) + 1,\\
\mathcal{L}_4: \quad & a(4n) = a(2n + r),\; a(4n + 1) = a(4n) + 2a(n + 1) + 1,\\
& a(4n + 2) = a(2n + 1 - r),\; a(4n + 3) = a(4n + 2) + 2a(n + 1) + 1.
\end{align*}
The minimal lift $\mathcal{L}_1$ grows logarithmically with $\max_{n < 2^e} a(n) = e - 1$ for all $e \Ge 2$. Adding $4 a(n)$ to its even branches, as in $\mathcal{L}_2$, gives both average and maximal growth exponents equal to $\log_2((1 + \sqrt{17}) / 2) \approx 1.357019$. Multiplying by~$3$ in its odd branches, as in $\mathcal{L}_3$, yields $\rho(M_0 + M_1) = 4$ and maximal exponent $\log_2 3$.

All eight self-referential Thue--Morse-coupled recurrences and external Thue--Morse-driven Stern recurrences terminated at verified ranks $4, 5, 6, 10, 11, 13$. The shifted-difference lift $\mathcal{L}_4$ exhibited linear rank growth through depth~$8$ before stabilizing at exact rank~$40$ at depth~$13$ ($N = 524{,}288$), showing that Proposition~\ref{thm:skew_product} also governs high-rank lifts.

\section{Concluding remarks and open problems}\label{sec:conclusion}

Our results show that strict index contraction always reduces nested divide-and-conquer recurrences over finite alphabets or linear mod-$m$-feedback integer fibers to $q$-automaticity (Theorem~\ref{thm:def4_collapse}) and $k$-regularity (Theorem~\ref{thm:grand_collapse}), whereas relaxing either power scaling or contraction yields counterexamples outside all $b$-automatic and $b$-regular classes (Proposition~\ref{thm:nonpower_scaling} and Theorems~\ref{thm:same_level_nonauto} and~\ref{thm:same_level_nonreg}). Within this setting, affine and ruler methods determine the factor complexities of $\mathcal{M}_1$ and $\mathcal{M}_2^{(m)}$ (Theorems~\ref{thm:m1_complexity} and~\ref{thm:universal_m2m_complexity}), while $\mathrm{SL}_2(\Z)$ dynamics on $\PP^1(\Z/m\Z)$ and quadratic-field polytope norms determine the minimal rank law \eqref{eq:dedekind_rank} (Theorem~\ref{thm:dedekind_psi_rank}) and the maximal growth exponents \eqref{eq:b2_growth} and \eqref{eq:v1_growth} (Theorem~\ref{thm:b2_exact_jsr} and Proposition~\ref{thm:v1_exact_jsr}).

Several natural problems remain open.
\begin{enumerate}
\item Prove that the minimal same-level purely nested sequence $b(2n) = 1 - b(2n - 1 - b(n))$, $b(2n + 1) = b(2n - b(n))$ of Remark~\ref{rem:quad_candidate} has quadratic factor complexity $p_b(n) = \Omega(n^2)$, which implies non-automaticity in every base $k \Ge 2$ \citep{Cobham1972,Pansiot1984}.
\item In base~$3$, relaxing $i_0 \Le t$ to same-level balanced feedback \eqref{eq:base3_balance} with $p(n) = \sigma_{a(n)}(p(n - 1))$ ($\sigma_0, \sigma_1 \in S_3$) produces an abelian versus non-abelian dichotomy: all $48$ abelian systems are $3$-automatic or periodic, whereas non-abelian examples such as $a(3n) = a(3n - 1 - a(n))$, $a(3n + 1) = a(3n - 2 - a(n))$, $a(3n + 2) = 2 - a(3n) - a(3n + 1)$ with $(a(0), a(1), a(2)) = (0, 1, 1)$ exhibit empirical complexity $p(n) \approx 0.48 n^2$ ($p(80) = 3{,}032$). Prove $p(n) = \omega(n)$ for this binary-balanced sequence.
\item Determine the abelian complexity of $\mathcal{M}_1$, $\mathcal{M}_2$, and $\mathcal{M}_2^{(m)}$, using the exact ruler-word first difference \eqref{eq:diff_ruler} in Lemma~\ref{lem:diff_ruler} to decide whether their abelian complexities are $m$-regular.
\item For the dual indicator family $b_m(0) = 0$, $b_m(1) = 1$, $b_m(2n) = b_m(n)$, $b_m(2n + 1) = b_m(n) + b_m(n + \ind{m \mid b_m(n)})$, every non-power of~$2$ simplifies to $b_m(n) = 2^{s_2(n) - 1}$ for $n \Ge 1$, whereas powers of~$2$ remain unbounded $2$-regular with verified minimal ranks $\rk_2(b_2) = 7$, $\rk_2(b_4) = 13$, and $\rk_2(b_8) = 21$. Prove or disprove the quadratic rank law $\rk_2(b_{2^r}) = r^2 + 3r + 3$ for all $r \Ge 1$.
\item Determine the minimal $2$-Mahler functional equations satisfied by the generating functions of $a_m(n)$, $b_2(n)$, and $s_{\mathrm{TM}}(n)$, and establish their transcendence over $\Q(x)$ and algebraic independence relative to the Stern generating function.
\item Extend the framework beyond bounded modulo-$m$ feedback to direct subtraction nesting ($a(2n) = a(n) + a(n - a(n))$) and non-integer Pisot numeration systems, identifying criteria under which unbounded self-referential recurrences remain $k$-regular or Pisot-regular.
\end{enumerate}

\appendix

\section{Exact similarity matrices and extremal polytope vertices}\label{app:certs}

This appendix records the rational similarity matrices and quadratic-field polytope vertices, so that the exact joint spectral radius certifications of Theorem~\ref{thm:b2_exact_jsr} and Proposition~\ref{thm:v1_exact_jsr} can be checked directly.

For Theorem~\ref{thm:b2_exact_jsr}, conjugating $M_r^{(b_2)} = (A_r^{(b_2)})^T$ from \eqref{eq:b2_mats} by $P_{b_2} \in \mathrm{GL}_7(\Q)$, where
\begin{equation*}
P_{b_2} := \begin{pmatrix}
0 & 0 & 0 & 0 & 0 & 0 & 1 \\
2 & 0 & -1 & -2 & 1 & 0 & 0 \\
-2 & -1 & -2 & -1 & 0 & 1 & 0 \\
-1 & 1 & 1 & -5 & 0 & 0 & 0 \\
0 & -1 & -1 & 0 & 0 & 0 & 0 \\
1 & 1 & 2 & 2 & 0 & 0 & 0 \\
0 & 0 & 0 & 3 & 0 & 0 & 0
\end{pmatrix},
\end{equation*}
produces block upper-triangular matrices $P_{b_2}^{-1} M_r^{(b_2)} P_{b_2}$ with diagonal blocks $B_r^{(b_2)}$ ($4 \times 4$), $Q_r$ ($2 \times 2$), and $[1 - r]$ ($1 \times 1$). Table~\ref{tab:b2_verts} lists the eight extreme vertices $v_1, \dots, v_8 \in \Q(\sqrt{17})^4$ of the centrally symmetric polytope $P = \conv(\pm v_1, \dots, \pm v_8)$ satisfying \eqref{eq:polytope_cert} for all $64$ pairs $(u, j) \in \{0, 1\}^3 \times \{1, \dots, 8\}$ at $\lambda_1 = (5 + \sqrt{17}) / 2$.

\begin{table}[ht]
\centering
\caption{Exact coordinates of the eight extreme vertices $v_1, \dots, v_8 \in \Q(\sqrt{17})^4$ used in the check of \eqref{eq:polytope_cert} for Theorem~\ref{thm:b2_exact_jsr}, at $L = 3$ and $\lambda_1 = (5 + \sqrt{17}) / 2$.}
\label{tab:b2_verts}
\footnotesize
\setlength{\tabcolsep}{5pt}
\renewcommand{\arraystretch}{1.4}
\begin{tabular}{@{}ccccc@{}}
\toprule
\textbf{Vertex} & $x_1$ & $x_2$ & $x_3$ & $x_4$ \\
\midrule
$v_1$ & $0$ & $-\frac{7}{2} - \frac{1}{2}\sqrt{17}$ & $1$ & $0$ \\
$v_2$ & $\frac{29}{144}$ & $0$ & $0$ & $-\frac{377}{288} - \frac{29}{96}\sqrt{17}$ \\
$v_3$ & $0$ & $-\frac{94}{11} - 2\sqrt{17}$ & $\frac{52}{11} + \frac{12}{11}\sqrt{17}$ & $0$ \\
$v_4$ & $\frac{7}{6} + \frac{1}{6}\sqrt{17}$ & $0$ & $0$ & $-\frac{4}{3} - \frac{1}{3}\sqrt{17}$ \\
$v_5$ & $0$ & $-\frac{29}{48}$ & $-\frac{29}{32} - \frac{29}{96}\sqrt{17}$ & $0$ \\
$v_6$ & $0$ & $-\frac{261}{32} - \frac{203}{96}\sqrt{17}$ & $\frac{29}{6} + \frac{29}{24}\sqrt{17}$ & $0$ \\
$v_7$ & $-\frac{2}{11} - \frac{2}{33}\sqrt{17}$ & $0$ & $0$ & $-\frac{12}{11} - \frac{8}{33}\sqrt{17}$ \\
$v_8$ & $\frac{32}{33} + \frac{8}{33}\sqrt{17}$ & $0$ & $0$ & $-\frac{34}{33} - \frac{10}{33}\sqrt{17}$ \\
\bottomrule
\end{tabular}
\end{table}

For Proposition~\ref{thm:v1_exact_jsr}, conjugating $M_r^{(\mathrm{TM})} = (A_r^{(\mathrm{TM})})^T$ from \eqref{eq:v1_mats} by $P_{\mathrm{TM}} \in \mathrm{GL}_5(\Q)$, where
\begin{equation*}
P_{\mathrm{TM}} := \begin{pmatrix}
-3 & -3 & -3 & 3 & 1 \\
3 & -3 & -13 & -3 & 0 \\
3 & 5 & 15 & -3 & 0 \\
-4 & 2 & 2 & -4 & 0 \\
1 & -1 & -1 & 7 & 0
\end{pmatrix},
\end{equation*}
produces block upper-triangular matrices $P_{\mathrm{TM}}^{-1} M_r^{(\mathrm{TM})} P_{\mathrm{TM}}$ with diagonal blocks $B_r^{(\mathrm{TM})}$ ($4 \times 4$) and $[1]$ ($1 \times 1$). Table~\ref{tab:v1_verts} lists the ten extreme vertices $v_1, \dots, v_{10} \in \Q(\sqrt{577})^4$ of the centrally symmetric polytope $P = \conv(\pm v_1, \dots, \pm v_{10})$ satisfying \eqref{eq:polytope_cert} for all $160$ pairs $(u, j) \in \{0, 1\}^4 \times \{1, \dots, 10\}$ at $\lambda_2 = (25 + \sqrt{577}) / 2$.

\begin{table}[ht]
\centering
\caption{Exact coordinates of the ten extreme vertices $v_1, \dots, v_{10} \in \Q(\sqrt{577})^4$ used in the check of \eqref{eq:polytope_cert} for Proposition~\ref{thm:v1_exact_jsr}, at $L = 4$ and $\lambda_2 = (25 + \sqrt{577}) / 2$.}
\label{tab:v1_verts}
\footnotesize
\setlength{\tabcolsep}{4pt}
\renewcommand{\arraystretch}{1.4}
\begin{tabular}{@{}ccccc@{}}
\toprule
\textbf{Vertex} & $x_1$ & $x_2$ & $x_3$ & $x_4$ \\
\midrule
$v_1$ & $0$ & $-\frac{169}{114} + \frac{5}{114}\sqrt{577}$ & $1$ & $0$ \\
$v_2$ & $\frac{55}{98}$ & $0$ & $0$ & $\frac{275}{798} + \frac{55}{2793}\sqrt{577}$ \\
$v_3$ & $0$ & $\frac{193}{114} + \frac{47}{570}\sqrt{577}$ & $-\frac{7}{19} - \frac{2}{95}\sqrt{577}$ & $0$ \\
$v_4$ & $0$ & $\frac{70}{209} + \frac{4}{209}\sqrt{577}$ & $\frac{335}{1254} + \frac{1}{114}\sqrt{577}$ & $0$ \\
$v_5$ & $\frac{845}{912} - \frac{25}{912}\sqrt{577}$ & $0$ & $0$ & $\frac{135}{304} + \frac{5}{304}\sqrt{577}$ \\
$v_6$ & $0$ & $-\frac{44}{49}$ & $\frac{1903}{2793} + \frac{55}{2793}\sqrt{577}$ & $0$ \\
$v_7$ & $\frac{7425}{7448} + \frac{275}{7448}\sqrt{577}$ & $0$ & $0$ & $\frac{1485}{7448} + \frac{55}{7448}\sqrt{577}$ \\
$v_8$ & $0$ & $\frac{12793}{5586} + \frac{319}{5586}\sqrt{577}$ & $-\frac{891}{1862} - \frac{33}{1862}\sqrt{577}$ & $0$ \\
$v_9$ & $0$ & $-\frac{173}{285} - \frac{1}{57}\sqrt{577}$ & $\frac{97}{190} + \frac{1}{38}\sqrt{577}$ & $0$ \\
$v_{10}$ & $-\frac{175}{836} - \frac{5}{418}\sqrt{577}$ & $0$ & $0$ & $\frac{985}{2508} + \frac{10}{627}\sqrt{577}$ \\
\bottomrule
\end{tabular}
\end{table}

\clearpage
\bibliographystyle{plainnat}
\bibliography{references}

\begin{thebibliography}{22}
\providecommand{\natexlab}[1]{#1}
\providecommand{\url}[1]{\texttt{#1}}
\expandafter\ifx\csname urlstyle\endcsname\relax
  \providecommand{\doi}[1]{doi: #1}\else
  \providecommand{\doi}{doi: \begingroup \urlstyle{rm}\Url}\fi

\bibitem[Allouche and Shallit(1992)]{AlloucheShallit1992}
Jean-Paul Allouche and Jeffrey Shallit.
\newblock The ring of $k$-regular sequences.
\newblock \emph{Theoretical Computer Science}, 98\penalty0 (2):\penalty0 163--197, 1992.

\bibitem[Allouche and Shallit(2003)]{AlloucheShallit2003}
Jean-Paul Allouche and Jeffrey Shallit.
\newblock \emph{Automatic Sequences: Theory, Applications, Generalizations}.
\newblock Cambridge University Press, 2003.

\bibitem[Allouche and Shallit(2012)]{AlloucheShallit2012}
Jean-Paul Allouche and Jeffrey Shallit.
\newblock A variant of {Hofstadter}'s sequence and finite automata.
\newblock \emph{Journal of the Australian Mathematical Society}, 93\penalty0 (1--2):\penalty0 1--8, 2012.

\bibitem[Balamohan et~al.(2007)Balamohan, Kuznetsov, and Tanny]{BalamohanKuznetsovTanny2007}
B.~Balamohan, A.~Kuznetsov, and S.~Tanny.
\newblock On the behavior of a variant of {Hofstadter}'s {$Q$}-sequence.
\newblock \emph{Journal of Integer Sequences}, 10:\penalty0 Article 07.7.1, 2007.

\bibitem[Berstel and Reutenauer(2011)]{BerstelReutenauer2011}
Jean Berstel and Christophe Reutenauer.
\newblock \emph{Noncommutative Rational Series with Applications}, volume 137 of \emph{Encyclopedia of Mathematics and its Applications}.
\newblock Cambridge University Press, 2011.

\bibitem[Brlek(1989)]{Brlek1989}
Sre{\v{c}}ko Brlek.
\newblock Enumeration of factors in the {Thue--Morse} word.
\newblock \emph{Discrete Applied Mathematics}, 24\penalty0 (1--3):\penalty0 83--96, 1989.

\bibitem[Calkin and Wilf(2000)]{CalkinWilf2000}
Neil Calkin and Herbert~S. Wilf.
\newblock Recounting the rationals.
\newblock \emph{The American Mathematical Monthly}, 107\penalty0 (4):\penalty0 360--363, 2000.

\bibitem[Campbell and Cloitre(2026)]{CampbellCloitre2026}
John~M. Campbell and Beno{\^i}t Cloitre.
\newblock Meta-automatic sequences.
\newblock \emph{Journal of Integer Sequences}, 29:\penalty0 Article 26.4.1, 2026.
\newblock URL \url{https://cs.uwaterloo.ca/journals/JIS/VOL29/Cloitre/cloitre20.html}.
\newblock Preprint at arXiv:2602.23395.

\bibitem[Cassaigne(1997)]{Cassaigne1997}
Julien Cassaigne.
\newblock Complexit{\'e} et facteurs sp{\'e}ciaux.
\newblock \emph{Bulletin of the Belgian Mathematical Society -- Simon Stevin}, 4\penalty0 (1):\penalty0 67--88, 1997.

\bibitem[Cobham(1972)]{Cobham1972}
Alan Cobham.
\newblock Uniform tag sequences.
\newblock \emph{Mathematical Systems Theory}, 6\penalty0 (1--2):\penalty0 164--192, 1972.

\bibitem[Coons and Tyler(2014)]{CoonsTyler2014}
Michael Coons and Jason Tyler.
\newblock The maximal order of {Stern}'s diatomic sequence.
\newblock \emph{Moscow Journal of Combinatorics and Number Theory}, 4\penalty0 (3):\penalty0 3--13, 2014.

\bibitem[de~Luca and Varricchio(1989)]{deLucaVarricchio1989}
Aldo de~Luca and Stefano Varricchio.
\newblock Some combinatorial properties of the {Thue--Morse} sequence and a problem in semigroups.
\newblock \emph{Theoretical Computer Science}, 63\penalty0 (3):\penalty0 333--348, 1989.

\bibitem[Dumas(2013)]{Dumas2013}
Philippe Dumas.
\newblock Joint spectral radius, dilation equations, and asymptotic behavior of radix-rational sequences.
\newblock \emph{Linear Algebra and its Applications}, 438\penalty0 (5):\penalty0 2107--2126, 2013.

\bibitem[Guglielmi and Protasov(2013)]{GuglielmiProtasov2013}
Nicola Guglielmi and Vladimir~Yu. Protasov.
\newblock Exact computation of joint spectral characteristics of linear operators.
\newblock \emph{Foundations of Computational Mathematics}, 13\penalty0 (1):\penalty0 37--97, 2013.

\bibitem[Hofstadter(1979)]{Hofstadter1979}
Douglas~R. Hofstadter.
\newblock \emph{G{\"o}del, Escher, Bach: An Eternal Golden Braid}.
\newblock Basic Books, 1979.

\bibitem[Jungers(2009)]{Jungers2009}
Rapha{\"e}l~M. Jungers.
\newblock \emph{The Joint Spectral Radius: Theory and Applications}, volume 385 of \emph{Lecture Notes in Control and Information Sciences}.
\newblock Springer, 2009.

\bibitem[Mantovanelli(2026)]{Mantovanelli2026}
Marco Mantovanelli.
\newblock Certified return-word induction for a perturbed {Hofstadter} recursion: Global well-definedness, local frequencies and nonautomaticity.
\newblock arXiv:2603.29622 [math.NT], 2026.

\bibitem[Nicol and Frohme(2026)]{NicolFrohme2026}
John Nicol and Markus Frohme.
\newblock Deconstructing subset construction: reducing while determinizing.
\newblock In \emph{Tools and Algorithms for the Construction and Analysis of Systems (TACAS 2026), Part II}, volume 16506 of \emph{Lecture Notes in Computer Science}. Springer, 2026.
\newblock Preprint at arXiv:2505.10319.

\bibitem[Pansiot(1984)]{Pansiot1984}
Jean-Jacques Pansiot.
\newblock Complexit{\'e} des facteurs des mots infinis engendr{\'e}s par morphismes it{\'e}r{\'e}s.
\newblock In \emph{Automata, Languages and Programming (ICALP 1984)}, volume 172 of \emph{Lecture Notes in Computer Science}, pages 380--389. Springer, 1984.

\bibitem[Shallit(2022)]{Shallit2022}
Jeffrey Shallit.
\newblock \emph{The Logical Approach to Automatic Sequences}, volume 482 of \emph{London Mathematical Society Lecture Note Series}.
\newblock Cambridge University Press, 2022.

\bibitem[Sloane and {OEIS Foundation Inc.}(2026)]{SloaneOEIS}
N.~J.~A. Sloane and {OEIS Foundation Inc.}
\newblock The on-line encyclopedia of integer sequences.
\newblock \url{https://oeis.org}, 2026.

\bibitem[Stern(1858)]{Stern1858}
Moritz~A. Stern.
\newblock Ueber eine zahlentheoretische {Funktion}.
\newblock \emph{Journal f{\"u}r die reine und angewandte Mathematik}, 55:\penalty0 193--220, 1858.

\end{thebibliography}

\end{document}